\documentclass{article}
\usepackage{graphicx} 
\usepackage[a4paper, total={6in, 8in}]{geometry}
\usepackage{fancyhdr}
\usepackage{pdfpages}
\usepackage{hyperref}
\usepackage{caption}
\hypersetup{colorlinks = true, linkcolor = blue!70!black, citecolor= blue!70!black}
\usepackage[toc,page]{appendix}
\usepackage{dsfont}
\usepackage[utf8]{inputenc}
\usepackage{bbm}
\usepackage{amsmath}
\usepackage[normalem]{ulem}
\usepackage{amsfonts}
\usepackage{amssymb}
\usepackage{amsthm}
\usepackage{graphicx}
\usepackage{subcaption}
\usepackage[toc,page]{appendix}
\newtheorem*{theorem*}{Theorem}
\newtheorem{theorem}{Theorem}[section]
\newtheorem{corollary}[theorem]{Corollary}
\newtheorem{lemma}[theorem]{Lemma}
\newtheorem{definition}[theorem]{Definition}
\newtheorem{remark}[theorem]{Remark}
\newtheorem*{remark*}{Remark}
\newtheorem{proposition}[theorem]{Proposition}
\usepackage{enumitem}
\usepackage[section]{placeins}
\usepackage{float}
\usepackage[toc,page]{appendix}
\numberwithin{equation}{section}

\usepackage{standalone}
\usepackage{tikzit}
\usepackage[utf8]{inputenc}
\usepackage{pgfplots}
\pgfplotsset{width=7cm, compat=1.10}
\usepgfplotslibrary{fillbetween}
\pgfplotsset{compat=1.18}
\usetikzlibrary{patterns}

\usepackage[utf8]{inputenc}
\usepackage{newunicodechar}
\newunicodechar{̀}{\`{}}

\DeclareUnicodeCharacter{2217}{*}

\usepackage[
  backend=biber,
  style=numeric,
  sortcites=true,
  defernumbers=true,
  giveninits=true,   
  eprint=false,
  url=false,         
  doi=false,         
  isbn=false         
]{biblatex}
\renewcommand{\epsilon}{\varepsilon}

\usepackage{todonotes}

\title{Lack of null-controllability and of regularizing effect for the heat equation with space-dependent memory}

\author{Diego A. Souza\thanks{Dep. EDAN and IMUS, Universidad de Sevilla, 41080 Sevilla, Spain. Email: desouza@us.es}
\and Roman Vanlaere\thanks{\textit{Corresponding author.} Dep. EDAN and IMUS, Universidad de Sevilla, 41080 Sevilla, Spain. Email: rvanlaere@us.es}}

\date{2026}

\begin{document}

\maketitle

\begin{abstract}
    We prove the lack of null-controllability of the heat equation in the presence of a space-dependent memory term, under a hierarchy of sufficient conditions on the memory kernel at the final time. This is done by disproving the equivalent observability inequality, through a careful decomposition of the flow associated with the adjoint system. In particular, this decomposition reveals the hybrid parabolic-hyperbolic nature of the heat equation in the presence of a space-dependent memory term, and allows us to quantify the loss of regularizing effect of the associated flow.
\end{abstract}

{\small

\medskip

\par}

\tableofcontents

\section{Introduction}\label{section: introduction}

The goal of this paper is to provide the first lack of null-controllability result for the heat equation in the presence of a space-dependent memory term, 
\begin{align}\label{eqn: controlled equation}
    \partial_t y - \Delta y + \displaystyle \int_0^t K(t,s,x) Ay(s,x) \ ds = \mathbbm{1}_\omega u(t,x), \quad (t,x) \in (0,T) \times \Omega, \quad A \in \{\operatorname{Id}, \Delta \},
\end{align}
and to quantify the loss of regularizing effect of the associated flow, revealing the hybrid parabolic-hyperbolic nature of such equations. We call $K$ the \textit{memory kernel}. \\

In the memoryless case $K=0$, it is known that \eqref{eqn: controlled equation} is physically unrealistic due to its infinite speed of propagation (any disturbance at some point $x \in \Omega$ is instantly felt at every other point) although it agrees well with experiment. This paradox is discussed for instance in \cite{gurtin1968general,vernotte1958paradoxes}. Moreover, the presence of a memory term naturally arises in problems such as viscoelasticity and heat conduction, and it can be traced back to the works of Maxwell \cite{maxwell1867dynamical}, Boltzmann \cite{boltzmann1874theorie, boltzmann1878theorie}, and Volterra \cite{volterra1912equations}. \\

In many models, the memory kernel naturally depends on the space variable (see \cite{amendola2021thermodynamics} which surveys numerous models for which this is the case). An example is in cardiac electrophysiology. The electrical activity of cardiac tissue is described at the macroscopic level by the bidomain model (see \textit{e.g.} \cite{BourgaultCoudierePierre2009}), which reduces to the monodomain model under the equal anisotropy ratio assumption. In the resulting monodomain model of cardiac electrophysiology, for phenomenological ionic models such as those of FitzHugh-Nagumo \cite{FitzHugh1961} and Rogers-McCulloch \cite{RogersMcCulloch1994}, solving the ionic ODE at each point $x$ rewrites the monodomain model as a heat equation with memory \cite{brandao2008theoretical}, whose kernel depends on $x$ as soon as the ionic parameters vary in space. We can also refer to models related to \eqref{eqn: controlled equation}, such as linear viscoelastic fluids of Jeffreys type, for which eliminating the elastic stress leads to the Stokes system with a memory kernel that depends on $x$, when the polymer concentration or the temperature is not uniform (see \textit{e.g.} \cite{Ferry1980}). \\

Regarding control results for \eqref{eqn: controlled equation}, since the pioneering works of Barbu and Iannelli in \cite{barbu2000controllability}, Ivanov and Pandolfi in \cite{ivanov2009heat}, and Guerrero and Imanuvilov in \cite{guerrero2013remarks}, a vast literature then followed (see \textit{e.g.} \cite{chaves2017controllability, wang2022flow, wang2024observability, halanay2012lack, halanay2015approximate, pandolfi2009riesz, pandolfi2014systems, pandolfi2018linear}). A precise analysis of the regularizing effect of the flow for time-analytic kernels of convolution type (\textit{i.e.} $K(t,s,x) = M(t-s)$) is proposed in \cite{wang2022flow}. We also refer to \cite{pandolfi2018linear} for an overview of the bibliography on controllability and the origins of the model, for kernels that do not depend on $x$. \\   

However, all these above works on control only treat the case of space-independent kernels of convolution type, and leave open the case of a space-dependent kernel, and in general even that of kernels the form $K(t,s,x) = M(t,s)$.\\

In the general setting of \eqref{eqn: controlled equation}, the only available works, which prove null-controllability with $A = \operatorname{Id}$ under some strong conditions on the kernel at final time, are \cite{tao2016null} and \cite{allal2020null}, the latter in the presence of an inverse-square potential.\\

We therefore propose to go further in the present work by: 
\begin{enumerate}[label=(\alph*)]
    \item providing the first lack of null-controllability result for \eqref{eqn: controlled equation} with $A = \operatorname{Id}$ in this general setting, under a hierarchy of sufficient conditions (Theorems \ref{thm: main thm control} and \ref{thm: main thm observability}),
    \item showing the lack of regularizing effect of the associated flow (Theorem \ref{thm: main thm regularization}),
    \item revealing the hybrid parabolic-hyperbolic nature of the equation through a precise flow decomposition (Theorem \ref{thm: flow decomposition}).
\end{enumerate}

In particular, these points address open questions in \cite[Section 6]{wang2022flow} and \cite[Section 7]{wang2024observability}. \\

In Section \ref{section: setting and main results} we present our main results, whose proof strategies are discussed in Section \ref{section: proof strategies}. Then, we shall comment on them and compare with the literature in Section \ref{section: comments on the results and comparison}. The structure of the rest of the paper is finally given in Section \ref{section: structure of the paper}.

\subsection{Setting and main results}\label{section: setting and main results}

Let $\Omega \subset \mathbb{R}^d$ be a smooth bounded domain, and let $T > 0$. We consider the following control system, 
\begin{align}\label{stm: control system memory}
    \left\{ 
    \begin{array}{llll}
        \partial_t y - \Delta y + \displaystyle \int_0^t K(t,s,x)y(s,x) \ ds = \mathbbm{1}_\omega u(t,x), & (t,x) \in (0,T) \times \Omega, \\
        y(t,x) = 0,& (t,x) \in (0,T) \times \partial\Omega, \\
        y(0,x) = y_0 (x), & x \in \Omega, 
    \end{array}
    \right.
\end{align}
where $y_0 \in L^2(\Omega)$, $y$ is the state, $u$ is the control supported in $\omega \subset \Omega$, and $K \in C^\infty \left([0,T]^2 \times \overline{\Omega} \right)$ is the memory kernel. Moreover, $-\Delta = -\sum_{i=1}^d \partial_{x_i}^2$ is the usual Laplace operator with domain $D(-\Delta) = H^2 \cap H_0^1(\Omega)$, whose eigenvalues are denoted by $\lambda_j > 0$, $j \geq 1$. \\

System \eqref{stm: control system memory} is well-posed in the following sense. Denote by $(e^{t\Delta})_{t \geq 0}$ the $C^0$-semigroup of contractions on $L^2(\Omega)$ generated by $\Delta$.

\begin{proposition}\label{prop: well-posedness}
    For every $u \in L^2((0,T) \times \Omega)$ and $y_0 \in L^2(\Omega)$, there exists a unique solution $y(\cdot) = y(y_0,u,\cdot)$ by transposition of system \eqref{stm: control system memory} that is given by the Duhamel formula
    \begin{align}
        y(t) = e^{t\Delta}y_0 + \int_0^t e^{(t-s)\Delta} \left[\mathbbm{1}_\omega u(s,\cdot) - \int_0^s K(s,\tau,\cdot)y(\tau,\cdot) \ d\tau \right] \ ds.
    \end{align}
\end{proposition}

\begin{definition}\label{def: null-contr}
     We say that system \eqref{stm: control system memory} is null-controllable at time $T > 0$ from $\omega \subset \Omega$ if and only if, for every $y_0 \in L^2(\Omega)$, there exists $u \in L^2((0,T) \times \Omega)$ such that the solution $y$ of system \eqref{stm: control system memory} satisfies $y(T) \equiv 0$. 
\end{definition}

To state our results, we need to introduce certain objects, and a hierarchical sequence of assumptions. Given $T > 0$, we introduce, for $(\tau,t,s,x) \in [0,T]^3 \times \Omega$,
\begin{align}\label{eqn: def b qi Pi}
    \begin{array}{lcl}
        b(\tau,s,x) &:=& K(T-\tau,T-s,x),\\[8pt]
        q_1(t,\cdot) &:=& b(0,t,\cdot), \\[8pt]
        q_2(t,\cdot) &:=& \displaystyle \partial_2 b(0,t,\cdot) - \partial_1 b(0,t,\cdot) + \int_0^t b(\tau,t,\cdot) b(0,\tau,\cdot) \ d\tau, \\[8pt]
        P_1(t,\cdot) &:=& \nabla b(0,t,\cdot), \\[8pt]
        P_2(t,\cdot) &:=& \displaystyle 2 \nabla \partial_2 b(0,t,\cdot) - \nabla \partial_1 b(0,t,\cdot) + \int_0^t \left( b(0,\tau,\cdot) \nabla b(\tau,t,\cdot) + 2 b(\tau,t,\cdot) \nabla b(0,\tau,\cdot) \right) \ d\tau,
    \end{array}
\end{align}
where $\partial_i$ denotes the derivative with respect to the $i$-th scalar variable. For differentiation with respect to spatial variables, we shall use in the computations the multi-index notation $\partial^\mu$, $\nabla$ for the gradient, and $\Delta$ for the Laplacian.\\

The hierarchy of sufficient conditions is the following. Letting $T > 0$, we assume that there exists $x_0 \in \Omega$ such that either: 
\begin{enumerate}[label=($H_\arabic*$)]
    \item\label{hyp: H1} $q_1(T,x_0) \neq 0$,
    \item\label{hyp: H2} $q_1(T,\cdot) = 0$ in a neighbourhood of $x_0$, and $q_2(T,x_0) \neq 0$,
    \item\label{hyp: H3} $q_1(T,\cdot) = q_2(T,\cdot) = 0$ in a neighbourhood of $x_0$, and $P_2(T,x_0) \neq 0$.
\end{enumerate}

Our first result is the following.

\begin{theorem}\label{thm: main thm control}
    Let $T > 0$, and let $x_0 \in \Omega$ be such that one of \ref{hyp: H1}, \ref{hyp: H2} or \ref{hyp: H3} holds. Then, for every nonempty open set $\omega \subset \Omega$ such that $x_0 \notin \overline{\omega}$, system \eqref{stm: control system memory} is not null-controllable at time $T > 0$ from $\omega$.
\end{theorem}

\begin{remark}\label{rmk: hyp restriction}
    Higher order sufficient conditions for the lack of null-controllability of system \eqref{stm: control system memory} can be derived. We only state the first three for simplicity of the presentation. The following sufficient conditions for lack of null-controllability become increasingly harder to state, and could saturate the readability of the present work. Moreover, we do not know how to express the $N$-th sufficient conditions $(H_N)$ in a closed form. \\

    We highlight with precision the points where we restrict to only these first three sufficient conditions \ref{hyp: H1}, \ref{hyp: H2} and \ref{hyp: H3}, and we refer the reader in particular to the footnotes in the proof of Proposition \ref{prop: expansion M2}, and Remark \ref{rmk: restriction N = 2}. For the reader eager to derive the following $(H_N)$, the tools to do so are available in the present work.
\end{remark}

We prove Theorem \ref{thm: main thm control} by disproving the equivalent observability inequality. We introduce the forward adjoint system to system \eqref{stm: control system memory}. Let $T > 0$, 
\begin{align}\label{stm: adjoint system memory}
    \left\{ 
    \begin{array}{llll}
        \partial_t \varphi - \Delta \varphi + \displaystyle \int_0^{t} K(T-\tau,T-t,x) \varphi(\tau,x) \ d\tau = 0, & (t,x) \in (0,T) \times \Omega, \\
        \varphi(t,x) = 0,& (t,x) \in (0,T) \times \partial\Omega, \\
        \varphi(0,x) = \varphi_0 (x), & x \in \Omega, 
    \end{array}
    \right.
\end{align}
where $\varphi_0 \in L^2(\Omega)$.

\begin{definition}\label{def: observability}
     We say that system \eqref{stm: adjoint system memory} is observable at time $T > 0$ from $\omega \subset \Omega$ if and only if there exists some $C > 0$ such that, for every $\varphi_0 \in L^2(\Omega)$, we have
    \begin{align}\label{eqn: observability inequality}
        \|\varphi(T)\|_{L^2(\Omega)} \leq C \|\varphi\|_{L^2((0,T) \times \omega)},
    \end{align}
    where $\varphi$ is the solution of system \eqref{stm: adjoint system memory}.
\end{definition}

Theorem \ref{thm: main thm control} is equivalent to the following.

\begin{theorem}\label{thm: main thm observability}
    Let $T > 0$, and let $x_0 \in \Omega$ be such that one of \ref{hyp: H1}, \ref{hyp: H2} or \ref{hyp: H3} holds. Then, for every nonempty open set $\omega \subset \Omega$ such that $x_0 \notin \overline{\omega}$, system \eqref{stm: adjoint system memory} is not observable at time $T > 0$ from $\omega$.
\end{theorem}

Finally, in the course of proving Theorem \ref{thm: main thm control}, we obtain the tools to prove the following result, which quantifies the loss of regularizing effect of the flow associated with system \eqref{stm: adjoint system memory}. \\

To state this result, we introduce now the following spectral spaces, for every $\sigma \in \mathbb{R}$, denoting by $e_j$ the normalized in norm eigenfunctions of $-\Delta$, 
\begin{align}
    \mathcal{H}^\sigma = \left\{ f = \sum_{j \geq 1} f_j e_j : \ \sum_{j \geq 1} \lambda_j^\sigma |f_j|^2 < \infty \right\}.
\end{align}

Note that with this notation, $L^2(\Omega) = \mathcal{H}^0$, and for every $\sigma > 0$, $\mathcal{H}^\sigma = D((-\Delta)^{\sigma/2})$. For $\sigma < 0$, $\mathcal{H}^\sigma = D((-\Delta)^{\sigma/2})'$, where $D((-\Delta)^{\sigma/2})'$ is the dual of $D((-\Delta)^{\sigma/2})$ with pivot space $L^2(\Omega)$. 

\begin{theorem}\label{thm: main thm regularization}
    Let $T > 0$, and assume that one of \ref{hyp: H1}, \ref{hyp: H2} or \ref{hyp: H3} holds. Then, for any $\sigma > 4$ if \ref{hyp: H1} holds, for any $\sigma > 6$ if \ref{hyp: H2} holds, or for any $\sigma > 7$ if \ref{hyp: H3} holds,
    there exists no constant $C > 0$ such that, for every $\varphi_0 \in L^2(\Omega)$, we have 
    \begin{align}\label{eqn: regularity observability}
        \|\varphi(T) \|_{L^2(\Omega)} \leq C\|\varphi_0\|_{\mathcal{H}^{-\sigma}},
    \end{align}
    where $\varphi$ is the solution of system \eqref{stm: adjoint system memory}.
\end{theorem}

This is to be compared, for instance, with the regularizing effect of the heat semigroup for every $t>0$, \textit{i.e.} $e^{t\Delta} \in \mathcal{L}\left(\mathcal{H}^{-\sigma}; L^2(\Omega) \right)$ for every  $\sigma \geq 0$. 

\begin{remark}\label{rmk: optimality regularization}
    The thresholds of Theorem \ref{thm: main thm regularization} are optimal in the following sense. Assume that $K(t,s,\cdot)$ is compactly supported in $\Omega$ for every $t,s \in [0,T]$. If $q_1(T,\cdot) \not \equiv 0$, respectively if $q_1(T,\cdot) \equiv 0$ on $\Omega$ and $q_2(T,\cdot) \not\equiv 0$, respectively if $q_1(T,\cdot) \equiv q_2(T,\cdot) \equiv 0$ on $\Omega$ and $P_2(T,\cdot) \not\equiv 0$, then \eqref{eqn: regularity observability} holds for every $\sigma \leq 4$, respectively $\sigma \leq 6$, respectively $\sigma \leq 7$. Indeed, all the terms of the decomposition given by our flow decomposition Theorem \ref{thm: flow decomposition} are then bounded from $\mathcal{H}^{-4}$, respectively $\mathcal{H}^{-6}$, respectively $\mathcal{H}^{-7}$, into $L^2(\Omega)$, and the case of smaller $\sigma$ follows from the continuous embedding $\mathcal{H}^{-\sigma} \hookrightarrow \mathcal{H}^{-\sigma_0}$ for $\sigma \leq \sigma_0$. \\

    The reason why this flow decomposition is done for kernels that are compactly supported in space is explained in Section \ref{section: proof strategies}. For kernels that are not compactly supported in $\Omega$, the upper bound requires the invariance of the spaces $\mathcal{H}^{-\sigma}$ under the multiplication by $K$, its derivatives, and functions of both, which fails in general for $\sigma > 2$ because of the boundary conditions (see Lemma \ref{lemma: multiplicator in H-s} and Remark \ref{rmk: multiplication invariance}). Hence, at least additional boundary conditions should be imposed on $K$ for a general kernel. 
\end{remark}

\subsection{Proof strategies}\label{section: proof strategies}

Let us first discuss how to prove Theorem \ref{thm: main thm observability}. The idea is straightforward, although its realization is more tedious. Starting from the Duhamel formula, the solution of system \eqref{stm: adjoint system memory} writes
    \begin{align*}
        \varphi(t) = e^{t\Delta}\varphi_0 - \int_0^t e^{(t-s)\Delta} \left[\int_0^s K(T-\tau,T-s,\cdot)\varphi(\tau,\cdot) \ d\tau \right] \ ds.
    \end{align*} 
The simple observation here is that the integral term does not regularize much. Indeed, substituting the solution itself into the integral term, we have
\begin{align*}
    \begin{aligned}
        \varphi(t) &= e^{t\Delta}\varphi_0 - \int_0^t e^{(t-s)\Delta} \left[\int_0^s K(T-\tau,T-s,\cdot) e^{\tau\Delta}\varphi_0 \ d\tau \right] \ ds \\
        &+ \int_0^t e^{(t-s)\Delta} \left[\int_0^s K(T-\tau,T-s,\cdot) \left( \int_0^\tau e^{(\tau-r)\Delta} \left[ \int_0^r K(T-\rho,T-r,\cdot) \varphi(\rho,\cdot) \ d\rho \right] \ dr \right) \ d\tau \right] \ ds.
    \end{aligned}
\end{align*}

We focus on the first integral term, showing that it does not regularize much, and the mechanisms below applied to the second integral term show that the latter is finitely more regularizing. \\

If $\varphi_0 \in \mathcal{H}^{\sigma}$, then we only have
\begin{align*}
    \int_0^t e^{(t-s)\Delta} \left[\int_0^s K(T-\tau,T-s,\cdot) e^{\tau\Delta}\varphi_0 \ d\tau \right] \ ds \in \mathcal{H}^{\sigma+4},
\end{align*}
and no better in general. This can be seen by   integrating by parts. Indeed, recalling the notation $b(\tau,s, \cdot) = K(T-\tau, T-s, \cdot)$ given in \eqref{eqn: def b qi Pi}, and integrating by parts, the integral in $\tau$ is
\begin{align*}
    \int_0^s b(\tau,s,\cdot) e^{\tau\Delta}\varphi_0 \ d\tau = b(s,s,\cdot) \Delta^{-1} e^{s\Delta}\varphi_0 - b(0,s,\cdot) \Delta^{-1}\varphi_0 - \int_0^s \partial_1 b(\tau,s,\cdot) \Delta^{-1} e^{\tau\Delta}\varphi_0 \ d\tau.
\end{align*}
The second term does not depend on the semigroup, and only belongs to $\mathcal{H}^{\sigma+2}$. Integrating by parts once more, in $s$ this time, we obtain
\begin{align*}
    \begin{aligned}
        \int_0^t e^{(t-s)\Delta} \left[\int_0^s b(\tau,s,\cdot) e^{\tau\Delta}\varphi_0 \ d\tau \right] \ ds &= \Delta^{-1} \left( b(0,t,\cdot) \Delta^{-1}\varphi_0 \right) - e^{t\Delta} \Delta^{-1} \left( b(0,0,\cdot) \Delta^{-1}\varphi_0 \right) \\
        &+ \int_0^t e^{(t-s)\Delta} \left( b(s,s,\cdot) \Delta^{-1} e^{s\Delta}\varphi_0 \right) \ ds \\
        &- \int_0^t \Delta^{-1} e^{(t-s)\Delta} \left( \partial_2 b(0,s,\cdot) \Delta^{-1}\varphi_0 \right) \ ds \\
        &- \int_0^t e^{(t-s)\Delta} \left[ \int_0^s \partial_1 b(\tau,s,\cdot) \Delta^{-1} e^{\tau\Delta}\varphi_0 \ d\tau \right] \ ds.
    \end{aligned}
\end{align*}
The first term writes
\begin{align*}
    \Delta^{-1} \left( b(0,t,\cdot) \Delta^{-1}\varphi_0 \right) = b(0,t,\cdot) \Delta^{-2}\varphi_0 + \left[ \Delta^{-1}, b(0,t,\cdot) \right] \Delta^{-1}\varphi_0 \in \mathcal{H}^{\sigma + 4},
\end{align*}
while all the other terms regularize more. In particular, for $\sigma = -4$, $b(0,t,\cdot)\Delta^{-2}$ sends $\mathcal{H}^{-4}$ into $L^2(\Omega)$, and no better as soon as $b(0,t,\cdot) \neq 0$. On the contrary, for $t > 0$, all the other terms in the expression of $\varphi(t)$ regularize more, and are thus compact from $\mathcal{H}^{-4}$ into $L^2(\Omega)$. \\

Hence, let $(w_k)_k$ be a sequence of smooth functions, with norm $\|w_k\|_{L^2(\Omega)} = 1$, weakly converging to zero in $L^2(\Omega)$, and concentrating near a point $x_0 \in \Omega$ such that $b(0,T,x_0) \neq 0$ (notice that this condition on $b$ corresponds to \ref{hyp: H1}). Choosing as initial states $\varphi_{0,k} := \Delta^2 w_k$, which weakly converge to zero in $\mathcal{H}^{-4}$, we obtain, at time $T > 0$,
\begin{align*}
    \varphi_k(T) = - b(0,T,\cdot) w_k + o_{L^2(\Omega)}(1), \qquad \text{as } k \to + \infty.
\end{align*}
Hence, the left-hand side of the observability inequality stays uniformly bounded from below, while the right-hand side will converge to zero as soon as $x_0 \notin \overline{\omega}$, and observability fails. \\

To derive higher order local sufficient conditions for the lack of observability, assuming that $b(0,T,\cdot) \equiv 0$ in a neighbourhood of $x_0$, one pursues the integrations by parts, thus the decomposition of the flow, from which arise terms behaving, in their principal parts, successively like $\Delta^{-5/2}$, $\Delta^{-3}$, $\Delta^{-7/2}$, $\Delta^{-4}$, $\dots$. We shall note through the proof that the term behaving like $\Delta^{-5/2}$ vanishes at time $T$ as soon as $b(0,T,\cdot) = 0$ in a neighbourhood of $x_0$, so that the next condition arises at the level of $\Delta^{-3}$. \\

Hence, the idea is that, under sufficient conditions on certain functions depending on the memory kernel, the flow of our memory system at time $T$ behaves, in its principal part, like $q(\cdot)\Delta^{-r}$, with $q(x_0) \neq 0$, so that it cannot gain more than $2r$ derivatives. \\

This strategy of flow decomposition in particular reveals the hybrid parabolic-hyperbolic nature of the system with memory: the flow only gains a finite number of derivatives, in contrast with the heat semigroup. \\

On the technical side, the decomposition of the flow involves commutators and multiplication operators. As a consequence, we need at least the multiplication by $K$ and its derivatives to leave the spectral spaces $\mathcal{H}^\sigma$ invariant, for any $\sigma \in \mathbb{Z}$ (see Lemma \ref{lemma: multiplicator in H-s} and Remark \ref{rmk: multiplication invariance}). Thus, to avoid assuming boundary conditions at any order on $K$, we first show in Section \ref{section: Reduction to kernels compactly supported} that we can reduce the analysis to kernels that are compactly supported in space (see Theorem \ref{thm: compactly supported memory}). The flow decomposition (Theorem \ref{thm: flow decomposition}), and the technical results (Section \ref{section: technical lemmas}) needed to obtain it, are then established for such kernels. \\

Theorem \ref{thm: main thm regularization} is proved in the same manner. We test inequality \eqref{eqn: regularity observability} against the solutions $\varphi_k$ given above, so that its left-hand side stays bounded from below, uniformly for $k$ large enough. On the other hand, $\varphi_{0,k}$ weakly converges to $0$ in $\mathcal{H}^{-\sigma_0}$, where $\sigma_0 = 4$, $6$ or $7$, depending on whether \ref{hyp: H1}, \ref{hyp: H2} or \ref{hyp: H3} holds. By the compact embedding $\mathcal{H}^{-\sigma_0} \hookrightarrow \mathcal{H}^{-\sigma}$ for every $\sigma > \sigma_0$, we thus have $\varphi_{0,k} \to 0$ strongly in $\mathcal{H}^{-\sigma}$, so that the right-hand side of \eqref{eqn: regularity observability} tends to $0$. Hence, \eqref{eqn: regularity observability} cannot hold. \\

\begin{figure}[H]
    \centering
    \resizebox{\textwidth}{!}{
\providecommand{\pillow}[4]{%
	\draw [bend left, looseness=0.25] (#1,#2) to (#3,#2);
	\draw [bend left=90, looseness=0.25] (#3,#2) to (#3,#4);
	\draw [bend left, looseness=0.25] (#3,#4) to (#1,#4);
	\draw [bend left=90, looseness=0.25] (#1,#4) to (#1,#2);
}%
\begin{tikzpicture}[x=0.36cm, y=0.36cm]
	\pillow{-18}{4}{-7.5}{-4}
	\pillow{-4.5}{4}{6}{-4}
	\pillow{9}{4}{20.5}{-4}
	\pillow{25.5}{7.5}{35}{1.5}
	\pillow{25.5}{-1.5}{35}{-7.5}

	\node [align=center, font=\small] at (-12.75, 0) {Continuity and\\compactness of\\certain operators\\in spectral spaces\\{\color{black!55}Section \ref{section: technical lemmas}}};
	\node [align=center, font=\small] at (0.75, 0) {Flow decomposition\\for kernels that are\\compactly supported\\in space\\{\color{black!55}Theorem \ref{thm: flow decomposition}}};
	\node [align=center, font=\small] at (14.75, 0) {Lack of regularizing\\effect and\\non-observability\\for kernels that are compactly\\supported in space\\{\color{black!55}Theorem \ref{thm: compactly supported memory}}};
	\node [align=center, font=\small] at (30.25, 4.5) {Lack of\\observability\\{\color{black!55}Theorem \ref{thm: main thm observability}}};
	\node [align=center, font=\small] at (30.25, -4.5) {Lack of\\regularizing effect\\{\color{black!55}Theorem \ref{thm: main thm regularization}}};

	\draw [-stealth] (-6.75, 0) to (-5.25, 0);
	\draw [-stealth] (6.75, 0) to (8.25, 0);
	\draw [-stealth] (21.25, 0) to (22.75, 0) to (22.75, 4.5) to (24.75, 4.5);
	\draw [-stealth] (22.75, 0) to (22.75, -4.5) to (24.75, -4.5);
\end{tikzpicture}}
    \caption{Diagram of the structure of the paper.}
    \label{fig:placeholder}
\end{figure}
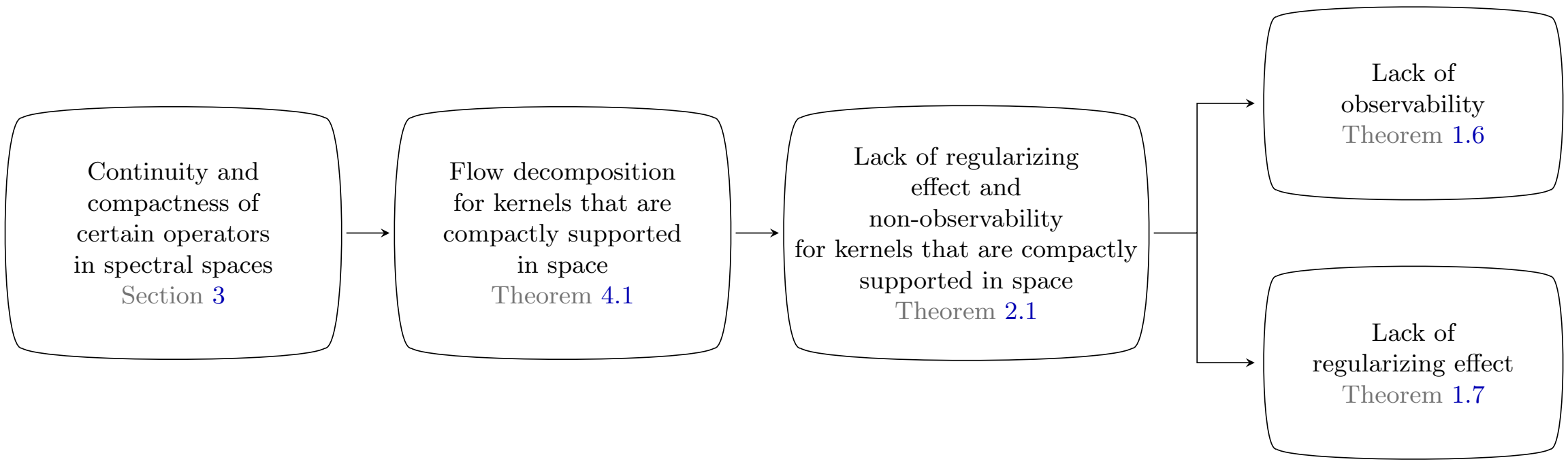

A diagram summarizing our approach is proposed in Figure \ref{fig:placeholder}.

\subsection{Comments on the results and comparison with the literature}\label{section: comments on the results and comparison}

For the memoryless system (\textit{i.e.} $K=0$), null-controllability holds at any time and is now well understood (\cite{lebeau1995controle,fursikov1996imanuvilov,fattorini1971exact}). However, in the presence of a memory term, null-controllability generically fails. \\

The pioneering works are as follows. First, approximate controllability is proved by Barbu and Iannelli in \cite{barbu2000controllability}, with $A=\Delta$ and $K(t,s,x) = -a(t-s)$ for completely monotone kernels. Then, regarding null-controllability, pioneering results are due to Ivanov and Pandolfi in \cite{ivanov2009heat}, and to Guerrero and Imanuvilov in \cite{guerrero2013remarks}, both with $K = 1$ and $A = \Delta$. In \cite{ivanov2009heat}, they proved the lack of \textit{null-controllability to rest} on $\Omega = (0,1)$, \textit{i.e.} $y(T) = \int_0^T y(s,x) \ ds = 0$, when controlling through one endpoint, while in \cite{guerrero2013remarks} they treat the lack of null-controllability in any dimension with boundary controls. We also cite \cite{zhou2014interior}, which proves approximate controllability and the lack of null-controllability with interior controls for $K \equiv a \in \mathbb{R} \setminus \{0\}$ and $A = \operatorname{Id}$.\\

Since these pioneering works, the literature has focused on space-independent kernels of time convolution type $K(t,s,x) = M(t-s)$ (see \textit{e.g.} \cite{chaves2017controllability, wang2022flow, wang2024observability, halanay2012lack, halanay2015approximate, pandolfi2009riesz, pandolfi2014systems}), which are convenient since they are diagonal in a Hilbert basis of eigenfunctions of $\Delta$, and left the general cases open. The techniques range from the moment method, to disproving the equivalent observability inequality, to the flow decomposition of \eqref{eqn: controlled equation}, and the analysis of the de-regularizing effect of the memory relative to the heat semigroup. For a thorough analysis of the lack of regularizing effect phenomenon, we refer in particular to \cite{wang2022flow, wang2024observability}. \\

In the general setting of \eqref{eqn: controlled equation}, with $A = \operatorname{Id}$, null-controllability is proved in \cite{tao2016null} and \cite{allal2020null}, the latter in the presence of an inverse-square potential. Both works assume that the kernel vanishes at time $ T > 0$, at speed paralleling the form of the time-dependent part of a Carleman weight (namely, $|K|\exp(c/(T-t)^k) \in L^\infty$, for some $k \geq 1$). \\

\textbf{Interpretation of our results.} In view of the proof strategy given in Section \ref{section: proof strategies}, the lack of regularizing effect and of null-controllability can be understood as follows: they come from the fact that the solution at time $t = T > 0$ remembers, locally, its lack of regularity at $t = 0$, which has been reinjected into the solution by the memory kernel. Under sufficient conditions, the memory kernel, through functions depending on it, transports weakly regular initial states to states at time $T$ which are only finitely more regular near the points where these conditions hold. A lack of regularity of the initial state away from the observation set $\omega$ thus persists at the final time $T$, and can neither be observed from $\omega$ nor, dually, be compensated by controls supported in $\omega$. \\

Indeed, the memory part of the solution (the integral term in the Duhamel formula) integrates in time, at least twice, the past values of the solution, and in particular the solution of the memoryless heat equation. Once through $e^{\tau \Delta}$ down to $\tau = 0$, and once more through $e^{(t-s) \Delta}$ up to $s=t$. The regularizing effect of the heat semigroup integrated down to $0$ is singular in the sense that each time integration of the semigroup gains only two derivatives through $\Delta^{-1}$, and no more. Under sufficient conditions on the kernel, and in particular under one of the assumptions \ref{hyp: H1}, \ref{hyp: H2}, \ref{hyp: H3}, the resulting poorly regularizing terms remain at time $T > 0$ multiplied by functions of the memory kernel. These terms do not diffuse, but propagate with zero speed, reflecting the hyperbolic nature of the equation. \\

Observe that if the memory kernel and its derivatives vanish at time $t = T$, uniformly in $(s,x) \in [0,T] \times \Omega$, which is in particular the case if the kernel is smooth and vanishes sufficiently fast as $t \rightarrow T$, then the weakly regular initial states are no longer transported, with only a finite gain of derivatives, up to $T$. In this case, we can no longer conclude on the lack of regularizing effect and of null-controllability. This is consistent with the positive null-controllability results of \cite{allal2020null,tao2016null}. \\

\textbf{Kernels of time-convolution type.} Assume that $K(t,s,x) = M(t-s)$. Then our assumptions match the sufficient conditions for the lack of null-controllability of the literature (see, \textit{e.g.}, \cite{wang2024observability, pandolfi2021systems, halanay2015approximate, halanay2012lack}). In fact, since $M$ commutes with $\Delta$, our computations can recover the whole hierarchy of sufficient conditions for the lack of null-controllability. The main difficulty in the present paper when the kernel depends on $x$ is that it does not commute with powers of the Laplacian. \\ 

\textbf{Moving controls.} As a corollary of our results, a necessary condition on the control zone to obtain null-controllability at time $T > 0$ is, allowing the control zone to move, the following: every point $x_0 \in \Omega$ at which one of \ref{hyp: H1}, \ref{hyp: H2}, or \ref{hyp: H3} holds must belong to $ \overline{\bigcup_{t \in [0,T]} \omega(t)}$. Supposedly, the same holds for any higher-order condition that can be derived from the present work (see Remarks \ref{rmk: hyp restriction} and \ref{rmk: restriction N = 2}). \\

In the case $K(t,s,x) = M(t-s)$, \ref{hyp: H1} becomes $M(T) \neq 0$, and as soon as this is verified, the necessary condition is $\Omega \subset \overline{\bigcup_{t \in [0,T]} \omega(t)}$. This is essentially \cite[Point 2 of Assumption 4.1]{chaves2017controllability} for kernels $M$ of exponential type (in \cite{chaves2017controllability}, they obtain memory-type null-controllability, see the next point below). For analytic kernels of time convolution type, we know from \cite{wang2024observability} that null-controllability is equivalent to every point of $\Omega$ being covered by the moving control zone during a time bounded from below uniformly. We also refer the reader to, \textit{e.g.}, \cite{chaves2017controllability, chaves2014null} for controllability results for systems with memory, with moving controls and space-independent memory kernels, and notably to \cite{kunisch2018one} for the monodomain model of cardiac electrophysiology discussed in the introduction, where the FitzHugh--Nagumo and Rogers--McCulloch models are written as parabolic equations with an exponential memory kernel and controlled with moving controls.\\

\textbf{Memory-type null-controllability.} However, the notion of null-controllability discussed above is too weak for memory-type equations. Indeed, due to the memory term, once the state reaches zero at $t = T$, it does not necessarily remain at rest for $t > T$ in the absence of control. A necessary condition for the state to stay at rest is the so-called \textit{memory-type null-controllability}, which requires that both the state and the memory are driven to zero in time $T$. Note that this condition is not sufficient in general, since staying at rest implies that the memory term must vanish for any $t \geq T$. This notion of memory-type null-controllability was formalized in \cite{chaves2017controllability}. \\

\textbf{Extension of the results.} By Section \ref{section: Reduction to kernels compactly supported}, it suffices to extend Theorem \ref{thm: compactly supported memory}. Since our assumptions are local, and since the technical results of Section \ref{section: technical lemmas} are only applied to functions concentrating near a point $x_0 \notin \overline{\omega}$, our results should extend to other positive self-adjoint operators with compact resolvent, allowed to degenerate or be singular on a closed set of null measure (\textit{e.g.} Grushin-type operators, or $\partial_x(x^\alpha\partial_x)$, or $\Delta + c/|x|^2$), by choosing $x_0$ in the elliptic region. Alternatively, Section \ref{section: technical lemmas}, which contains the technical lemmas, could be analogously adapted to more general operators, for instance to operators that are nowhere elliptic, such as sub-Laplacians on the Heisenberg group. \\

Finally, the case $A = \Delta$ in \eqref{eqn: controlled equation} can be treated by analogous computations, with slightly modified assumptions and initial states, since the techniques of this paper extend to this case without much difficulty. This can be formally verified with the computations of Section \ref{section: proof strategies}. This would in particular address a question raised in \cite[Section 6]{wang2022flow} about memory terms in the principal part of the operator. Note however that, for $A = \Delta$, the Laplacian acts on the whole memory term in the adjoint system, which reads
\begin{align*}
    \partial_t \varphi - \Delta \varphi + \Delta \int_0^t K(T-\tau,T-t,x)\,\varphi(\tau,x) \ d\tau = 0.
\end{align*}
From the sole point of view of observability, the techniques of the present work can also deal with a memory term of the form $\int_0^t K(T-\tau,T-t,x)\,\Delta\varphi(\tau,x) \ d\tau$.\\

\textbf{Other systems with memory and related systems.} We conclude this section by referring the reader to the control analysis of other types of equations with memory, and related equations for which similar phenomena occur: heat equation with hyperbolic memory kernel (see \textit{e.g.} \cite{fu2009controllability}), wave equations with memory (see \textit{e.g.} \cite{lu2017null, biccari2019null}), Stokes and viscoelasticity (see \textit{e.g.} \cite{fernandez2020non, maity2019lack, doubova2012control, chaves2014null}), equations of Sobolev-Galpern type (see \textit{e.g.} \cite{CHAVESSILVA20201633}), coupled parabolic-transport systems (see \textit{e.g.} \cite{beauchard2020null, koeniglissyparabtransp, ahamed2022lack}), and damped wave equations (see \textit{e.g.} \cite{martin2013null}).

\subsection{Structure of the paper}\label{section: structure of the paper}

The rest of our paper is organized as follows: 

\begin{enumerate}
    \item Section \ref{section: Reduction to kernels compactly supported} reduces the technical analysis of the proofs of Theorems \ref{thm: main thm observability} and \ref{thm: main thm regularization} to the case of kernels that are compactly supported in $\Omega$ (Theorem \ref{thm: compactly supported memory}), and proves them both assuming the latter. 
    \item Section \ref{section: technical lemmas} contains all the technical lemmas needed to prove the intermediate result of Theorem \ref{thm: compactly supported memory}.
    \item Section \ref{section: flow decomposition and proofs} is dedicated to the flow decomposition in the case of kernels that are compactly supported in $\Omega$ (see Theorem \ref{thm: flow decomposition}), which is then used, together with the results of Section \ref{section: technical lemmas}, to prove Theorem \ref{thm: compactly supported memory}.
\end{enumerate}

The following diagram summarizes how our main results are thus obtained. 

\section{Reduction to kernels compactly supported in space, and proofs of our main results}\label{section: Reduction to kernels compactly supported}

We introduce the following sequence of functions. Let $\rho \in C_c^\infty(B(0,1))$ with $\|\rho\|_{L^2(\mathbb{R}^d)} = 1$. Given $x_0 \in \Omega$, we set, for every $k \geq 1$,
\begin{align}\label{eqn: def wk}
    w_k(x) := k^{d/2}\rho \left( k(x-x_0)\right).
\end{align}
For $k$ large enough, $w_k \in C_c^\infty(B(x_0,1/k)) \subset C_c^\infty(\Omega)$ and $\|w_k\|_{L^2(\Omega)} = 1$. Moreover, $w_k \rightharpoonup 0$ in $L^2(\Omega)$. 

\subsection{An intermediate result for kernels that are compactly supported in space}

The following theorem reduces the technicalities of the proofs of Theorems \ref{thm: main thm observability} and \ref{thm: main thm regularization} to the case of kernels that are compactly supported in space, and we prove Theorems \ref{thm: main thm observability} and \ref{thm: main thm regularization} from it.

\begin{theorem}\label{thm: compactly supported memory}
    Let $T > 0$, and assume that there exists a compact set $\mathcal{S} \subset \Omega$ such that $\operatorname{Supp} K(t,s,\cdot) \subset \mathcal{S}$ for every $t,s \in [0,T]$. Assume also that one of the assumptions \ref{hyp: H1}, \ref{hyp: H2} or \ref{hyp: H3} holds, and let $x_0 \in \Omega$ be given by this assumption (necessarily, $x_0 \in \mathcal{S}$) and $w_k$ be given by \eqref{eqn: def wk}. Consider the sequence of initial states given by
    \begin{align}\label{eqn: def phi0k}
        \varphi_{0,k} :=
        \left\{
        \begin{array}{ll}
            \Delta^2 w_k, & \text{if \ref{hyp: H1} holds,} \\[6pt]
            \Delta^3 w_k, & \text{if \ref{hyp: H2} holds,} \\[6pt]
            k^{-1}\Delta^4 w_k, & \text{if \ref{hyp: H3} holds.}
        \end{array}
        \right.
    \end{align}
    Then, there exists $C > 0$ such that the associated solutions $\varphi_k$ of system \eqref{stm: adjoint system memory} satisfy, for every $k$ large enough,
    \begin{align}\label{eqn: left-side observability compact case}
        \| \varphi_k(T)\|_{L^2(\Omega)} \geq C,
    \end{align}
    and, for every open set $\mathcal{O} \subset \Omega$ such that $x_0 \notin \overline{\mathcal{O}}$,
    \begin{align}\label{eqn: right-side observability compact case}
        \|\varphi_k\|_{L^2((0,T) \times \mathcal{O})} \rightarrow 0, \quad \text{as } k \to + \infty.
    \end{align}
    In particular, the conclusions of Theorems \ref{thm: main thm observability} and \ref{thm: main thm regularization} are true for such memory kernels. 
\end{theorem}

\subsection{Proofs of the main results: Theorems \ref{thm: main thm observability} and \ref{thm: main thm regularization}}

We can now prove Theorems \ref{thm: main thm observability} and \ref{thm: main thm regularization} using Theorem \ref{thm: compactly supported memory}. 

\begin{proof}[Proof of Theorem \ref{thm: main thm observability}]
    Let $x_0 \in \Omega$ and $U$ a neighbourhood of $x_0$ be such that one of the assumptions \ref{hyp: H1}, \ref{hyp: H2} or \ref{hyp: H3} holds at $x_0$ and on $U$. Let also $\omega \subset \Omega$ be an open set such that $x_0 \notin \overline{\omega}$, and $r > 0$ be such that $\overline{B(x_0,r)} \subset \Omega$. \\
    
    Let $\chi \in C_c^\infty(\Omega)$, with $\chi(x) \in [0,1]$, and $\chi = 1$ on $B(x_0,r)$. We have $K = \chi K + (1-\chi)K$, and it is clear that the kernel $\chi K$ satisfies the same assumption as $K$ at $x_0$, and in the possibly smaller neighbourhood $U \cap B(x_0,r)$ of this point. \\

    Let $(\varphi_{0,k})$ be given by \eqref{eqn: def phi0k}. Denote by $\psi_k$ the associated solutions of system \eqref{stm: adjoint system memory} with kernel $K$, and by $\varphi_k$ those with kernel $\chi K$, with the same initial states. Then, $D_k := \psi_k - \varphi_k$ solves
    \begin{align*}
        \partial_t D_k - \Delta D_k + \displaystyle \int_0^{t} K(T-\tau,T-t,x) D_k(\tau,x) \ d\tau = -\displaystyle \int_0^{t} (1-\chi)K(T-\tau,T-t,x) \varphi_k(\tau,x) \ d\tau,
    \end{align*}
    with $D_k(0) = 0$, and with homogeneous Dirichlet boundary conditions. Classical energy estimates thus give
    \begin{align}\label{eqn: energy estimate Dk}
        \sup_{t \in [0,T]} \|D_k(t)\|_{L^2(\Omega)} \leq C(K) \int_0^T \|(1-\chi)\varphi_k(\tau) \|_{L^2(\Omega)} \ d\tau \leq C(K) \sqrt{T} \|\varphi_k\|_{L^2((0,T) \times (\Omega \setminus B(x_0,r)))}.
    \end{align}
    By Theorem \ref{thm: compactly supported memory} applied with kernel $\chi K$ instead of $K$, and with $\mathcal{O} = \Omega \setminus \overline{B(x_0,r)}$, we have, on the one hand from \eqref{eqn: energy estimate Dk}, that
    \begin{align}\label{eqn: estimate sup Dk}
        \sup_{t \in [0,T]} \|D_k(t)\|_{L^2(\Omega)} \to 0, \quad \text{as } k \to + \infty,
    \end{align}
    and on the other hand that
    \begin{align}\label{eqn: estimate lower bound phik}
        \|\varphi_k(T)\|_{L^2(\Omega)} \geq C, \quad \text{for any $k$ large enough.}
    \end{align}
    It thus follows from \eqref{eqn: estimate sup Dk} and \eqref{eqn: estimate lower bound phik} that, for any $k$ large enough,
    \begin{align}\label{eqn: estimate lower bound psik}
        \|\psi_k(T)\|_{L^2(\Omega)} \geq \|\varphi_k(T)\|_{L^2(\Omega)} - \|D_k(T)\|_{L^2(\Omega)} \geq C/2.
    \end{align}
    On the other hand, by Theorem \ref{thm: compactly supported memory} with kernel $\chi K$ instead of $K$ and with $\mathcal{O} = \omega$, and using \eqref{eqn: estimate sup Dk}, we have
    \begin{align}\label{eqn: estimate local upper bound psik}
        \|\psi_k\|_{L^2((0,T) \times \omega)} \leq \|\varphi_k\|_{L^2((0,T) \times \omega)} + \sqrt{T} \sup_{t \in [0,T]} \|D_k(t)\|_{L^2(\Omega)} \to 0, \qquad \text{as } k \to + \infty.
    \end{align}
    Thus, combining \eqref{eqn: estimate lower bound psik} with \eqref{eqn: estimate local upper bound psik}, the observability inequality \eqref{eqn: observability inequality} cannot hold.
\end{proof}

\begin{proof}[Proof of Theorem \ref{thm: main thm regularization}]

    Let $x_0$, $\chi$, $(\varphi_{0,k})$ and $(\psi_k)$ be as in the proof of Theorem \ref{thm: main thm observability}. As shown there, we have 
    \begin{align}\label{eqn: lower bound psik reg}
        \|\psi_k(T)\|_{L^2(\Omega)} \geq C/2,
    \end{align}
    for every $k$ large enough. \\

    Set $\sigma_0 := 4$, $6$ or $7$, depending on whether \ref{hyp: H1}, \ref{hyp: H2} or \ref{hyp: H3} holds. By \eqref{eqn: def phi0k}, since $w_k \rightharpoonup 0$ in $L^2(\Omega)$, then $\varphi_{0,k}$ converges weakly to $0$ in $\mathcal{H}^{-\sigma_0}$. \\
    
    Since the embedding $\mathcal{H}^{-\sigma_0} \hookrightarrow \mathcal{H}^{-\sigma}$ is compact for every $\sigma > \sigma_0$, we obtain  
    \begin{align}\label{eqn: upper bound phi0k reg}
        \|\varphi_{0,k}\|_{\mathcal{H}^{-\sigma}} \to 0, \quad \text{as } k \to + \infty.
    \end{align}
    
    Hence, combining \eqref{eqn: lower bound psik reg} with \eqref{eqn: upper bound phi0k reg}, inequality \eqref{eqn: regularity observability} cannot hold.
\end{proof}

\section{Technical results}\label{section: technical lemmas}

In this section, we present some technical results that will be of use in the proofs of our main results.

\subsection{Preparation}

We start by recalling the well-known Leibniz formula, and the Poincaré inequality. 

\begin{lemma}\label{lemma: leibniz formula}
Let $f \in C^\infty(\Omega)$. For every $\gamma \in \mathbb{N}^d$ and $v \in H^{|\gamma|}_{\mathrm{loc}}(\Omega)$, and for every $j \in \mathbb{N}$ and $v \in H^{2j}_{\mathrm{loc}}(\Omega)$, we have respectively, in the sense of distributions on $\Omega$,
\begin{align*}
        \partial^\gamma (fv) = \sum_{\beta \leq \gamma} \binom{\gamma}{\beta} \partial^\beta f \, \partial^{\gamma - \beta} v, \quad \text{and} \quad \Delta^j (fv) = \sum_{|\alpha| = j} \frac{j!}{\alpha!} \sum_{\beta \leq 2\alpha} \binom{2\alpha}{\beta}  \partial^\beta f  \partial^{2\alpha - \beta} v,
\end{align*}
where, for multi-indices $\alpha, \beta, \gamma \in \mathbb{N}^d$, we write $\alpha! = \alpha_1! \cdots \alpha_d!$ and $\binom{\gamma}{\beta} = \prod_{i=1}^d \binom{\gamma_i}{\beta_i}$.
\end{lemma}

\begin{lemma}\label{lemma: Poincaré inequality} For every $f \in H_0^1(\Omega)$, we have 
\begin{align}\label{eqn: Poincaré inequality}
    \|f\|_{L^2(\Omega)} \leq \frac{1}{\sqrt{\lambda_1}} \|\nabla f\|_{L^2(\Omega)},
\end{align}
where we recall that $\lambda_1 > 0$ is the first eigenvalue of $(-\Delta,D(-\Delta))$.
\end{lemma}

The next lemma is the basis of all the subsequent lemmas. It states that multiplication by a smooth compactly supported function preserves the spectral spaces $\mathcal{H}^\sigma$, and more generally that the operator $f \partial^\mu$ maps $\mathcal{H}^\sigma$ into $\mathcal{H}^{\sigma - |\mu|}$. 

\begin{lemma}\label{lemma: multiplicator in H-s}
    Let $f \in C_c^\infty(\Omega)$, $\sigma \in \mathbb{Z}$, and $\mu \in \mathbb{N}^d$. The operator
    \begin{align}
        \mathcal{M}_{f,\mu} :  u \mapsto f \partial^\mu u 
    \end{align}
    belongs to $\mathcal{L} \left( \mathcal{H}^{\sigma}; \mathcal{H}^{\sigma - |\mu|} \right)$, and there exists $C(\Omega,\sigma,\mu) > 0$ such that 
    \begin{align}
        \|\mathcal{M}_{f,\mu} \|_{\mathcal{L} \left( \mathcal{H}^{\sigma}; \mathcal{H}^{\sigma - |\mu|} \right)} \leq C(\Omega,\sigma,\mu)\|f \|_{W^{|\sigma| + |\mu|,\infty}}.
    \end{align}
\end{lemma}

\begin{remark}\label{rmk: multiplication invariance}
    For $\sigma \in \{-2,\dots,2\}$ and $\mu = 0$, Lemma \ref{lemma: multiplicator in H-s} holds without assuming that $f$ is compactly supported, but under the sole assumption that $f \in W^{|\sigma|,\infty}(\Omega)$. Indeed, $\mathcal{H}^0 = L^2(\Omega)$, $\mathcal{H}^1 = H^1_0(\Omega)$ and $\mathcal{H}^2 = H^2(\Omega) \cap H^1_0(\Omega)$ only involve the homogeneous Dirichlet boundary condition, which is preserved by the multiplication by $f$, so that these spaces are invariant under the multiplication by any $f \in W^{|\sigma|,\infty}(\Omega)$. The cases $\sigma \in \{-2,-1\}$ are treated by duality. For $|\sigma| \geq 3$, one should impose boundary conditions on $f$. \\

    The compact support assumptions made on the functions involved in the subsequent lemmas of Section \ref{section: technical lemmas} comes from their use of Lemma \ref{lemma: multiplicator in H-s}, so that the above discussion applies to them as well.
\end{remark}

\begin{proof}
 We shall use the following two standard facts: 
    \begin{itemize}
    \item First, since $\Omega$ is smooth, by elliptic regularity, for every $k\in\mathbb{N}$, we have $\mathcal{H}^k\subset H^k(\Omega)$, and there exists $C(\Omega,k)>0$ such that
\begin{align}\label{eqn: elliptic regularity spectral}
    \|\psi\|_{H^k(\Omega)}\leq C(\Omega,k)\|\psi\|_{\mathcal{H}^k}, \qquad  \text{for every } \psi \in \mathcal{H}^k.
\end{align}
\item Second, for every $k\in\mathbb{N}$, if $g\in H^k(\Omega)$ has compact support in $\Omega$, then $g \in \mathcal{H}^k$, and there exists $C(k)>0$ such that
\begin{align}\label{eqn: compact support spectral}
    \|g\|_{\mathcal{H}^k}\leq C(k)\|g\|_{H^k(\Omega)}.
\end{align}
\end{itemize}

Let $\sigma \in \mathbb{Z}$, $\mu \in \mathbb{N}^d$. We first treat the case $\sigma \leq 0$, and then the case $\sigma>0$.\\

\textit{First case: $\sigma \leq 0$.} Let us write $\sigma = - \ell$, $\ell \in \mathbb{N}$. Assume for now that there exists some $C_1(\Omega,\ell,\mu) > 0$ such that, for every $v \in \mathcal{H}^{\ell + |\mu|}$, we have
    \begin{align}\label{eqn: lemma multiplicator i}
        \|\partial^\mu (fv)\|_{\mathcal{H}^\ell} \leq C_1(\Omega,\ell,\mu) \|f \|_{W^{\ell + |\mu|,\infty}} \|v\|_{\mathcal{H}^{\ell + |\mu|}}.
    \end{align}
    Letting $u \in \mathcal{H}^{-\ell}$ and $v \in \mathcal{H}^{\ell + |\mu|}$, we have 
    \begin{align*}
        \left| \langle f \partial^\mu u, v\rangle_{\mathcal{H}^{-\ell - |\mu|},\mathcal{H}^{\ell + |\mu|}} \right| &= \left| \langle u, \partial^\mu (fv) \rangle_{\mathcal{H}^{-\ell},\mathcal{H}^{\ell}}\right| \\
        &\leq \|u\|_{\mathcal{H}^{-\ell}} \|\partial^\mu (fv)\|_{\mathcal{H}^{\ell}} \\
        &\leq C_1(\Omega,\ell,\mu) \|u\|_{\mathcal{H}^{-\ell}} \|f \|_{W^{\ell + |\mu|,\infty}} \|v\|_{\mathcal{H}^{\ell + |\mu|}},
    \end{align*}
    which concludes the case $\sigma = -\ell$. \\
    
    We now show that for any $v \in \mathcal{H}^{\ell + |\mu|}$, we have $\partial^\mu (fv) \in \mathcal{H}^{\ell}$ with the corresponding estimate \eqref{eqn: lemma multiplicator i}. Let $v \in \mathcal{H}^{\ell + |\mu|}$. By \eqref{eqn: elliptic regularity spectral}, we have that $v \in H^{\ell + |\mu|}(\Omega)$. Since $f \in C_c^\infty(\Omega)$, we have $fv \in H^{\ell + |\mu|}(\Omega)$. Applying the Leibniz formula of Lemma \ref{lemma: leibniz formula}, we have, for every multi-index $\alpha$ with $|\alpha| \leq \ell$,
    \begin{align*}
        \partial^\alpha \partial^\mu(fv) = \sum_{\beta \leq \alpha + \mu} \binom{\alpha + \mu}{\beta} \partial^{\alpha + \mu - \beta} f \partial^\beta v, 
    \end{align*}
    so that, for some $C > 0$ that depends only on $\ell$ and $\mu$, 
    \begin{align}\label{eqn: lemma multiplicator ii}
        \left\| \partial^\alpha \partial^\mu(fv) \right\|_{L^2(\Omega)} \leq \sum_{\beta \leq \alpha + \mu} \binom{\alpha + \mu}{\beta} \left\| \partial^{\alpha + \mu - \beta} f \right\|_{L^\infty(\Omega)} \left\|\partial^\beta v \right\|_{L^2(\Omega)} \leq C \left\| f \right\|_{W^{\ell+|\mu|,\infty}(\Omega)} \left\| v \right\|_{H^{\ell + |\mu|}(\Omega)}.
    \end{align}
    Hence, summing the above estimate \eqref{eqn: lemma multiplicator ii} over $|\alpha| \leq \ell$, and using \eqref{eqn: elliptic regularity spectral} with $\psi = v$ and $k = |\mu| + \ell$, we have, for some $C' > 0$ that depends only on $\ell$, $\mu$, and $\Omega$,
    \begin{align}\label{eqn: lemma multiplicator iii}
         \left\| \partial^\mu(fv) \right\|_{H^\ell(\Omega)} \leq C' \left\| f \right\|_{W^{\ell+|\mu|,\infty}(\Omega)} \left\| v \right\|_{\mathcal{H}^{\ell + |\mu|}}.
    \end{align}
    Since $\partial^\mu(fv)$ has compact support, we can use \eqref{eqn: compact support spectral} with $g = \partial^\mu(fv)$ and $k = \ell$, which, combined with \eqref{eqn: lemma multiplicator iii}, proves \eqref{eqn: lemma multiplicator i} and concludes the first case. \\

    \textit{Second case: $\sigma > 0$.}
    Let $u\in\mathcal{H}^{\sigma}$. By \eqref{eqn: elliptic regularity spectral}, we have $u\in H^{\sigma}(\Omega)$, with $\|u\|_{H^{\sigma}(\Omega)}\leq C(\Omega,\sigma)\|u\|_{\mathcal{H}^{\sigma}}$, so that $f\partial^\mu u$ is a well-defined distribution.\\

    Assume first that $|\mu|\leq\sigma$. Similarly to the first case, by the Leibniz formula, $f\partial^\mu u\in H^{\sigma-|\mu|}(\Omega)$ has compact support in $\Omega$, with
\begin{align*}
    \|f\partial^\mu u\|_{H^{\sigma-|\mu|}(\Omega)}\leq C(\sigma,\mu)\|f\|_{W^{\sigma-|\mu|,\infty}}\|u\|_{H^{\sigma}(\Omega)}.
\end{align*}
Hence, by \eqref{eqn: compact support spectral} with $k=\sigma-|\mu|$ and \eqref{eqn: elliptic regularity spectral}, we obtain
\begin{align*}
    \|f\partial^\mu u\|_{\mathcal{H}^{\sigma-|\mu|}}\leq C(\Omega,\sigma,\mu)\|f\|_{W^{\sigma-|\mu|,\infty}}\|u\|_{\mathcal{H}^{\sigma}},
\end{align*}
which concludes the second case if $|\mu| \leq \sigma$. \\

Assume now that $|\mu|>\sigma$. We write $\mu=\mu_1+\mu_2$, $\mu_1,\mu_2 \in \mathbb{N}^d$, with $|\mu_2|=\sigma$. Note that $\sigma - |\mu| = - |\mu_1|$. We also set $w:=\partial^{\mu_2}u$, which belongs to $L^2(\Omega)$ since $u \in H^\sigma$, with $\|w\|_{L^2(\Omega)}\leq C(\Omega,\sigma)\|u\|_{\mathcal{H}^{\sigma}}$. Moreover, with this notation, $f\partial^\mu u=\mathcal{M}_{f,\mu_1}w$. \\

Hence, by the first case applied with $\sigma=0$, $\mu_1$ instead of $\mu$, and $w\in\mathcal{H}^0$ instead of $u$, and since $-|\mu_1|=\sigma-|\mu|$, we obtain
\begin{align*}
    \|f\partial^\mu u\|_{\mathcal{H}^{\sigma-|\mu|}}&=\|\mathcal{M}_{f,\mu_1}w\|_{\mathcal{H}^{-|\mu_1|}}\\
    &\leq C(\Omega,\mu_1)\|f\|_{W^{|\mu_1|,\infty}}\|w\|_{L^2(\Omega)}\leq C(\Omega,\sigma,\mu)\|f\|_{W^{|\mu|-\sigma,\infty}}\|u\|_{\mathcal{H}^{\sigma}}.
\end{align*}    
This concludes the second case if $|\mu| > \sigma$, and the proof.
\end{proof}

\subsection{Integration by parts formulas}

\begin{lemma}\label{lemma: ibp 1}
    Let $t > 0$, $\sigma \in \mathbb{Z}$, and $N \in \mathbb{N} \setminus \{0\}$. Let $g \in C^N([0,t]; \mathcal{H}^\sigma)$. Then, for every $m \in \{ 1, \dots, N\}$, we have, in $\mathcal{H}^\sigma$,
    \begin{align}\label{eqn: expansion ibp 1}
            \int_0^t e^{(t-s)\Delta} g(s)  \ ds = e^{t\Delta} \left[ \sum_{i=1}^m \Delta^{-i}\partial_s^{i-1}g(0)  \right] - \sum_{i=1}^m \Delta^{-i}\partial_s^{i-1}g(t)  +  \int_0^t \Delta^{-m} e^{(t-s)\Delta} \partial_s^m g(s)  \ ds.
    \end{align}
\end{lemma}

\begin{proof}
    Integrating by parts using the formula
    \begin{align}\label{eqn: ibp formula i}
        \frac{d}{ds}\left( \Delta^{-1}e^{(t-s)\Delta} g(s)\right) = -e^{(t-s)\Delta} g(s) + \Delta^{-1} e^{(t-s)\Delta} \partial_s g(s),
    \end{align}
    which holds in $\mathcal{H}^\sigma$ for any $g \in C^1\left( [0,t];\mathcal{H}^\sigma\right)$ since $\Delta$ generates a contraction semigroup on $\mathcal{H}^\sigma$ with domain $\mathcal{H}^{\sigma + 2}$, we have 
    \begin{align*}
        \int_0^t e^{(t-s)\Delta} g(s)  \ ds = \left[ - \Delta^{-1} e^{(t-s)\Delta} g(s)  \right]_{s=0}^{s=t} + \int_0^t \Delta^{-1} e^{(t-s)\Delta} \partial_s g(s)  \ ds.
    \end{align*}  
    Expanding the first term and using that $e^{t\Delta}$ commutes with $\Delta^{-1}$ shows that \eqref{eqn: expansion ibp 1} is true for $m=1$. Let now $m \in \{ 2, \dots, N\}$, and assume that 
    \begin{align}\label{eqn: recurrence ibp i}
            \int_0^t e^{(t-s)\Delta} g(s)  \ ds &= e^{t\Delta} \left[ \sum_{i=1}^{m-1} \Delta^{-i}\partial_s^{i-1}g(0)  \right] - \sum_{i=1}^{m-1} \Delta^{-i}\partial_s^{i-1}g(t) +  \int_0^t \Delta^{-(m-1)} e^{(t-s)\Delta} \partial_s^{m-1} g(s)  \ ds.
    \end{align}
    We show that \eqref{eqn: expansion ibp 1} holds. Using that $\Delta^{-(m-1)}$ commutes with the integral sign, and integrating by parts again using the formula \eqref{eqn: ibp formula i}, we have 
    \begin{align*}
        &\int_0^t \Delta^{-(m-1)} e^{(t-s)\Delta} \partial_s^{m-1} g(s)  \ ds = \Delta^{-(m-1)} \int_0^t  e^{(t-s)\Delta} \partial_s^{m-1} g(s)  \ ds \\
        &= \Delta^{-(m-1)} \left[ - \Delta^{-1} e^{(t-s)\Delta} \partial_s^{m-1} g(s)  \right]_{s=0}^{s=t} + \Delta^{-(m-1)} \int_0^t \Delta^{-1} e^{(t-s)\Delta} \partial_s^m g(s)  \ ds \\
        &=  \left[ - \Delta^{-m} e^{(t-s)\Delta} \partial_s^{m-1} g(s)  \right]_{s=0}^{s=t} +  \int_0^t \Delta^{-m} e^{(t-s)\Delta} \partial_s^m g(s)  \ ds.
    \end{align*}
    Substituting this into \eqref{eqn: recurrence ibp i} and using that $e^{t\Delta}$ commutes with $\Delta^{-m}$ proves \eqref{eqn: expansion ibp 1} and concludes the proof. 
\end{proof}

\begin{lemma}\label{lemma: ibp 2}
    Let $s > 0$, $j \in \mathbb{N}$, $\sigma \in \mathbb{Z}$, and $N \in \mathbb{N} \setminus \{0\}$. Let $g \in C^N\left([0,s]; W^{k,\infty}(\Omega)\right)$, where $k = |\sigma + 2j| + 2$, be such that $g(\tau) \in C_c^\infty(\Omega)$ for every $\tau \in [0,s]$. Then, for every $m \in \{ 1, \dots, N\}$ and every $\varphi_0 \in \mathcal{H}^\sigma$, we have, in $\mathcal{H}^{\sigma + 2j}$,
    \begin{align}\label{eqn: expansion ibp 2}
        \begin{aligned}
            \int_0^s g(\tau) \Delta^{-j} e^{\tau\Delta} \varphi_0 \ d\tau &= \sum_{i=1}^m (-1)^{i-1} \partial_\tau^{i-1}g(s) \Delta^{-(j+i)}e^{s\Delta} \varphi_0 - \sum_{i=1}^m (-1)^{i-1} \partial_\tau^{i-1}g(0) \Delta^{-(j+i)} \varphi_0 \\
            &+ (-1)^{m} \int_0^s \partial_\tau^m g(\tau) \Delta^{-(j+m)} e^{\tau\Delta} \varphi_0 \ d\tau.
        \end{aligned}
    \end{align}
\end{lemma}

\begin{proof}
    Since $\Delta^{-(j+1)}\varphi_0 \in \mathcal{H}^{\sigma + 2j + 2}$, the map $\tau \mapsto \Delta^{-(j+1)} e^{\tau\Delta}\varphi_0$ belongs to $C^1\left([0,s];\mathcal{H}^{\sigma + 2j}\right)$, with derivative $\Delta^{-j} e^{\tau\Delta}\varphi_0$. Thus, by Lemma \ref{lemma: multiplicator in H-s} applied with $\mu = 0$, the formula
    \begin{align*}
        \frac{d}{d\tau}\left( g(\tau) \Delta^{-(j+1)}e^{\tau \Delta} \varphi_0 \right) = g(\tau) \Delta^{-j} e^{\tau\Delta}\varphi_0 + \partial_\tau g(\tau)\Delta^{-(j+1)} e^{\tau \Delta}\varphi_0
    \end{align*}
    holds in $\mathcal{H}^{\sigma + 2j}$. Integrating by parts using this formula, we have, in $\mathcal{H}^{\sigma + 2j}$,
    \begin{align*}
        \int_0^s g(\tau) \Delta^{-j} e^{\tau\Delta} \varphi_0 \ d\tau = g(s)\Delta^{-(j+1)} e^{s\Delta} \varphi_0 - g(0) \Delta^{-(j+1)}\varphi_0 - \int_0^s \partial_\tau g(\tau) \Delta^{-(j+1)} e^{\tau \Delta} \varphi_0 \ d\tau. 
    \end{align*}
    This proves \eqref{eqn: expansion ibp 2} for $m=1$. Iterating the integration by parts similarly to the proof of Lemma \ref{lemma: ibp 1} proves \eqref{eqn: expansion ibp 2}. Here, each term of the right-hand side of \eqref{eqn: expansion ibp 2} belongs to $\mathcal{H}^{\sigma + 2j}$ by Lemma \ref{lemma: multiplicator in H-s}.
\end{proof}

\subsection{Continuity and compactness of certain operators in spectral spaces}

\begin{lemma}\label{lemma: commutator}
    Let $f \in C_c^\infty(\Omega)$ and $X \in C_c^\infty(\Omega)^d$. Let $\alpha,\beta \in \mathbb{N}$ and $\sigma \in \mathbb{Z}$, and set $k := |\sigma + 2(\alpha + \beta)| + 2\alpha + 3$. Then, there exists $C(\Omega,\sigma,\alpha,\beta) > 0$ such that
    \begin{enumerate}
        \item $[\Delta^{-\alpha},f]\Delta^{-\beta} \in \mathcal{L}\left(\mathcal{H}^\sigma;\mathcal{H}^{\sigma + 2(\alpha + \beta) + 1} \right)$, with
        \begin{align*}
            \left\| [\Delta^{-\alpha},f]\Delta^{-\beta} \right\|_{\mathcal{L}\left(\mathcal{H}^\sigma;\mathcal{H}^{\sigma + 2(\alpha + \beta) + 1} \right)} \leq C(\Omega,\sigma,\alpha,\beta) \|f\|_{W^{|\sigma + 2(\alpha + \beta)| + 2\alpha + 2,\infty}},
        \end{align*}
        \item $[\Delta^{-\alpha},X \cdot \nabla]\Delta^{-\beta} \in \mathcal{L}\left(\mathcal{H}^\sigma;\mathcal{H}^{\sigma + 2(\alpha + \beta)} \right)$, with
        \begin{align*}
            \left\| [\Delta^{-\alpha},X \cdot \nabla]\Delta^{-\beta} \right\|_{\mathcal{L}\left(\mathcal{H}^\sigma;\mathcal{H}^{\sigma + 2(\alpha + \beta)} \right)} \leq C(\Omega,\sigma,\alpha,\beta) \|X\|_{W^{k,\infty}},
        \end{align*}
        \item $[\Delta^{-\alpha},f]\Delta^{-\beta} + 2\alpha \nabla f \cdot \nabla \Delta^{-(\alpha + \beta + 1)} \in \mathcal{L}\left(\mathcal{H}^\sigma;\mathcal{H}^{\sigma + 2(\alpha + \beta + 1)} \right)$\footnote{This choice is not arbitrary. The term $-2\alpha \nabla f \cdot \nabla \Delta^{-(\alpha + \beta + 1)}$ is the principal term, namely the one gaining the fewest derivatives, in the expansion of the commutator $[\Delta^{-\alpha},f]\Delta^{-\beta}$. In other words, $[\Delta^{-\alpha},f]\Delta^{-\beta} = -2\alpha \nabla f \cdot \nabla \Delta^{-(\alpha + \beta + 1)} + L$, where $L$ is more regularizing, and the third point states how many derivatives $L$ gains.}, with
        \begin{align*}
            \left\| [\Delta^{-\alpha},f]\Delta^{-\beta} + 2\alpha \nabla f \cdot \nabla \Delta^{-(\alpha + \beta + 1)} \right\|_{\mathcal{L}\left(\mathcal{H}^\sigma;\mathcal{H}^{\sigma + 2(\alpha + \beta + 1)} \right)} \leq C(\Omega,\sigma,\alpha,\beta) \|f\|_{W^{k+1,\infty}}.
        \end{align*}
    \end{enumerate}
\end{lemma}

\begin{proof}
    \textit{Proof of the first point.} Let $\varphi \in \mathcal{H}^\sigma$. Let us set $g := [\Delta^{-\alpha},f]\Delta^{-\beta} \varphi$. Expanding the commutator, we have
    \begin{align*}
        g = \Delta^{-\alpha}(f\Delta^{-\beta}\varphi) - f \Delta^{-(\alpha + \beta)} \varphi,
    \end{align*}
    so that 
    \begin{align}\label{eqn: lemma commutator i}
        \Delta^\alpha g = (f\Delta^{-\beta}\varphi) - \Delta^{\alpha} \left( f \Delta^{-(\alpha + \beta)}\varphi \right).
    \end{align}
    If $\alpha = 0$, then $g = 0$, and the result is trivial. We thus now assume that $\alpha \geq 1$. By the Leibniz formula of Lemma \ref{lemma: leibniz formula}, we have
    \begin{align*}
        \Delta^{\alpha} \left( f \Delta^{-(\alpha+\beta)}\varphi \right) &= \sum_{|\gamma| = \alpha} \frac{\alpha!}{\gamma!} \sum_{\delta \leq 2\gamma} \binom{2\gamma}{\delta} \partial^\delta f \partial^{2\gamma - \delta} \Delta^{-(\alpha+\beta)}\varphi \\
        &= f \Delta^{-\beta}\varphi + \sum_{|\gamma| = \alpha} \frac{\alpha!}{\gamma!} \sum_{0 < \delta \leq 2\gamma} \binom{2\gamma}{\delta} \partial^\delta f \partial^{2\gamma - \delta} \Delta^{-(\alpha+\beta)}\varphi,
    \end{align*}
    and substituting this identity into \eqref{eqn: lemma commutator i} we obtain 
    \begin{align}\label{eqn: lemma commutator ii}
        \Delta^\alpha g = - \sum_{|\gamma| = \alpha} \frac{\alpha!}{\gamma!} \sum_{0 < \delta \leq 2\gamma} \binom{2\gamma}{\delta} \partial^\delta f \partial^{2\gamma - \delta} \Delta^{-(\alpha+\beta)}\varphi.
    \end{align}
    Setting $\psi := \Delta^{-(\alpha+\beta)}\varphi \in \mathcal{H}^{\sigma+ 2(\alpha + \beta)}$, and using the notation of Lemma \ref{lemma: multiplicator in H-s}, \eqref{eqn: lemma commutator ii} reads 
    \begin{align}
        \Delta^\alpha g = - \sum_{|\gamma| = \alpha} \frac{\alpha!}{\gamma!} \sum_{0 < \delta \leq 2\gamma} \binom{2\gamma}{\delta} \mathcal{M}_{\partial^\delta f, 2\gamma - \delta} \psi.
    \end{align}
    Since $|2\gamma - \delta| = 2\alpha - |\delta|$, and since $|\delta| \geq 1$, Lemma \ref{lemma: multiplicator in H-s} gives
    \begin{align*}
        \mathcal{M}_{\partial^\delta f, 2\gamma - \delta} \psi \in \mathcal{H}^{\sigma+ 2(\alpha + \beta) - (2\alpha - |\delta|)} = \mathcal{H}^{\sigma+ 2\beta + |\delta|} \subset \mathcal{H}^{\sigma+ 2\beta + 1}.
    \end{align*}
    Thus, $\Delta^\alpha g \in \mathcal{H}^{\sigma+ 2\beta + 1}$, and $g \in \mathcal{H}^{\sigma+ 2(\alpha + \beta) + 1}$. Moreover, by Lemma \ref{lemma: multiplicator in H-s}, we also have that there exists $C(\Omega,\sigma,\alpha,\beta) > 0$ such that
    \begin{align*}
        \|g\|_{\mathcal{H}^{\sigma + 2(\alpha + \beta) + 1}} = \|\Delta^\alpha g\|_{\mathcal{H}^{\sigma + 2\beta + 1}} \leq C(\Omega,\sigma,\alpha,\beta) \|f\|_{W^{|\sigma + 2(\alpha + \beta)| + 2\alpha + 2,\infty}} \|\varphi\|_{\mathcal{H}^\sigma},
    \end{align*}
    which concludes the proof of the first point.\\
    
    \textit{Proof of the second point.} Let $\varphi \in \mathcal{H}^\sigma$, and set $g := [\Delta^{-\alpha},X \cdot \nabla]\Delta^{-\beta}\varphi$ and $\psi := \Delta^{-(\alpha+\beta)}\varphi$. If $\alpha = 0$, then $g = 0$. We thus assume that $\alpha \geq 1$. Similarly to the first point, we have
    \begin{align*}
        \Delta^\alpha g = X \cdot \nabla \Delta^{-\beta}\varphi - \Delta^\alpha \left( X \cdot \nabla \psi \right).
    \end{align*}
    By the Leibniz formula of Lemma \ref{lemma: leibniz formula}, since $X \cdot \nabla \Delta^\alpha \psi = X \cdot \nabla \Delta^{-\beta}\varphi$, and using the notation of Lemma \ref{lemma: multiplicator in H-s}, we obtain, writing $X = (X_1, \dots, X_d)$,
    \begin{align*}
        \Delta^\alpha g = - \sum_{j=1}^d \sum_{|\gamma| = \alpha} \frac{\alpha!}{\gamma!} \sum_{0 < \delta \leq 2\gamma} \binom{2\gamma}{\delta} \mathcal{M}_{\partial^\delta X_j, 2\gamma - \delta + e_j} \psi,
    \end{align*}
    where $e_j$ denotes the $j$-th canonical multi-index. Since $|2\gamma - \delta + e_j| = 2\alpha + 1 - |\delta| \leq 2\alpha$, Lemma \ref{lemma: multiplicator in H-s} gives $\Delta^\alpha g \in \mathcal{H}^{\sigma + 2\beta}$, so that $g \in \mathcal{H}^{\sigma + 2(\alpha+\beta)}$, with the corresponding estimate. \\

    \textit{Proof of the third point.} With the exact same notations as for the first point, assuming $\alpha \geq 1$ since the result is trivial for $\alpha = 0$, we start from \eqref{eqn: lemma commutator ii} with $ \psi = \Delta^{-(\alpha + \beta)} \varphi$,
    \begin{align}\label{eqn: lemma commutator iii}
        \Delta^{\alpha} g = - \sum_{|\gamma| = \alpha} \frac{\alpha!}{\gamma!} \sum_{0 < \delta \leq 2\gamma} \binom{2\gamma}{\delta} \partial^\delta f \partial^{2\gamma - \delta} \psi.
    \end{align}
    Isolating the terms corresponding to $|\delta| = 1$, using that $|\delta| = 1$ if and only if $\delta = e_j$ for some $j \in \{1,\dots,d\}$, that $e_j \leq 2\gamma$ if and only if $\gamma_j \geq 1$, and that $\binom{2\gamma}{e_j} = 2\gamma_j$, \eqref{eqn: lemma commutator iii} becomes
    \begin{align}\label{eqn: lemma commutator iv}
        \Delta^{\alpha} g = - \sum_{|\gamma| = \alpha} \frac{\alpha!}{\gamma!} \sum_{\substack{1 \leq j \leq d \\ \gamma_j \geq 1}} 2\gamma_j  \partial_j f  \partial^{2\gamma - e_j} \psi - \sum_{|\gamma| = \alpha} \frac{\alpha!}{\gamma!} \sum_{\substack{\delta \leq 2\gamma \\ |\delta| \geq 2}} \binom{2\gamma}{\delta} \partial^\delta f \partial^{2\gamma - \delta} \psi.
    \end{align}
    We write
    \begin{align*}
        \sum_{|\gamma| = \alpha} \frac{\alpha!}{\gamma!} \sum_{\substack{1 \leq j \leq d \\ \gamma_j \geq 1}} 2\gamma_j  \partial_j f  \partial^{2\gamma - e_j} \psi = \sum_{j = 1}^d  \partial_j f  \partial_j \left( \sum_{\substack{ |\gamma|  = \alpha\\ \gamma_j \geq 1}} 2\gamma_j \frac{\alpha!}{\gamma!}   \partial^{2(\gamma - e_j)} \psi \right).
    \end{align*}
    Using that for each $j$, the mapping $\gamma \mapsto \tilde{\gamma} = \gamma - e_j$ is a bijection between $\{ \gamma \in \mathbb{N}^d, |\gamma| = \alpha, \gamma_j \geq 1\}$ and $\{ \tilde{\gamma} \in \mathbb{N}^d, |\tilde{\gamma}| = \alpha - 1\}$, and that with this notation $2\gamma_j (\alpha!)/\gamma! = 2\alpha (\alpha-1)!/(\tilde{\gamma}!)$, we thus have 
    \begin{align}\label{eqn: lemma commutator v}
        \sum_{|\gamma| = \alpha} \frac{\alpha!}{\gamma!} \sum_{\substack{1 \leq j \leq d \\ \gamma_j \geq 1}} 2\gamma_j  \partial_j f  \partial^{2\gamma - e_j} \psi = 2\alpha \sum_{j = 1}^d  \partial_j f  \partial_j \left( \sum_{|\tilde{\gamma}|  = \alpha - 1} \frac{(\alpha-1)!}{\tilde{\gamma}!}   \partial^{2\tilde{\gamma}} \psi \right) = 2\alpha \nabla f \cdot \nabla \Delta^{\alpha-1} \psi.
    \end{align}
    Hence, by definition of $\psi$ and by Lemma \ref{lemma: multiplicator in H-s}, by substituting \eqref{eqn: lemma commutator v} into \eqref{eqn: lemma commutator iv} we obtain 
    \begin{align}\label{eqn: lemma commutator vi}
        \Delta^\alpha g + 2\alpha \nabla f \cdot \nabla \Delta^{\alpha-1} \psi = - \sum_{|\gamma| = \alpha} \frac{\alpha!}{\gamma!} \sum_{\substack{\delta \leq 2\gamma \\ |\delta| \geq 2}} \binom{2\gamma}{\delta} \partial^\delta f \partial^{2\gamma - \delta} \psi \in \mathcal{H}^{\sigma + 2(\beta + 1)}.
    \end{align}
    Applying $\Delta^{-\alpha}$ to the expression above, and replacing $g$ and $\psi$ by their definition, we thus have
    \begin{align}\label{eqn: lemma commutator vii}
        \begin{aligned}
            \ [\Delta^{-\alpha},f]\Delta^{-\beta}\varphi &+ 2\alpha \Delta^{-\alpha} \left( \nabla f \cdot \nabla \Delta^{-(\beta+1)}\varphi \right) \\
            &= - \Delta^{-\alpha} \left( \sum_{|\gamma| = \alpha} \frac{\alpha!}{\gamma!} \sum_{\substack{\delta \leq 2\gamma \\ |\delta| \geq 2}} \binom{2\gamma}{\delta} \partial^\delta f \partial^{2\gamma - \delta} \psi \right) \in \mathcal{H}^{\sigma + 2(\alpha + \beta + 1)}.            
        \end{aligned}
    \end{align}
    By the second point with $X = \nabla f$ and $\beta + 1$ instead of $\beta$, we have
    \begin{align}\label{eqn: lemma commutator viii}
        \Delta^{-\alpha} \left( \nabla f \cdot \nabla \Delta^{-(\beta+1)}\varphi \right) - \nabla f \cdot \nabla \Delta^{-(\alpha+\beta+1)}\varphi = [\Delta^{-\alpha},\nabla f \cdot \nabla]\Delta^{-(\beta+1)}\varphi \in \mathcal{H}^{\sigma + 2(\alpha + \beta + 1)},
    \end{align}
    Hence, subtracting $2\alpha$ times \eqref{eqn: lemma commutator viii} from \eqref{eqn: lemma commutator vii}, we obtain
    \begin{align}
        \begin{aligned}
            &[\Delta^{-\alpha},f]\Delta^{-\beta}\varphi + 2\alpha \nabla f \cdot \nabla \Delta^{-(\alpha+\beta+1)}\varphi \\
            &=   - \Delta^{-\alpha} \left( \sum_{|\gamma| = \alpha} \frac{\alpha!}{\gamma!} \sum_{\substack{\delta \leq 2\gamma \\ |\delta| \geq 2}} \binom{2\gamma}{\delta} \partial^\delta f \partial^{2\gamma - \delta} \psi \right) - 2\alpha[\Delta^{-\alpha},\nabla f \cdot \nabla]\Delta^{-(\beta+1)}\varphi \in \mathcal{H}^{\sigma + 2(\alpha + \beta + 1)}.
        \end{aligned}
    \end{align}
    The corresponding norm estimate follows from Lemma \ref{lemma: multiplicator in H-s} applied to the first term of the right-hand side above combined with the isometry property of $\Delta^{-\alpha}$, from the estimate of the second point with $X = \nabla f$ for the second term, and from the triangle inequality. This concludes the proof.
\end{proof}

\begin{lemma}\label{lemma: continuity A}
    Let $T > 0$, $i,j \in \mathbb{N}$, and $\sigma \in \mathbb{Z}$. Let $f \in C^\infty( [0,T] \times \Omega)$ such that, for any $s \in [0,T]$, writing $f(s):= f(s,\cdot)$, we have $f(s) \in C_c^\infty(\Omega)$ and
    \begin{align}\label{eqn: lemma continuity A hyp unif f}
        \sup_{s \in [0,T]} \left( \|f(s)\|_{W^{k,\infty}(\Omega)} + \|\partial_s f(s)\|_{W^{k,\infty}(\Omega)} \right) < \infty,
    \end{align}
    where $k = |\sigma + 2j| + 2$. Define, for any $t \in [0,T]$,
    \begin{align}
        \mathcal{A}_{f,i,j,t} : \varphi \mapsto \Delta^{-i} \int_0^t e^{(t-s)\Delta} f(s)\Delta^{-j} \varphi \ ds.
    \end{align}
    Then, we have, 
    \begin{enumerate}
        \item for every $t \in [0,T]$, $\mathcal{A}_{f,i,j,t} \in \mathcal{L}\left( \mathcal{H}^\sigma ; \mathcal{H}^{\sigma + 2(i+j) + 2} \right)$, 
    \item for every $\varphi \in \mathcal{H}^\sigma$, the map $t \mapsto \mathcal{A}_{f,i,j,t}\varphi$ belongs to $C^0\left([0,T];\mathcal{H}^{\sigma + 2(i+j) + 2}\right)$.
    \end{enumerate}
    In particular, if we assume moreover that $\sigma + 2(i+j) + 2 > 0$, then, for every $t \in [0,T]$, the operator $\mathcal{A}_{f,i,j,t}$ is compact from $\mathcal{H}^\sigma$ into $L^2(\Omega)$.
\end{lemma}

\begin{proof}
    Let $t \in [0,T]$ and $\varphi \in \mathcal{H}^\sigma$. Let us set $g(s) := f(s) \Delta^{-j} \varphi$, for $s \in [0,T]$. We have $g \in C^1\left([0,T];\mathcal{H}^{\sigma + 2j}\right)$. Applying Lemma \ref{lemma: ibp 1} with $m = 1$ in $\mathcal{H}^{\sigma + 2j}$ and $g$, we have
    \begin{align}\label{eqn: IPP Afijt i}
        \begin{aligned}
            &\int_0^t e^{(t-s)\Delta} f(s) \Delta^{-j} \varphi \ ds \\
            &= e^{t\Delta} \Delta^{-1} \left( f(0) \Delta^{-j} \varphi \right) - \Delta^{-1} \left( f(t) \Delta^{-j} \varphi \right) + \int_0^t \Delta^{-1} e^{(t-s)\Delta} \left( \partial_s f(s) \Delta^{-j} \varphi \right) \ ds.
        \end{aligned}
    \end{align}
    We discuss each term of \eqref{eqn: IPP Afijt i}. First, by the contraction property of the heat semigroup on any $\mathcal{H}^r$, and the argument of the paragraph below, we have $e^{t\Delta} \Delta^{-1} \left( f(0) \Delta^{-j} \varphi \right) \in \mathcal{H}^{\sigma + 2j + 2}$. \\
    
    Second, since $\Delta^{-j}\varphi \in \mathcal{H}^{\sigma + 2j}$, we have $f(t)\Delta^{-j}\varphi \in \mathcal{H}^{\sigma + 2j}$ for every $t \in [0,T]$ by Lemma \ref{lemma: multiplicator in H-s}.  Using that $\Delta^{-1}$ is an isometry from $\mathcal{H}^{\sigma + 2j}$ onto $\mathcal{H}^{\sigma + 2j + 2}$, we thus have $\Delta^{-1} \left( f(t) \Delta^{-j} \varphi \right) \in \mathcal{H}^{\sigma + 2j + 2}$. \\
    
    Third, by Lemma \ref{lemma: multiplicator in H-s}, the isometry property of $\Delta^{-1}$ and the contraction property of the heat semigroup, we have $\Delta^{-1} e^{(t-s)\Delta} \left( \partial_s f(s) \Delta^{-j} \varphi \right) \in \mathcal{H}^{\sigma + 2j + 2}$, uniformly in $s \in [0,t]$ thanks to \eqref{eqn: lemma continuity A hyp unif f}, so that 
    \begin{align*}
        \int_0^t \Delta^{-1} e^{(t-s)\Delta} \left( \partial_s f(s) \Delta^{-j} \varphi \right) \ ds \in \mathcal{H}^{\sigma + 2j + 2}.
    \end{align*}
    Hence, since $\Delta^{-i}$ is an isometry from $\mathcal{H}^{\sigma + 2j + 2}$ onto $\mathcal{H}^{\sigma + 2(i+j) + 2}$, we obtain
    \begin{align*}
        \Delta^{-i} \int_0^t e^{(t-s)\Delta} f(s) \Delta^{-j} \varphi \ ds \in \mathcal{H}^{\sigma + 2(i+j) +2}.
    \end{align*}

    Moreover, by the integration by parts identity \eqref{eqn: IPP Afijt i}, it is clear that the mapping $t \mapsto \mathcal{A}_{f,i,j,t}\varphi$ belongs to $C^0\left([0,T];\mathcal{H}^{\sigma + 2(i+j) + 2}\right)$. \\

    Finally, if $\sigma + 2(i+j) + 2 > 0$, the compactness from $\mathcal{H}^\sigma$ into $L^2(\Omega)$ simply follows from the first point and Rellich's Theorem. 
\end{proof}

\begin{lemma}\label{lemma: continuity B}
    Let $T > 0$, $i,j \in \mathbb{N}$, and $\sigma \in \mathbb{Z}$. Let $f \in C^\infty( [0,T] \times \Omega)$ such that, for any $s \in [0,T]$, writing $f(s) := f(s,\cdot)$, we have $f(s) \in C_c^\infty(\Omega)$ and
    \begin{align*}
        \sup_{s \in [0,T]} \|f(s)\|_{W^{k,\infty}(\Omega)} < \infty,
    \end{align*}
    where $k = \max\left( |\sigma + 2j| , |\sigma + 2j + 1|, 2i \right) + 2$. Define, for any $t \in [0,T]$,
    \begin{align}
        \mathcal{B}_{f,i,j,t} : \varphi \mapsto \Delta^{-i} \int_0^t e^{(t-s)\Delta} f(s)\Delta^{-j} e^{s\Delta} \varphi \ ds.
    \end{align}
    Then, 
    \begin{enumerate}
        \item for every $t \in [0,T]$, $\mathcal{B}_{f,i,j,t}$ is compact from $\mathcal{H}^\sigma$ into $L^2(\Omega)$,
        \item for every $t \in [0,T]$, $\mathcal{B}_{f,i,j,t} \in \mathcal{L}\left( \mathcal{H}^\sigma ; \mathcal{H}^{\sigma + 2(i+j) + 2} \right)$, and there exists $C(\Omega,\sigma,j) > 0$ such that
        \begin{align}
            \sup_{t \in [0,T]} \|\mathcal{B}_{f,i,j,t}\|_{\mathcal{L}\left( \mathcal{H}^\sigma ; \mathcal{H}^{\sigma + 2(i+j) + 2} \right)} \leq C(\Omega,\sigma,j) \sup_{s \in [0,T]} \|f(s)\|_{W^{k,\infty}(\Omega)},
        \end{align}
        \item the operator
        \begin{align}
            \mathcal{B}_{f,i,j} : \varphi \mapsto \left( \mathcal{B}_{f,i,j} \varphi : t \mapsto \mathcal{B}_{f,i,j,t} \varphi \right)
        \end{align}
        belongs to $\mathcal{L}\left( \mathcal{H}^\sigma ; C^0\left([0,T];\mathcal{H}^{\sigma + 2(i+j) + 2}\right) \right)$.
    \end{enumerate}
\end{lemma}

\begin{proof}
    \textit{Proof of the first point.} Let $t \in [0,T]$. If $t = 0$, the result is trivial since we obtain the null operator. Thus, assume that $t > 0$. Since $\Delta^{-i}$ is continuous from $L^2(\Omega)$ into itself, it suffices to show that the operator
    \begin{align*}
        \mathcal{B}_{f,0,j,t} : \varphi \mapsto \int_0^t e^{(t-s)\Delta} f(s)\Delta^{-j} e^{s\Delta}\varphi \ ds
    \end{align*}
    is compact from $\mathcal{H}^{\sigma}$ into $L^2(\Omega)$. Let $m \in \mathbb{N}$ be such that $2m \geq -\sigma$, and let $(\varphi_k) \subset \mathcal{H}^{\sigma}$ be such that $\varphi_k \rightharpoonup 0$ as $k \to +\infty$. It suffices to show that $\mathcal{B}_{f,0,j,t} \varphi_k \to 0$ strongly in $L^2(\Omega)$. \\
    
    Due to the regularizing effect of the semigroup, it is clear that for any $s \in [0,t]$, we have 
    \begin{align*}
        e^{(t-s)\Delta} f(s)\Delta^{-j} e^{s\Delta}\varphi_k \to 0
    \end{align*}
    strongly in $L^2(\Omega)$. \\
    
    Now, using the contraction property of the semigroup, Lemma \ref{lemma: multiplicator in H-s}, and recalling that $\lambda_1$ is the first eigenvalue of $-\Delta$, we have on the one hand, for every $s \in (0,t]$,
    \begin{align*}
         \left\| e^{(t-s)\Delta} f(s)\Delta^{-j} e^{s\Delta}\varphi_k  \right\|_{L^2(\Omega)}  &\leq \left\| f(s)\Delta^{-j} e^{s\Delta}\varphi_k  \right\|_{L^2(\Omega)} \\
         &\leq \|f(s)\|_{L^\infty(\Omega)} \left\|\Delta^{-j} e^{s\Delta}\varphi_k  \right\|_{L^2(\Omega)} \\
         &\leq  \|f(s)\|_{L^\infty(\Omega)} \sup_{\lambda \geq \lambda_1} \lambda^{-j+m}e^{-\lambda s} \left\| \varphi_k  \right\|_{\mathcal{H}^{-2m}(\Omega)} \\
         &\leq \|f(s)\|_{L^\infty(\Omega)} \lambda_1^{-(2m + \sigma)/2} \sup_{\lambda \geq \lambda_1} \lambda^{-j+m}e^{-\lambda s} \left\| \varphi_k  \right\|_{\mathcal{H}^{\sigma}(\Omega)},
    \end{align*}
    and we have on the other hand, for every $s \in [0,t)$, 
    \begin{align*}
        &\left\| e^{(t-s)\Delta} f(s)\Delta^{-j} e^{s\Delta}\varphi_k  \right\|_{L^2(\Omega)}  \leq \sup_{\lambda \geq \lambda_1} \lambda^{m}e^{-\lambda (t-s)} \left\| f(s)\Delta^{-j} e^{s\Delta}\varphi_k  \right\|_{\mathcal{H}^{-2m}(\Omega)} \\
        &\leq C(\Omega,m) \|f(s)\|_{W^{2m + 2,\infty}(\Omega)} \sup_{\lambda \geq \lambda_1} \lambda^{m}e^{-\lambda (t-s)} \left\|\Delta^{-j} e^{s\Delta}\varphi_k  \right\|_{\mathcal{H}^{-2m}(\Omega)} \\
        &\leq C(\Omega,m) \|f(s)\|_{W^{2m + 2,\infty}(\Omega)} \sup_{\lambda \geq \lambda_1} \lambda^{m}e^{-\lambda (t-s)} \sup_{\lambda \geq \lambda_1} \lambda^{-j}e^{-\lambda s} \left\| \varphi_k  \right\|_{\mathcal{H}^{-2m}(\Omega)} \\
        &\leq C(\Omega,m) \|f(s)\|_{W^{2m + 2,\infty}(\Omega)} \lambda_1^{-(2m + \sigma)/2} \sup_{\lambda \geq \lambda_1} \lambda^{m}e^{-\lambda (t-s)} \sup_{\lambda \geq \lambda_1} \lambda^{-j}e^{-\lambda s} \left\| \varphi_k  \right\|_{\mathcal{H}^{\sigma}(\Omega)}.
    \end{align*}
    Letting now $\epsilon \in (0,t)$, using the first upper bound above for $s \in [\epsilon,t]$ and the second upper bound above for $s \in [0,\epsilon]$, we have that there exists some $C > 0$ that does not depend on $k$ such that
    \begin{align*}
        \left\| e^{(t-s)\Delta} f(s)\Delta^{-j} e^{s\Delta}\varphi_k  \right\|_{L^2(\Omega)}  \leq C \left\| \varphi_k  \right\|_{\mathcal{H}^{\sigma}(\Omega)} \leq C \sup_k \left\| \varphi_k  \right\|_{\mathcal{H}^{\sigma}(\Omega)} < \infty.
    \end{align*}
    Hence, since
    \begin{align*}
        \left\| \int_0^t e^{(t-s)\Delta} f(s)\Delta^{-j} e^{s\Delta}\varphi_k  \ ds \right\|_{L^2(\Omega)} &\leq \int_0^t \left\| e^{(t-s)\Delta} f(s)\Delta^{-j} e^{s\Delta}\varphi_k  \right\|_{L^2(\Omega)} \ ds,
    \end{align*}
    it follows by the dominated convergence theorem that 
    \begin{align*}
        \left\| \int_0^t e^{(t-s)\Delta} f(s)\Delta^{-j} e^{s\Delta}\varphi_k  \ ds \right\|_{L^2(\Omega)} \to 0, \quad \text{as } k \to + \infty.
    \end{align*}
    Thus, $\mathcal{B}_{f,i,j,t}$ is compact from $\mathcal{H}^{\sigma}$ into $L^2(\Omega)$, which proves the first point of the lemma. \\

    \textit{Proof of the second point.} Let $t \in [0,T]$. If $t = 0$, the result is trivial since we obtain the null operator. Thus, assume that $t > 0$, and let $\varphi \in \mathcal{H}^\sigma$. \\
    
    Let $s \in (0,t)$. Since $e^{s\Delta}\varphi \in \mathcal{H}^{\sigma + 1}$ by the regularizing effect of the semigroup, since $f(s) \Delta^{-j} e^{s\Delta}\varphi \in \mathcal{H}^{\sigma + 2j + 1}$ by Lemma \ref{lemma: multiplicator in H-s} applied with $\mu = 0$, and since $e^{(t-s)\Delta}$ maps $\mathcal{H}^{\sigma + 2j + 1}$ into $\mathcal{H}^{\sigma + 2j + 2}$, we have
    \begin{align*}
        \Delta^{-i} e^{(t-s)\Delta} f(s) \Delta^{-j} e^{s\Delta}\varphi \in \mathcal{H}^{\sigma + 2(i+j) + 2}.
    \end{align*}
    Moreover, using successively that $\Delta^{-i}$ is an isometry from $\mathcal{H}^{\sigma + 2j + 2}$ onto $\mathcal{H}^{\sigma + 2(i+j) + 2}$, the regularizing effect of the semigroup, Lemma \ref{lemma: multiplicator in H-s} applied with $\mu = 0$, the fact that $\Delta^{-j}$ is an isometry from $\mathcal{H}^{\sigma + 1}$ onto $\mathcal{H}^{\sigma + 2j + 1}$, and again the regularizing effect of the semigroup, we have
    \begin{align*}
        \begin{aligned}
            \|\Delta^{-i} e^{(t-s)\Delta} f(s) \Delta^{-j} e^{s\Delta}\varphi\|_{\mathcal{H}^{\sigma + 2(i+j) + 2}} &= \|e^{(t-s)\Delta} f(s) \Delta^{-j} e^{s\Delta}\varphi\|_{\mathcal{H}^{\sigma + 2j + 2}} \\
            &\leq \sup_{\lambda \geq \lambda_1} \sqrt{\lambda} e^{-\lambda(t-s)} \|f(s) \Delta^{-j} e^{s\Delta}\varphi\|_{\mathcal{H}^{\sigma + 2j + 1}} \\
            &\leq C(\Omega,\sigma,j) \sup_{\lambda \geq \lambda_1} \sqrt{\lambda} e^{-\lambda(t-s)} \|f(s)\|_{W^{k,\infty}(\Omega)} \|\Delta^{-j} e^{s\Delta}\varphi\|_{\mathcal{H}^{\sigma + 2j + 1}} \\
            &= C(\Omega,\sigma,j) \sup_{\lambda \geq \lambda_1} \sqrt{\lambda} e^{-\lambda(t-s)} \|f(s)\|_{W^{k,\infty}(\Omega)} \|e^{s\Delta}\varphi\|_{\mathcal{H}^{\sigma + 1}} \\
            &\leq C(\Omega,\sigma,j) \sup_{\lambda \geq \lambda_1} \sqrt{\lambda} e^{-\lambda(t-s)} \sup_{\lambda \geq \lambda_1} \sqrt{\lambda} e^{-\lambda s} \|f(s)\|_{W^{k,\infty}(\Omega)} \|\varphi\|_{\mathcal{H}^\sigma} \\
            &\leq \frac{C(\Omega,\sigma,j)}{2e\sqrt{(t-s)s}} \|f(s)\|_{W^{k,\infty}(\Omega)} \|\varphi\|_{\mathcal{H}^\sigma},
        \end{aligned}
    \end{align*}
    where we used that $\sup_{\lambda > 0} \sqrt{\lambda} e^{-\lambda \tau} = (2e\tau)^{-1/2}$ for every $\tau > 0$. Using now that
    \begin{align*}
        \int_0^t \frac{ds}{\sqrt{(t-s)s}} = \pi,
    \end{align*}
    we thus have $\mathcal{B}_{f,i,j,t}\varphi \in \mathcal{H}^{\sigma + 2(i+j) + 2}$, with
    \begin{align*}
        \|\mathcal{B}_{f,i,j,t} \varphi\|_{\mathcal{H}^{\sigma + 2(i+j) + 2}} \leq \frac{\pi}{2e} C(\Omega,\sigma,j) \sup_{s \in [0,T]} \|f(s)\|_{W^{k,\infty}(\Omega)} \|\varphi\|_{\mathcal{H}^\sigma}.
    \end{align*}
    Since this bound does not depend on $t$, this concludes the proof of the second point. \\

    \textit{Proof of the third point.} Let first $\psi \in \mathcal{H}^{\sigma + 2}$. Then, by Lemma \ref{lemma: multiplicator in H-s}, $g(s) := f(s) \Delta^{-j} e^{s\Delta}\psi$ belongs to $C^1\left([0,T];\mathcal{H}^{\sigma + 2j}\right)$, and Lemma \ref{lemma: ibp 1} with $m = 1$ gives
    \begin{align*}
        \mathcal{B}_{f,i,j,t}\psi = \Delta^{-i} \left[ e^{t\Delta} \Delta^{-1} g(0) - \Delta^{-1} g(t) + \int_0^t \Delta^{-1} e^{(t-s)\Delta} \partial_s g(s) \ ds \right],
    \end{align*}
    so that, as in the proof of Lemma \ref{lemma: continuity A}, $t \mapsto \mathcal{B}_{f,i,j,t}\psi$ belongs to $C^0\left([0,T];\mathcal{H}^{\sigma + 2(i+j) + 2}\right)$. Since $\mathcal{H}^{\sigma + 2}$ is dense in $\mathcal{H}^\sigma$, and since $\mathcal{B}_{f,i,j,t}$ is bounded from $\mathcal{H}^\sigma$ into $\mathcal{H}^{\sigma + 2(i+j) + 2}$ uniformly in $t \in [0,T]$ by the second point, the continuity extends to every $\varphi \in \mathcal{H}^\sigma$, which concludes the proof.
\end{proof}

Let $T > 0$. For any $c \in C^\infty([0,T]^2 \times \Omega)$ such that $c(\tau,s,\cdot) \in C_c^\infty(\Omega)$ for every $\tau,s \in [0,T]$, with all derivatives bounded uniformly in $(\tau,s) \in [0,T]^2$, and for any $\varphi \in C^0([0,T];\mathcal{H}^\sigma)$, $\sigma \in \mathbb{Z}$, we set
\begin{align}\label{eqn: def QT}
    \mathcal{Q}_{T,c}(\varphi)(t) := \int_0^t e^{(t-s)\Delta} \left[\int_0^s c(\tau,s,\cdot)\varphi(\tau,\cdot) \ d\tau \right] \ ds, \qquad t \in [0,T].
\end{align}
With $b$ given by \eqref{eqn: def b qi Pi}, we denote $\mathcal{Q}_T := \mathcal{Q}_{T,b}$.

\begin{lemma}\label{lemma: continuity QT}
    Let $T > 0$, $m \in \mathbb{N}$, and $\sigma \in \mathbb{Z}$. Assume that $b \in C^\infty([0,T]^2 \times \Omega)$ is such that, for any $\tau,s \in [0,T]$, we have $b(\tau,s,\cdot) \in C_c^\infty(\Omega)$, with all derivatives bounded uniformly in $(\tau,s) \in [0,T]^2$. Then,
    \begin{enumerate}
        \item $\mathcal{Q}_T^m \in \mathcal{L}\left( C^0([0,T];\mathcal{H}^\sigma) ; C^0([0,T];\mathcal{H}^{\sigma + 2m}) \right)$,
        \item for $m \geq 1$, the operator $\varphi \mapsto \mathcal{Q}_T^m(e^{\cdot \Delta}\varphi)$ belongs to $\mathcal{L}\left( \mathcal{H}^\sigma ; C^0([0,T];\mathcal{H}^{\sigma + 2m + 2}) \right)$,
        \item there exists $C(\Omega,\sigma) > 0$ such that, setting $B := \sup_{\tau,s \in [0,T]} \|b(\tau,s,\cdot)\|_{W^{|\sigma| + 2,\infty}(\Omega)}$, we have, for every $\varphi \in C^0([0,T];\mathcal{H}^\sigma)$ and every $t \in [0,T]$,
        \begin{align*}
            \|\mathcal{Q}_T^m(\varphi)(t)\|_{\mathcal{H}^\sigma} \leq \left( C(\Omega,\sigma) B \right)^m \frac{t^{2m}}{(2m)!} \|\varphi\|_{C^0([0,T];\mathcal{H}^\sigma)}.
        \end{align*}
    \end{enumerate}
\end{lemma}

\begin{proof}
    \textit{Proof of the first point.} By induction, it suffices to treat the case $m = 1$. Let $\varphi \in C^0([0,T];\mathcal{H}^\sigma)$, and let us set
    \begin{align*}
        F(s) := \int_0^s b(\tau,s,\cdot) \varphi(\tau) \ d\tau, \qquad s \in [0,T].
    \end{align*}
    By Lemma \ref{lemma: multiplicator in H-s} applied with $\mu = 0$, we have $F \in C^1([0,T];\mathcal{H}^\sigma)$, with $F(0) = 0$ and
    \begin{align*}
        F'(s) = b(s,s,\cdot) \varphi(s) + \int_0^s \partial_2 b(\tau,s,\cdot) \varphi(\tau) \ d\tau.
    \end{align*}
    Applying Lemma \ref{lemma: ibp 1} with $m = 1$ in $\mathcal{H}^\sigma$, and since $F(0) = 0$, we obtain
    \begin{align*}
        \mathcal{Q}_T(\varphi)(t) = \int_0^t e^{(t-s)\Delta} F(s) \ ds = - \Delta^{-1} F(t) + \int_0^t \Delta^{-1} e^{(t-s)\Delta} F'(s) \ ds.
    \end{align*}
    Since $F(t) \in \mathcal{H}^\sigma$ and since $\Delta^{-1}$ is an isometry from $\mathcal{H}^\sigma$ onto $\mathcal{H}^{\sigma + 2}$, we have $\Delta^{-1} F(t) \in \mathcal{H}^{\sigma + 2}$. Similarly, by the contraction property of the heat semigroup, we have $\Delta^{-1} e^{(t-s)\Delta} F'(s) \in \mathcal{H}^{\sigma + 2}$, uniformly in $s \in [0,t]$, since 
    \begin{align*}
        \|\Delta^{-1} e^{(t-s)\Delta} F'(s)\|_{\mathcal{H}^{\sigma + 2}} = \|e^{(t-s)\Delta} F'(s)\|_{\mathcal{H}^{\sigma}} \leq \|F'(s)\|_{\mathcal{H}^\sigma} \leq \sup_{s' \in [0,T]} \|F'(s')\|_{\mathcal{H}^\sigma} < \infty,
    \end{align*}
    so that $\int_0^t \Delta^{-1} e^{(t-s)\Delta} F'(s) \ ds \in \mathcal{H}^{\sigma + 2}$, with
    \begin{align*}
        \left\| \int_0^t \Delta^{-1} e^{(t-s)\Delta} F'(s) \ ds \right\|_{\mathcal{H}^{\sigma + 2}} \leq T \sup_{s \in [0,T]} \|F'(s)\|_{\mathcal{H}^\sigma}.
    \end{align*}    
    Hence, $\mathcal{Q}_T(\varphi)(t) \in \mathcal{H}^{\sigma + 2}$, with
    \begin{align*}
        \|\mathcal{Q}_T(\varphi)(t)\|_{\mathcal{H}^{\sigma + 2}} \leq \|F(t)\|_{\mathcal{H}^\sigma} + T \sup_{s \in [0,T]} \|F'(s)\|_{\mathcal{H}^\sigma} \leq C \|\varphi\|_{C^0([0,T];\mathcal{H}^\sigma)},
    \end{align*}
    for some $C > 0$ that does not depend on $t$. Since $F \in C^1([0,T];\mathcal{H}^\sigma)$, the map $t \mapsto \mathcal{Q}_T(\varphi)(t)$ is continuous with values in $\mathcal{H}^{\sigma + 2}$, which proves the first point. \\

    \textit{Proof of the second point.} Since $\mathcal{Q}_T^m(e^{\cdot \Delta}\varphi_0) = \mathcal{Q}_T^{m-1}\left( \mathcal{Q}_T(e^{\cdot \Delta}\varphi_0) \right)$, by the first point applied with $\sigma + 4$ instead of $\sigma$, it suffices to treat the case $m = 1$. Let $\varphi_0 \in \mathcal{H}^\sigma$. By Lemma \ref{lemma: ibp 2} with $j = 0$ and $m = 1$, we have, for every $s \in [0,T]$,
    \begin{align*}
        \int_0^s b(\tau,s,\cdot) e^{\tau\Delta}\varphi_0 \ d\tau = b(s,s,\cdot) \Delta^{-1} e^{s\Delta}\varphi_0 - b(0,s,\cdot) \Delta^{-1}\varphi_0 - \int_0^s \partial_1 b(\tau,s,\cdot) \Delta^{-1} e^{\tau\Delta}\varphi_0 \ d\tau,
    \end{align*}
    so that
    \begin{align*}
        \begin{aligned}
            &\mathcal{Q}_T(e^{\cdot \Delta}\varphi_0)(t) \\
            &= \int_0^t e^{(t-s)\Delta} b(s,s,\cdot) \Delta^{-1} e^{s\Delta}\varphi_0 \ ds - \int_0^t e^{(t-s)\Delta} b(0,s,\cdot) \Delta^{-1}\varphi_0 \ ds - \mathcal{Q}_{T,\partial_1 b}\left( \Delta^{-1} e^{\cdot\Delta}\varphi_0 \right)(t).
        \end{aligned}
    \end{align*}

    The first term is $\mathcal{B}_{f,0,1,t}\varphi_0$ with $f(s) = b(s,s,\cdot)$. By the second point of Lemma \ref{lemma: continuity B}, it belongs to $\mathcal{H}^{\sigma + 4}$, uniformly in $t \in [0,T]$. Its continuity in $t$ with values in $\mathcal{H}^{\sigma + 4}$ follows from the dominated convergence theorem, using the integrable bound $\left( (t-s)s \right)^{-1/2}$ of the proof of Lemma \ref{lemma: continuity B}. \\

    The second term is $\mathcal{A}_{f,0,1,t}\varphi_0$ with $f(s) = b(0,s,\cdot)$. By Lemma \ref{lemma: continuity A}, it belongs to $C^0([0,T];\mathcal{H}^{\sigma + 4})$. \\

    For the third term, since $\Delta^{-1} e^{\cdot\Delta}\varphi_0 \in C^0([0,T];\mathcal{H}^{\sigma + 2})$ by the strong continuity of the heat semigroup, the first point applied with $\partial_1 b$ instead of $b$ and $\sigma + 2$ instead of $\sigma$ gives $\mathcal{Q}_{T,\partial_1 b} \left( \Delta^{-1} e^{\cdot\Delta}\varphi_0 \right) \in C^0([0,T];\mathcal{H}^{\sigma + 4})$. \\

    Hence, $\mathcal{Q}_T(e^{\cdot \Delta}\varphi_0) \in C^0([0,T];\mathcal{H}^{\sigma + 4})$, with a norm bounded by $C \|\varphi_0\|_{\mathcal{H}^\sigma}$ for some $C > 0$, which concludes the proof of the second point. \\

    \textit{Proof of the third point.} Let $\varphi \in C^0([0,T];\mathcal{H}^\sigma)$. Using the contraction property of the heat semigroup and Lemma \ref{lemma: multiplicator in H-s} applied with $\mu = 0$, we have, for every $t \in [0,T]$,
    \begin{align*}
        \|\mathcal{Q}_T(\varphi)(t)\|_{\mathcal{H}^\sigma} \leq \int_0^t \int_0^s \|b(\tau,s,\cdot) \varphi(\tau)\|_{\mathcal{H}^\sigma} \ d\tau \ ds \leq C(\Omega,\sigma) B \int_0^t \int_0^s \|\varphi(\tau)\|_{\mathcal{H}^\sigma} \ d\tau \ ds.
    \end{align*}
    We now argue by induction on $m$. The case $m = 0$ is trivial. Assume that the estimate holds for $m - 1$. Applying the above inequality to $\mathcal{Q}_T^{m-1}(\varphi)$, we obtain
    \begin{align*}
        \|\mathcal{Q}_T^m(\varphi)(t)\|_{\mathcal{H}^\sigma} &\leq C(\Omega,\sigma) B \int_0^t \int_0^s \left( C(\Omega,\sigma) B \right)^{m-1} \frac{\tau^{2(m-1)}}{(2(m-1))!} \|\varphi\|_{C^0([0,T];\mathcal{H}^\sigma)} \ d\tau \ ds \\
        &= \left( C(\Omega,\sigma) B \right)^m \frac{t^{2m}}{(2m)!} \|\varphi\|_{C^0([0,T];\mathcal{H}^\sigma)},
    \end{align*}
    which concludes the proof of the third point.
\end{proof}

\begin{corollary}\label{cor: compactness QT}
    Under the assumptions of Lemma \ref{lemma: continuity QT}, let $m \in \mathbb{N} \setminus \{0\}$.
    \begin{enumerate}
        \item If $\sigma + 2m + 2 > 0$, then the operators 
        \begin{align*}
            \varphi_0 \mapsto \mathcal{Q}_T^m(e^{\cdot \Delta}\varphi_0)(t)
        \end{align*}
        are compact from $\mathcal{H}^\sigma$ into $L^2(\Omega)$ for every $t \in [0,T]$.        
        \item Let $\rho \in \mathbb{Z}$ and $L \in \mathcal{L}\left( \mathcal{H}^\sigma ; C^0([0,T];\mathcal{H}^\rho) \right)$. If $\rho + 2m > 0$, then the operators 
        \begin{align*}
            \varphi_0 \mapsto \mathcal{Q}_T^m(L\varphi_0)(t)
        \end{align*}
        are compact from $\mathcal{H}^\sigma$ into $L^2(\Omega)$ for every $t \in [0,T]$.
        \item If $\sigma + 2m + 2 > 0$, then the operators 
        \begin{align*}
            \varphi_0 \mapsto \sum_{p \geq m} (-\mathcal{Q}_T)^p(e^{\cdot \Delta}\varphi_0)(t)
        \end{align*}
        are compact from $\mathcal{H}^\sigma$ into $L^2(\Omega)$ for every $t \in [0,T]$, and the operator 
        \begin{align*}
            \varphi_0 \mapsto \sum_{p \geq m} (-\mathcal{Q}_T)^p(e^{\cdot \Delta}\varphi_0)
        \end{align*}
        is compact from $\mathcal{H}^\sigma$ into $L^2((0,T) \times \Omega)$.
    \end{enumerate}
\end{corollary}

\begin{proof}
    \textit{Proof of the first point.} By the second point of Lemma \ref{lemma: continuity QT}, we have
    \begin{align*}
        \left( \varphi_0 \mapsto \mathcal{Q}_T^m(e^{\cdot \Delta}\varphi_0) \right) \in \mathcal{L}\left( \mathcal{H}^\sigma ; C^0([0,T];\mathcal{H}^{\sigma + 2m + 2}) \right).
    \end{align*}
    Let $t \in [0,T]$. Since $\sigma + 2m + 2 > 0$, the embedding $\mathcal{H}^{\sigma + 2m + 2} \subset L^2(\Omega)$ is compact by Rellich's Theorem, so that
    \begin{align*}
        \varphi_0 \mapsto \mathcal{Q}_T^m(e^{\cdot \Delta}\varphi_0)(t)
    \end{align*}
    is compact from $\mathcal{H}^\sigma$ into $L^2(\Omega)$. \\

    \textit{Proof of the second point.} By the first point of Lemma \ref{lemma: continuity QT} applied with $\rho$ instead of $\sigma$, we have
    \begin{align*}
        \left( \varphi_0 \mapsto \mathcal{Q}_T^m(L\varphi_0) \right) \in \mathcal{L}\left( \mathcal{H}^\sigma ; C^0([0,T];\mathcal{H}^{\rho + 2m}) \right).
    \end{align*}
    Since $\rho + 2m > 0$, the second point follows by Rellich's Theorem as for the first point. \\

    \textit{Proof of the third point.} Let $(\varphi_n) \subset \mathcal{H}^\sigma$ be such that $\varphi_n \rightharpoonup 0$ in $\mathcal{H}^\sigma$, and set, for every $t \in [0,T]$,
    \begin{align*}
        S_n(t) = \sum_{p \geq m} \left( - \mathcal{Q}_T\right)^p \left( e^{\cdot\Delta} \varphi_n\right)(t).
    \end{align*}
    Let $t \in [0,T]$. We first show that $S_n(t) \to 0$ in $L^2(\Omega)$, for every $t \in [0,T]$. \\
    
    For every $p \geq m$, since $\sigma + 2p + 2 \geq \sigma + 2m + 2 > 0$, the first point gives $(-\mathcal{Q}_T)^p(e^{\cdot \Delta}\varphi_n)(t) \to 0$ in $L^2(\Omega)$. \\
    
    Moreover, writing $(-\mathcal{Q}_T)^p = (-\mathcal{Q}_T)^{p-m}(-\mathcal{Q}_T)^m$, using the second and third points of Lemma \ref{lemma: continuity QT}, the latter applied with $\sigma + 2m + 2$ instead of $\sigma$, give, for every $t \in [0,T]$ and every $n$,
    \begin{align}\label{eqn: upper bound norm QTp}
        \|(-\mathcal{Q}_T)^p(e^{\cdot \Delta}\varphi_n)(t)\|_{L^2(\Omega)} \leq C \left( C B \right)^{p-m} \frac{T^{2(p-m)}}{(2(p-m))!} \sup_n \|\varphi_n\|_{\mathcal{H}^\sigma},
    \end{align}
    where $C > 0$ does not depend on $p$, $t$ and $n$, and where the right-hand side is summable in $p \geq m$. \\
    
    Hence, by the dominated convergence theorem, we obtain that $S_n(t) \to 0$ in $L^2(\Omega)$, for every $t \in [0,T]$. \\
    
    We now show that $S_n \to 0$ in $L^2((0,T) \times \Omega)$. Summing the upper bound given in \eqref{eqn: upper bound norm QTp}, we have, for some $C' > 0$,
    \begin{align*}
        \sup_{t \in [0,T]} \|S_n(t) \|_{L^2(\Omega)} \leq C' \sup_n \|\varphi_n \|_{\mathcal{H}^\sigma} < \infty,
    \end{align*}
    and another application of the dominated convergence theorem give $S_n \to 0$ in $L^2((0,T) \times \Omega)$. This concludes on the third point. 
\end{proof}

\subsection{Off-diagonal estimates}

We have the following estimate on the off-diagonal regularizing effect of the heat semigroup, which is proved in \cite[Lemma 8.4]{wang2024observability}.

\begin{lemma}\label{lemma: off diag heat estimate}
Let $\overline{B(x_0,r)} \subset\Omega$ be the closed ball centered at $x_0\in\Omega$ with radius $r>0$. Then, for each $\sigma \in \mathbb{R}$, there exists a constant $C = C(\sigma)>0$ such that
\begin{align*}
    \sup_{t\geq 0}\|e^{t\Delta}z\|_{L^2 \left(\Omega\setminus\overline{B(x_0,r)} \right)}\leq C\|z\|_{\mathcal{H}^{\sigma}}
    \quad \text{for each } z\in\mathcal{H}^{\sigma}\big(B(x_0,r/2)\big),
\end{align*}
where $\mathcal{H}^{\sigma}\left(B(x_0,r/2)\right) := \left\{z\in\mathcal{H}^{\sigma} : \operatorname{Supp} z\subset\overline{B(x_0,r/2)} \right\}$.
\end{lemma}

We will use in the proof of Theorem \ref{thm: compactly supported memory} the following consequence of Lemma \ref{lemma: off diag heat estimate}.

\begin{lemma}\label{lemma: Duhamel estimates away from support}
    Let $T > 0$, and assume that $K$ satisfies the assumptions of Theorem \ref{thm: compactly supported memory}. Let $x_0 \in \Omega$ and $r > 0$ be such that $\overline{B(x_0,r)} \subset \Omega$, and let $\sigma \in \mathbb{Z}$ and $N \in \mathbb{N}$. Then, for every $m \in \{ 0, \dots, N \}$, there exists $C > 0$ such that, for every $\varphi \in L^2(\Omega)$ with $\operatorname{Supp}(\varphi) \subset B(x_0,r/2^{2N+1})$, we have
    \begin{align}
        \sup_{t \in [0,T]} \left\| \mathcal{Q}_T^m \left( e^{\cdot \Delta} \varphi \right) (t) \right\|_{L^2 \left( \Omega \setminus \overline{B \left(x_0,r/2^{2(N - m)} \right)} \right)} \leq C \|\varphi\|_{\mathcal{H}^\sigma},
    \end{align}
    with $\mathcal{Q}_T^0 = \operatorname{Id}$.
\end{lemma}

\begin{proof}
    We prove it by induction. For $m = 0$, this is simply Lemma \ref{lemma: off diag heat estimate} with $r/2^{2N}$ instead of $r$. Assume now that the result holds for $m-1$, $m \geq 1$. We prove it at rank $m \in \{1, \dots, N\}$. \\

    Set $F := \mathcal{Q}_T^{m-1} \left(e^{\cdot \Delta} \varphi \right)$, so that $\mathcal{Q}_T^m \left(e^{\cdot \Delta} \varphi \right) = \mathcal{Q}_T (F)$. Letting $\chi \in C_c^\infty(B(x_0,r/2^{2(N-m) + 1}))$ be such that $0 \leq \chi \leq 1$ and $\chi = 1$ on $B(x_0,r/2^{2(N-m + 1)})$, by linearity of $\mathcal{Q}_T$, we can write 
    \begin{align*}
        \mathcal{Q}_T^m \left(e^{\cdot \Delta} \varphi \right) = \mathcal{Q}_T (F) =  \mathcal{Q}_T (\chi F) +  \mathcal{Q}_T ((1-\chi)F).
    \end{align*}
    Thus, 
    \begin{align}\label{eqn: duhamel away i}
        \begin{aligned}
            &\sup_{t \in [0,T]} \left\| \mathcal{Q}_T^m \left( e^{\cdot \Delta} \varphi \right) (t)\right\|_{L^2 \left( \Omega \setminus \overline{B \left(x_0,r/2^{2(N - m)} \right)} \right)} \\
            &\leq \sup_{t \in [0,T]} \left( \left\| \mathcal{Q}_T \left( \chi F \right) (t) \right\|_{L^2 \left( \Omega \setminus \overline{B \left(x_0,r/2^{2(N - m)} \right)} \right)} + \left\| \mathcal{Q}_T \left( (1-\chi)F \right)(t) \right\|_{L^2 \left( \Omega \setminus \overline{B \left(x_0,r/2^{2(N - m)} \right)} \right)} \right).
        \end{aligned}
    \end{align}
    We bound from above the two suprema in the right-hand side of \eqref{eqn: duhamel away i}. On the one hand, since 
    \begin{align*}
        \operatorname{Supp} \left( \int_0^s b(\tau,s,\cdot) \chi F(\tau) \ d\tau \right) \subset B \left(x_0,r/2^{2(N-m) + 1} \right),
    \end{align*}
    we can apply Lemma \ref{lemma: off diag heat estimate}, with $r/2^{2(N-m)}$ instead of $r$, to obtain 
    \begin{align*}
        &\sup_{t \in [0,T]} \left\| \mathcal{Q}_T \left( \chi F \right) (t)\right\|_{L^2 \left( \Omega \setminus \overline{B \left(x_0,r/2^{2(N - m)} \right)} \right)} \\
        &= \sup_{t \in [0,T]} \left\| \int_0^t e^{(t-s) \Delta} \int_0^s b(\tau,s,\cdot) \chi F(\tau) \ d\tau \ ds \right\|_{L^2 \left( \Omega \setminus \overline{B \left(x_0,r/2^{2(N - m)} \right)} \right)} \\
        &\leq T \sup_{0 \leq s \leq t \leq T} \left\| e^{(t-s) \Delta} \int_0^s b(\tau,s,\cdot) \chi F(\tau) \ d\tau \right\|_{L^2 \left( \Omega \setminus \overline{B \left(x_0,r/2^{2(N - m)} \right)} \right)}\\
        &\leq CT \sup_{s \in [0,T]} \left\| \int_0^s b(\tau,s,\cdot) \chi F(\tau) \ d\tau \right\|_{ \mathcal{H}^\sigma} \\
        &\leq CT \sup_{s \in [0,T]} \int_0^s \left\| b(\tau,s,\cdot) \chi F(\tau) \right\|_{ \mathcal{H}^\sigma} \ d\tau. 
    \end{align*}
    Now, by Lemma \ref{lemma: multiplicator in H-s} with $\mu = 0$, there exists $C_0 > 0$ such that 
    \begin{align*}
        \left\| b(\tau,s,\cdot) \chi F(\tau) \right\|_{ \mathcal{H}^\sigma} \leq C_0 \|F(\tau)\|_{ \mathcal{H}^\sigma}.
    \end{align*}    
    Moreover, by the second point of Lemma \ref{lemma: continuity QT} if $m \geq 2$, or simply using the contraction property of the semigroup on $\mathcal{H}^\sigma$ if $m=1$, there exists $C_1 > 0$ such that, for every $\tau \in [0,T]$, 
    \begin{align*}
        \|F(\tau)\|_{ \mathcal{H}^\sigma} \leq C_1 \|\varphi \|_{\mathcal{H}^\sigma}.
    \end{align*}
    Hence, we obtain that 
    \begin{align}\label{eqn: duhamel away ii}
        \sup_{t \in [0,T]} \left\| \mathcal{Q}_T \left( \chi F \right)(t) \right\|_{L^2 \left( \Omega \setminus \overline{B \left(x_0,r/2^{2(N - m)} \right)} \right)} \leq CC_0C_1T^2 \|\varphi \|_{\mathcal{H}^\sigma}.
    \end{align}
    On the other hand, since $0 \leq 1-\chi \leq 1$ and $1-\chi = 0$ on $B(x_0,r/2^{2(N-m + 1)})$, using the contraction property of the semigroup on $L^2(\Omega)$ we have 
    \begin{align*}
        &\sup_{t \in [0,T]} \left\| \mathcal{Q}_T \left( (1-\chi)F \right)(t) \right\|_{L^2 \left( \Omega \setminus \overline{B \left(x_0,r/2^{2(N - m)} \right)} \right)} \\
        &\leq \sup_{t \in [0,T]} \int_0^t \left\| e^{(t-s) \Delta} \int_0^s b(\tau,s,\cdot) (1-\chi) F(\tau) \ d\tau \right\|_{L^2(\Omega)} \ ds \\
        &\leq T \sup_{s \in [0,T]} \int_0^s \left\| b(\tau,s,\cdot) (1-\chi) F(\tau) \right\|_{L^2(\Omega)} \ d\tau \\
        &\leq T^2 \|b\|_{L^\infty} \sup_{\tau \in [0,T]} \|F(\tau)\|_{L^2 \left( \Omega \setminus \overline{B(x_0,r/2^{2(N-m + 1)})} \right)} \\
        &= T^2 \|b\|_{L^\infty} \sup_{\tau \in [0,T]} \|\mathcal{Q}_T^{m-1} \left(e^{\cdot \Delta} \varphi \right) (\tau)\|_{L^2 \left( \Omega \setminus \overline{B(x_0,r/2^{2(N-m + 1)})} \right)}
    \end{align*}
    Applying the induction hypothesis at rank $m-1$ to the last term above, we thus obtain that there exists $C_2 > 0$ such that 
    \begin{align}\label{eqn: duhamel away iii}
        \sup_{t \in [0,T]} \left\| \mathcal{Q}_T \left( (1-\chi)F \right)(t) \right\|_{L^2 \left( \Omega \setminus \overline{B \left(x_0,r/2^{2(N - m)} \right)} \right)} \leq C_2 T^2 \|b\|_{L^\infty} \|\varphi \|_{\mathcal{H}^\sigma}.
    \end{align}
    Combining \eqref{eqn: duhamel away i} with \eqref{eqn: duhamel away ii} and \eqref{eqn: duhamel away iii} concludes the proof.
\end{proof}

\section{Flow decomposition and proof for kernels that are compactly supported in space}\label{section: flow decomposition and proofs}

In this section, we first derive a flow decomposition for the solutions of system \eqref{stm: adjoint system memory}, and use the results of Section \ref{section: technical lemmas} to study the continuity and compactness properties of each of its terms. Then, we use this decomposition to prove Theorem \ref{thm: compactly supported memory}.

\subsection{Flow decomposition}\label{section: flow decomposition}

We prove here the following theorem.

\begin{theorem}\label{thm: flow decomposition}
    Let $T > 0$, and $N \in \{1,2\}$. Assume that $K$ satisfies the assumptions of Theorem \ref{thm: compactly supported memory}, and let $b$, $q_i$ and $P_i$, $i \in \{1,2\}$, be given by \eqref{eqn: def b qi Pi}. For every $t \in [0,T]$, we set
    \begin{align}\label{eqn: def Ci}
        \begin{array}{lcl}
            \mathcal{C}_1(t) &:=& \left[ \Delta^{-1}, b(0,t,\cdot) \right] \Delta^{-1}, \\[12pt]
            \mathcal{C}_2(t) &:=& \displaystyle \left[ \Delta^{-2}, \partial_2 b(0,t,\cdot) \right] \Delta^{-1} - \left[ \Delta^{-1}, \partial_1 b(0,t,\cdot) \right] \Delta^{-2} + \left[ \Delta^{-1}, \int_0^t b(\tau,t,\cdot) b(0,\tau,\cdot) \ d\tau \right] \Delta^{-2} \\[12pt]
            & & \displaystyle + \Delta^{-1} \left( \int_0^t b(\tau,t,\cdot) \left[ \Delta^{-1}, b(0,\tau,\cdot) \right] \Delta^{-1} \ d\tau \right), \\[12pt]
            \widetilde{\mathcal{C}}_i(t) &:=& \mathcal{C}_i(t) + 2 P_i(t,\cdot) \cdot \nabla \Delta^{-(i+2)}, \qquad i \in \{1,2\}.
        \end{array}
    \end{align}
    Then, there exists a family of linear operators $(\mathcal{R}_N(t))_{t \in [0,T]}$ such that, for every $\varphi_0 \in L^2(\Omega)$ and every $t \in [0,T]$, the solution of system \eqref{stm: adjoint system memory} satisfies
    \begin{align}\label{eqn: flow decomposition}
        \varphi(t) = e^{t\Delta}\varphi_0 - \sum_{i=1}^{N} q_i(t,\cdot) \Delta^{-(i+1)}\varphi_0 + 2 \sum_{i=1}^{N} P_i(t,\cdot) \cdot \nabla \Delta^{-(i+2)}\varphi_0 - \sum_{i=1}^{N} \widetilde{\mathcal{C}}_i(t)\varphi_0 + \mathcal{R}_N(t)\varphi_0,
    \end{align}
    and moreover,
    \begin{enumerate}
        \item for every $i \in \{1,\dots,N\}$, $\sigma \in \mathbb{N}$ and $t \in [0,T]$, we have $q_i(t,\cdot)\Delta^{-(i+1)} \in \mathcal{L}\left( \mathcal{H}^{-\sigma} ; \mathcal{H}^{-\sigma + 2(i+1)} \right)$, $P_i(t,\cdot) \cdot \nabla \Delta^{-(i+2)} \in \mathcal{L}\left( \mathcal{H}^{-\sigma} ; \mathcal{H}^{-\sigma + 2(i+1) + 1} \right)$ and $\widetilde{\mathcal{C}}_i(t) \in \mathcal{L}\left( \mathcal{H}^{-\sigma} ; \mathcal{H}^{-\sigma + 2(i+2)} \right)$,
        \item for every $\sigma \in \{0,\dots,2N+3\}$ and $t \in (0,T]$, $\mathcal{R}_N(t)$ is compact from $\mathcal{H}^{-\sigma}$ into $L^2(\Omega)$.
    \end{enumerate}
\end{theorem}

To prove Theorem \ref{thm: flow decomposition}, we use the three propositions below, that we shall prove afterward in Section \ref{section: Proofs of the intermediate decompositions}. Proposition \ref{prop: flow decomposition series} is analogous to \cite[Lemma 3.3]{wang2022flow}.

\begin{proposition}\label{prop: flow decomposition series}
    Assume that $K$ satisfies the assumptions of Theorem \ref{thm: compactly supported memory}. Then, for every $T > 0$ and $\varphi_0 \in L^2(\Omega)$, the solution of system \eqref{stm: adjoint system memory} satisfies, for every $t \in [0,T]$,
    \begin{align}\label{eqn: flow decomposition series}
            \varphi(t) = \sum_{m \geq 0}(-\mathcal{Q}_T)^m(e^{\cdot\Delta}\varphi_0)(t).
    \end{align}
\end{proposition}

\begin{remark}
    Proposition \ref{prop: flow decomposition series} holds without assuming that $K$ is compactly supported in space. Indeed, in the proof, we only use the third point of Lemma \ref{lemma: continuity QT} with $\sigma = 0$, which, by Remark \ref{rmk: multiplication invariance}, does not require this assumption. It is thus sufficient to assume that $K \in C^\infty([0,T]^2 \times \overline{\Omega})$. \\

    However, for \eqref{eqn: flow decomposition series} to hold in $\mathcal{H}^\sigma$, $|\sigma| > 2$, spatial boundary conditions should be imposed on $K$ (see again Remark \ref{rmk: multiplication invariance}). These conditions are satisfied under the assumptions of Theorem \ref{thm: compactly supported memory}.
\end{remark}

In what follows, we shall use the following notations. We set
\begin{align}\label{def: M1 M2}
    \begin{array}{lcl}
        M_1(t) &=& \displaystyle \int_0^t e^{(t-s)\Delta} \left[\int_0^s K(T-\tau,T-s,\cdot)e^{\tau \Delta}\varphi_0(\cdot) \ d\tau \right] \ ds = \mathcal{Q}_T(e^{\cdot\Delta}\varphi_0)(t), \\[12pt]
        M_2(t) &=& \displaystyle \sum_{m \geq 2}(-\mathcal{Q}_T)^m(e^{\cdot\Delta}\varphi_0)(t).
    \end{array}
\end{align}
so that $\varphi(t) = e^{t\Delta} \varphi_0 - M_1(t) + M_2(t)$. \\

We first expand the term $M_1$ using successive integrations by parts.

\begin{proposition}\label{prop: expansion M1}
    Let $T > 0$, and $N \in \mathbb{N} \setminus \{0\}$. Assume that $K$ satisfies the assumptions of Theorem \ref{thm: compactly supported memory}, and let $b$ be given by \eqref{eqn: def b qi Pi}. For every $t \in [0,T]$ and $i \in \{1,\dots,N\}$, we set
    \begin{align}\label{eqn: def m1i h1i C1i}
        \begin{array}{lcl}
            m_{1,i}(t,\cdot) &:=& \displaystyle \sum_{\ell=1}^{i} (-1)^{\ell-1} \partial_2^{i-\ell} \partial_1^{\ell-1} b(0,t,\cdot), \\[12pt]
            h_{1,i}(t) &:=& m_{1,i}(t,\cdot)\Delta^{-(i+1)}, \\[12pt]
            \mathcal{C}_{1,i}(t) &:=& \displaystyle \sum_{\ell=1}^{i} (-1)^{\ell-1} \left[ \Delta^{-(i+1-\ell)},\partial_2^{i-\ell} \partial_1^{\ell-1} b(0,t,\cdot) \right] \Delta^{-\ell},
        \end{array}
    \end{align}
    and, for every $\sigma \in \mathbb{N}$ and $\varphi_0 \in \mathcal{H}^{-\sigma}$,
    \begin{align}\label{eqn: def K1N R1N}
        \begin{array}{lcl}
            \mathcal{K}_{1,N}(t) \varphi_0 &:=& \displaystyle \sum_{i=N+2}^{2N} \sum_{\ell=i-N}^{N} (-1)^{\ell-1} \Delta^{-(i-\ell)} \left( \partial_2^{i-\ell-1} \partial_1^{\ell-1} b(0,t,\cdot) \Delta^{-\ell} \varphi_0 \right) \\[12pt]
            & & \displaystyle - \sum_{i=1}^N (-1)^{i-1} \int_0^t \Delta^{-N} e^{(t-s)\Delta} \left( \partial_2^N \partial_1^{i-1} b(0,s,\cdot) \Delta^{-i} \varphi_0 \right) \ ds \\[12pt]
            & & \displaystyle + (-1)^N \int_0^t e^{(t-s)\Delta} \left[ \int_0^s \partial_1^{N} b(\tau,s,\cdot) \Delta^{-N} e^{\tau\Delta}\varphi_0 \ d\tau \right] \ ds, \\[12pt]
            \mathcal{R}_{1,N}(t) \varphi_0 &:=& \displaystyle \sum_{i=1}^N (-1)^{i-1} \int_0^t e^{(t-s)\Delta} \left[ \partial_1^{i-1} b(s,s,\cdot) \Delta^{-i} e^{s\Delta}\varphi_0 \right] \ ds \\[12pt]
            & & \displaystyle - e^{t\Delta} \left[ \sum_{i=1}^N \sum_{\ell=1}^N (-1)^{i-1} \Delta^{-\ell} \left( \partial_2^{\ell-1} \partial_1^{i-1} b(0,0,\cdot) \Delta^{-i} \varphi_0 \right) \right].
        \end{array}
    \end{align}
    Then, for every $\sigma \in \mathbb{N}$, every $\varphi_0 \in \mathcal{H}^{-\sigma}$ and every $t \in [0,T]$, we have, in $\mathcal{H}^{-\sigma}$,
    \begin{align}\label{eqn: expansion M1}
        M_1(t) = \sum_{i=1}^{N} \left( h_{1,i}(t) + \mathcal{C}_{1,i}(t) \right) \varphi_0 + \mathcal{R}_{1,N}(t) \varphi_0 + \mathcal{K}_{1,N}(t) \varphi_0.
    \end{align}
    Moreover,
    \begin{enumerate}
        \item for every $\sigma \in \mathbb{N}$ and every $t \in (0,T]$, $\mathcal{R}_{1,N}(t)$ is compact from $\mathcal{H}^{-\sigma}$ into $L^2(\Omega)$,
        \item for every $i \in \{1,\dots,N\}$ and $\sigma \in \mathbb{N}$, we have
        \begin{align*}
            \left( \varphi \mapsto h_{1,i}(\cdot)\varphi \right) &\in \mathcal{L}\left( \mathcal{H}^{-\sigma} ; C^0\left([0,T];\mathcal{H}^{-\sigma + 2(i+1)}\right) \right), \\
            \left( \varphi \mapsto \mathcal{C}_{1,i}(\cdot)\varphi \right) &\in \mathcal{L}\left( \mathcal{H}^{-\sigma} ; C^0\left([0,T];\mathcal{H}^{-\sigma + 2(i+1) + 1}\right) \right),
        \end{align*}
        \item for every $\sigma \in \mathbb{N}$, we have
        \begin{align*}
            \left( \varphi_0 \mapsto \mathcal{R}_{1,N}(\cdot)\varphi_0 \right) &\in \mathcal{L}\left( \mathcal{H}^{-\sigma} ; C^0\left([0,T];\mathcal{H}^{-\sigma + 4}\right) \right), \\
            \left( \varphi_0 \mapsto \mathcal{K}_{1,N}(\cdot)\varphi_0 \right) &\in \mathcal{L}\left( \mathcal{H}^{-\sigma} ; C^0\left([0,T];\mathcal{H}^{-\sigma + 2N + 4}\right) \right).
        \end{align*}
    \end{enumerate}
\end{proposition}

We now continue by expanding $M_2(t)$ given in \eqref{def: M1 M2}. 
\begin{proposition}\label{prop: expansion M2}
    Let $T > 0$ and $N \in \{1,2\}$. Assume that $K$ satisfies the assumptions of Theorem \ref{thm: compactly supported memory}, and let $b$, $m_{1,i}$, $h_{1,i}$, $\mathcal{C}_{1,i}$, $\mathcal{K}_{1,N}$ and $\mathcal{R}_{1,N}$ be given by Proposition \ref{prop: expansion M1}. For every $t \in [0,T]$, we set
    \begin{align}\label{eqn: def m22 h22 C22}
        \begin{array}{lcl}
            m_{2,2}(t,\cdot) &:=& - \displaystyle \int_0^t b(\tau,t,\cdot) m_{1,1}(\tau,\cdot) \ d\tau, \\[12pt]
            h_{2,2}(t) &:=& m_{2,2}(t,\cdot) \Delta^{-3}, \\[12pt]
            \mathcal{C}_{2,2}(t) &:=& \displaystyle \left[ \Delta^{-1}, m_{2,2}(t,\cdot) \right] \Delta^{-2} - \Delta^{-1} \left( \int_0^t b(\tau,t,\cdot)  \mathcal{C}_{1,1}(\tau) \ d\tau \right).
        \end{array}
    \end{align}
    Then, there exists a family $(\mathcal{R}_{2,N}(t))_{t \in [0,T]}$ of linear operators such that, for every $\sigma \in \mathbb{N}$, every $\varphi_0 \in \mathcal{H}^{-\sigma}$ and every $t \in [0,T]$, we have, in $\mathcal{H}^{-\sigma}$,
    \begin{align}\label{eqn: expansion M2}
        M_2(t) = \sum_{i=2}^{N} h_{2,i}(t) \varphi_0 + \sum_{i=2}^{N} \mathcal{C}_{2,i}(t) \varphi_0 + \mathcal{R}_{2,N}(t) \varphi_0,
    \end{align}
    where the sums are empty if $N = 1$, and moreover,
    \begin{enumerate}
        \item for every $\sigma \in \{0,\dots,2N+3\}$ and every $t \in (0,T]$, $\mathcal{R}_{2,N}(t)$ is compact from $\mathcal{H}^{-\sigma}$ into $L^2(\Omega)$,
        \item for every $\sigma \in \mathbb{N}$, we have
        \begin{align*}
            h_{2,2}(t) \in \mathcal{L}\left( \mathcal{H}^{-\sigma} ; \mathcal{H}^{-\sigma + 6} \right), \qquad \mathcal{C}_{2,2}(t) \in \mathcal{L}\left( \mathcal{H}^{-\sigma} ; \mathcal{H}^{-\sigma + 7} \right).
        \end{align*}
    \end{enumerate}
\end{proposition}

\begin{remark}\label{rmk: restriction N = 2}
    Proposition \ref{prop: expansion M2} is the only place where we restrict to $N \in \{1,2\}$. This allows us to define the coefficients of \eqref{eqn: def m22 h22 C22} in a simple and explicit way. However, following the method of the proof, the expansion \eqref{eqn: expansion M2} holds in the same form for every $N \in \mathbb{N} \setminus \{0\}$, with operators $h_{2,i}$, $\mathcal{C}_{2,i}$ and $\mathcal{R}_{2,N}$ satisfying the same properties. More precisely, since 
    \begin{align*}
        M_2(t) = \sum_{m \geq 1} (-1)^{m+1} \mathcal{Q}_T^m(M_1)(t),
    \end{align*}
    by its definition in \eqref{def: M1 M2}, these operators are obtained through successive expansions of the terms $\mathcal{Q}_T^m(M_1)(t)$ by integrations by parts. For $N \leq 2$, it suffices to expand the term $m = 1$ once. For a general $N$, not only should one also expand the terms $m \geq 2$, but one should keep integrating by parts the terms obtained for $m = 1$, so that the number of terms grows rapidly, and they become increasingly complicated to express.
\end{remark}

Combining Proposition \ref{prop: expansion M1} with Proposition \ref{prop: expansion M2}, we can now prove Theorem \ref{thm: flow decomposition}.

\begin{proof}[Proof of Theorem \ref{thm: flow decomposition}]
    Let $\varphi_0 \in L^2(\Omega)$ and $t \in [0,T]$. \\
    
    We first prove the expansion \eqref{eqn: flow decomposition}. By Proposition \ref{prop: flow decomposition series} and the notations of \eqref{def: M1 M2}, we have 
    \begin{align*}
        \varphi(t) = e^{t\Delta}\varphi_0 - M_1(t) + M_2(t).
    \end{align*}
    Then, substituting the expansions of $M_1$ and $M_2$, respectively given by Propositions \ref{prop: expansion M1} and \ref{prop: expansion M2}, we obtain, with the convention $h_{2,1} = 0$ and $\mathcal{C}_{2,1} = 0$,
    \begin{align*}
        \begin{aligned}
            \varphi(t) &= e^{t\Delta}\varphi_0 - \sum_{i=1}^{N} \left( h_{1,i}(t) - h_{2,i}(t) \right)\varphi_0 - \sum_{i=1}^{N} \left( \mathcal{C}_{1,i}(t) - \mathcal{C}_{2,i}(t) \right)\varphi_0 \\
            & - \mathcal{K}_{1,N}(t)\varphi_0  - \mathcal{R}_{1,N}(t) \varphi_0  + \mathcal{R}_{2,N}(t) \varphi_0.
        \end{aligned}
    \end{align*}
    Replacing $h_{j,i} = m_{j,i}\Delta^{-(i+1)}$ by definition, this reads, with the convention $m_{2,1} = 0$,
        \begin{align*}
        \begin{aligned}
            \varphi(t) &= e^{t\Delta}\varphi_0 - \sum_{i=1}^{N} \left( m_{1,i}(t,\cdot) - m_{2,i}(t,\cdot) \right) \Delta^{-(i+1)}\varphi_0 - \sum_{i=1}^{N} \left( \mathcal{C}_{1,i}(t) - \mathcal{C}_{2,i}(t) \right)\varphi_0 \\
            & - \mathcal{K}_{1,N}(t)\varphi_0  - \mathcal{R}_{1,N}(t) \varphi_0  + \mathcal{R}_{2,N}(t) \varphi_0.
        \end{aligned}
    \end{align*}

    Setting $\mathcal{R}_N(t) := - \mathcal{K}_{1,N}(t) - \mathcal{R}_{1,N}(t) + \mathcal{R}_{2,N}(t)$, and since $m_{1,i}(t,\cdot) - m_{2,i}(t,\cdot) = q_i(t,\cdot)$ for every $i \in \{1,\dots,N\}$ by \eqref{eqn: def b qi Pi}, \eqref{eqn: def m1i h1i C1i} and \eqref{eqn: def m22 h22 C22}, with the convention $m_{2,1} = 0$, this now reads
    \begin{align}\label{eqn: expansion i}
        \varphi(t) = e^{t\Delta}\varphi_0 - \sum_{i=1}^{N} q_i(t,\cdot) \Delta^{-(i+1)}\varphi_0 - \sum_{i=1}^{N} \left( \mathcal{C}_{1,i}(t) - \mathcal{C}_{2,i}(t) \right)\varphi_0 + \mathcal{R}_N(t)\varphi_0.
    \end{align}
    It remains to treat the commutators. If $N = 1$, by \eqref{eqn: def m1i h1i C1i} and recalling that $\mathcal{C}_{2,1} = 0$ by convention, we have
    \begin{align*}
        \mathcal{C}_{1,1}(t) - \mathcal{C}_{2,1}(t) = \mathcal{C}_{1,1}(t) = \left[ \Delta^{-1}, b(0,t,\cdot) \right] \Delta^{-1} = \mathcal{C}_1(t).
    \end{align*}
    If $N = 2$, we have, by \eqref{eqn: def m1i h1i C1i} and \eqref{eqn: def m22 h22 C22},
    \begin{align*}
        \begin{aligned}
            \sum_{i=1}^{2} \left( \mathcal{C}_{1,i}(t) - \mathcal{C}_{2,i}(t) \right) &= \mathcal{C}_{1,1}(t) + \mathcal{C}_{1,2}(t) - \mathcal{C}_{2,2}(t) = \mathcal{C}_1(t) + \mathcal{C}_2(t).
        \end{aligned}
    \end{align*}
    Thus, in both cases, by definition of $\widetilde{\mathcal{C}}_i$ in \eqref{eqn: def Ci}, we have 
    \begin{align*}
        \sum_{i=1}^{N} \left( \mathcal{C}_{1,i}(t) - \mathcal{C}_{2,i}(t) \right)\varphi_0  = - 2 \sum_{i=1}^{N} P_i(t,\cdot) \cdot \nabla \Delta^{-(i+2)}\varphi_0 + \sum_{i=1}^{N} \widetilde{\mathcal{C}}_i(t)\varphi_0,
    \end{align*}
    which, substituted into \eqref{eqn: expansion i}, proves \eqref{eqn: flow decomposition}. \\
    
    Let us now discuss the compactness and gain of regularity results. Let $\sigma \in  \mathbb{N}$. \\
    
    The compactness result of $\mathcal{R}_N(t)$ and the gains of regularity for the terms involving $q_i$ and $P_i$ directly follow from Propositions \ref{prop: expansion M1} and \ref{prop: expansion M2}.\\
    
    By definition of $\widetilde{\mathcal{C}}_1$ in \eqref{eqn: def Ci}, by the third point of Lemma \ref{lemma: commutator} with $(\alpha,\beta) = (1,1)$, and since $P_1(t,\cdot) = \nabla b(0,t,\cdot)$,
    \begin{align*}
        \widetilde{\mathcal{C}}_1(t) = \left[ \Delta^{-1}, b(0,t,\cdot) \right] \Delta^{-1} + 2 \nabla b(0,t,\cdot) \cdot \nabla \Delta^{-3} \in \mathcal{L}\left( \mathcal{H}^{-\sigma} ; \mathcal{H}^{-\sigma + 6} \right).
    \end{align*}

    By definition of $\widetilde{\mathcal{C}}_2$ in \eqref{eqn: def Ci} and $P_2$ in \eqref{eqn: def b qi Pi}, we have 
    \begin{align*}
        \begin{aligned}
            \widetilde{\mathcal{C}}_2(t) &= \left[ \Delta^{-2}, \partial_2 b(0,t,\cdot) \right] \Delta^{-1} + 4 \nabla \partial_2 b(0,t,\cdot) \cdot \nabla \Delta^{-4} \\
            &- \left( \left[ \Delta^{-1}, \partial_1 b(0,t,\cdot) \right] \Delta^{-2} + 2 \nabla \partial_1 b(0,t,\cdot) \cdot \nabla \Delta^{-4} \right) \\
            &+ \left[ \Delta^{-1}, \int_0^t b(\tau,t,\cdot) b(0,\tau,\cdot) \ d\tau \right] \Delta^{-2} + 2 \nabla \left( \int_0^t b(\tau,t,\cdot) b(0,\tau,\cdot) \ d\tau \right) \cdot \nabla \Delta^{-4} \\
            &+ \Delta^{-1} \left( \int_0^t b(\tau,t,\cdot) \left[ \Delta^{-1}, b(0,\tau,\cdot) \right] \Delta^{-1} \ d\tau \right) + 2 \left( \int_0^t b(\tau,t,\cdot) \nabla b(0,\tau,\cdot) \ d\tau \right) \cdot \nabla \Delta^{-4}.
        \end{aligned}
    \end{align*}
    By the third point of Lemma \ref{lemma: commutator} with $(\alpha,\beta) = (2,1)$, $(1,2)$ and $(1,2)$, the first three lines belong to $\mathcal{L}\left( \mathcal{H}^{-\sigma} ; \mathcal{H}^{-\sigma + 8} \right)$. For the last line, since $\left[ \Delta^{-1}, b(0,\tau,\cdot) \right] \Delta^{-1} = \widetilde{\mathcal{C}}_1(\tau) - 2 \nabla b(0,\tau,\cdot) \cdot \nabla \Delta^{-3}$, it is equal to
    \begin{align*}
        \Delta^{-1} \left( \int_0^t b(\tau,t,\cdot) \widetilde{\mathcal{C}}_1(\tau) \ d\tau \right) - 2 \left[ \Delta^{-1}, \left( \int_0^t b(\tau,t,\cdot) \nabla b(0,\tau,\cdot) \ d\tau \right) \cdot \nabla \right] \Delta^{-3},
    \end{align*}
    which belongs to $\mathcal{L}\left( \mathcal{H}^{-\sigma} ; \mathcal{H}^{-\sigma + 8} \right)$, thanks to Lemma \ref{lemma: multiplicator in H-s} and the isometry property of $\Delta^{-1}$ for the first term, and by the second point of Lemma \ref{lemma: commutator} with $X = \int_0^t b(\tau,t,\cdot) \nabla b(0,\tau,\cdot) \ d\tau$, $\alpha = 1$ and $\beta = 3$ for the second one. Hence $\widetilde{\mathcal{C}}_2(t) \in \mathcal{L}\left( \mathcal{H}^{-\sigma} ; \mathcal{H}^{-\sigma + 8} \right)$.\\

    This concludes the proof. 
\end{proof}

\subsubsection{Proofs of the intermediate decompositions}\label{section: Proofs of the intermediate decompositions}

\begin{proof}[\textbf{Proof of Proposition \ref{prop: flow decomposition series}}]
   Let $\varphi_0 \in L^2(\Omega)$. According to Proposition \ref{prop: well-posedness}, the corresponding solution of system \eqref{stm: adjoint system memory} is given by 
    \begin{align}\label{eqn: duhamel formula adjoint solution i}
        \varphi(t) = e^{t\Delta}\varphi_0 - \int_0^t e^{(t-s)\Delta} \left[\int_0^s K(T-\tau,T-s,\cdot)\varphi(\tau,\cdot) \ d\tau \right] \ ds.
    \end{align} 
    Hence, $\varphi(t) = e^{t\Delta}\varphi_0 - \mathcal{Q}_T(\varphi)(t)$. By Lemma \ref{lemma: continuity QT} with $\sigma = 0$, we have $\mathcal{Q}_T \in \mathcal{L}(C^0([0,T];L^2(\Omega)))$, and, for every $m \geq 1$,
    \begin{align}\label{eqn: estimate norm QT}
        \|\mathcal{Q}^m_T\|_{\mathcal{L}(C^0([0,T];L^2(\Omega)))} \leq \left( C(\Omega,0) B \right)^m \frac{T^{2m}}{(2m)!}.
    \end{align}
    From \eqref{eqn: estimate norm QT}, we obtain that the series $\sum_{m \geq 0}(-\mathcal{Q}_T)^m$ converges normally in $\mathcal{L}(C^0([0,T];L^2(\Omega)))$, and 
    \begin{align}
        (\mathrm{Id}+\mathcal{Q}_T)^{-1} = \sum_{m \geq 0}(-\mathcal{Q}_T)^m.
    \end{align}
    In particular, since $(\mathrm{Id} + \mathcal{Q}_T)(\varphi) = e^{\cdot\Delta}\varphi_0$, we obtain 
    \begin{align}
            \varphi(t) = \sum_{m \geq 0}(-\mathcal{Q}_T)^m(e^{\cdot\Delta}\varphi_0)(t),
    \end{align}
    which concludes the proof. 
\end{proof}

\begin{proof}[\textbf{Proof of Proposition \ref{prop: expansion M1}}]
Let $\sigma \in \mathbb{N}$ and $\varphi_0 \in \mathcal{H}^{-\sigma}$. If $t=0$, then \eqref{eqn: expansion M1} holds trivially as the left-hand side is $M_1(0) = 0$, and the right-hand side also equals $0$. We thus let $t \in (0,T]$ in what follows. \\

Let $s \in (0,t]$. By the assumptions on $K$, the function $\tau \mapsto b(\tau,s,\cdot)$ satisfies the assumptions of Lemma \ref{lemma: ibp 2} with $-\sigma$ instead of $\sigma$, $j = 0$ and $m = N$. Hence, we have, in $\mathcal{H}^{-\sigma}$,
\begin{align*}
    \begin{aligned}
        \int_0^s b(\tau,s,\cdot) e^{\tau\Delta} \varphi_0 \ d\tau &= \sum_{i=1}^N (-1)^{i-1} \partial_1^{i-1}b(s,s,\cdot) \Delta^{-i}e^{s\Delta} \varphi_0 - \sum_{i=1}^N (-1)^{i-1} \partial_1^{i-1}b(0,s,\cdot) \Delta^{-i} \varphi_0 \\
        &+ (-1)^{N} \int_0^s \partial_1^N b(\tau,s,\cdot) \Delta^{-N} e^{\tau\Delta} \varphi_0 \ d\tau.
    \end{aligned}
\end{align*}

Substituting this into $M_1$, we obtain, in $\mathcal{H}^{-\sigma}$,
\begin{align}\label{eqn: expansion M1 i}
    \begin{aligned}
        M_1(t) &= \sum_{i=1}^N (-1)^{i-1} \int_0^t e^{(t-s)\Delta} \left[ \partial_1^{i-1} b(s,s,\cdot) \Delta^{-i} e^{s\Delta}\varphi_0 \right] \ ds \\
        &- \sum_{i=1}^N (-1)^{i-1} \int_0^t e^{(t-s)\Delta} \left[ \partial_1^{i-1} b(0,s,\cdot) \Delta^{-i} \varphi_0 \right] \ ds \\
        &+ (-1)^N \int_0^t e^{(t-s)\Delta} \left[ \int_0^s \partial_1^{N} b(\tau,s,\cdot) \Delta^{-N} e^{\tau\Delta}\varphi_0 \ d\tau \right] \ ds.
    \end{aligned}
\end{align}

The proof consists in integrating by parts the second term of \eqref{eqn: expansion M1 i} to obtain a further expansion of $M_1$, and grouping the terms depending on their regularity and their compactness properties. \\

\textit{First step: expansion of the second term of \eqref{eqn: expansion M1 i}.} Let $i \in \{1,\dots,N\}$. By Lemma \ref{lemma: multiplicator in H-s} and the assumptions on $K$, we have
\begin{align*}
     \partial_1^{i-1} b(0,s,\cdot) \Delta^{-i} \varphi_0 \in C^N([0,t];\mathcal{H}^{-\sigma+2i}).
\end{align*}
Hence, by Lemma \ref{lemma: ibp 1} with $m = N$, we have, in $\mathcal{H}^{-\sigma+2i}$,
\begin{align*}
    \begin{aligned}
        &\int_0^t e^{(t-s)\Delta} \left[ \partial_1^{i-1} b(0,s,\cdot) \Delta^{-i} \varphi_0 \right] \ ds = e^{t\Delta} \left[ \sum_{\ell=1}^N \Delta^{-\ell} \left( \partial_2^{\ell-1} \partial_1^{i-1} b(0,0,\cdot) \Delta^{-i} \varphi_0 \right) \right] \\
        &- \sum_{\ell=1}^N \Delta^{-\ell} \left( \partial_2^{\ell-1} \partial_1^{i-1} b(0,t,\cdot) \Delta^{-i} \varphi_0 \right) + \int_0^t \Delta^{-N} e^{(t-s)\Delta} \left( \partial_2^{N} \partial_1^{i-1} b(0,s,\cdot) \Delta^{-i} \varphi_0 \right) \ ds.
    \end{aligned}
\end{align*}
Summing over $i$, we obtain, in $\mathcal{H}^{-\sigma}$,
\begin{align*}
    \begin{aligned}
        &\sum_{i=1}^N (-1)^{i-1} \int_0^t e^{(t-s)\Delta} \left[ \partial_1^{i-1} b(0,s,\cdot) \Delta^{-i} \varphi_0 \right] \ ds \\
        &= e^{t\Delta} \left[ \sum_{i=1}^N \sum_{\ell=1}^N (-1)^{i-1} \Delta^{-\ell} \left( \partial_2^{\ell-1} \partial_1^{i-1} b(0,0,\cdot) \Delta^{-i} \varphi_0 \right) \right] \\
        &- \sum_{i=1}^N \sum_{\ell=1}^N (-1)^{i-1} \Delta^{-\ell} \left( \partial_2^{\ell-1} \partial_1^{i-1} b(0,t,\cdot) \Delta^{-i} \varphi_0 \right) \\
        &+ \sum_{i=1}^N (-1)^{i-1} \int_0^t \Delta^{-N} e^{(t-s)\Delta} \left( \partial_2^N \partial_1^{i-1} b(0,s,\cdot) \Delta^{-i} \varphi_0 \right) \ ds.
    \end{aligned}
\end{align*}

Using the formula
\begin{align*}
    \sum_{i=1}^N \sum_{\ell=1}^N a_{i,\ell} = \sum_{i=2}^{N+1} \sum_{\ell=1}^{i-1} a_{\ell,i-\ell} + \sum_{i=N+2}^{2N} \sum_{\ell=i-N}^{N} a_{\ell,i-\ell},
\end{align*}
we obtain 
\begin{align*}
    \begin{aligned}
        &\sum_{i=1}^N \sum_{\ell=1}^N (-1)^{i-1} \Delta^{-\ell} \left( \partial_2^{\ell-1} \partial_1^{i-1} b(0,t,\cdot) \Delta^{-i} \varphi_0 \right) \\
        &= \sum_{i=2}^{N+1} \sum_{\ell=1}^{i-1} (-1)^{\ell-1} \Delta^{-(i-\ell)} \left( \partial_2^{i-\ell-1} \partial_1^{\ell-1} b(0,t,\cdot) \Delta^{-\ell} \varphi_0 \right) \\
        &+ \sum_{i=N+2}^{2N} \sum_{\ell=i-N}^{N} (-1)^{\ell-1} \Delta^{-(i-\ell)} \left( \partial_2^{i-\ell-1} \partial_1^{\ell-1} b(0,t,\cdot) \Delta^{-\ell} \varphi_0 \right).
    \end{aligned}
\end{align*}

Hence,
\begin{align}\label{eqn: expansion 2nd term M1}
    \begin{aligned}
        &\sum_{i=1}^N (-1)^{i-1} \int_0^t e^{(t-s)\Delta} \left[ \partial_1^{i-1} b(0,s,\cdot) \Delta^{-i} \varphi_0 \right] \ ds \\
        &= e^{t\Delta} \left[ \sum_{i=1}^N \sum_{\ell=1}^N (-1)^{i-1} \Delta^{-\ell} \left( \partial_2^{\ell-1} \partial_1^{i-1} b(0,0,\cdot) \Delta^{-i} \varphi_0 \right) \right] \\
        &- \sum_{i=N+2}^{2N} \sum_{\ell=i-N}^{N} (-1)^{\ell-1} \Delta^{-(i-\ell)} \left( \partial_2^{i-\ell-1} \partial_1^{\ell-1} b(0,t,\cdot) \Delta^{-\ell} \varphi_0 \right) \\
        &+ \sum_{i=1}^N (-1)^{i-1} \int_0^t \Delta^{-N} e^{(t-s)\Delta} \left( \partial_2^N \partial_1^{i-1} b(0,s,\cdot) \Delta^{-i} \varphi_0 \right) \ ds \\
        &- \sum_{i=2}^{N+1} \sum_{\ell=1}^{i-1} (-1)^{\ell-1} \Delta^{-(i-\ell)} \left( \partial_2^{i-\ell-1} \partial_1^{\ell-1} b(0,t,\cdot) \Delta^{-\ell} \varphi_0 \right).
    \end{aligned}
\end{align}

\textit{Second step: second expansion of $M_1$.} Substituting \eqref{eqn: expansion 2nd term M1} into \eqref{eqn: expansion M1 i}, we obtain 
\begin{align*}
    \begin{aligned}
        M_1(t) &= \sum_{i=1}^N (-1)^{i-1} \int_0^t e^{(t-s)\Delta} \left[ \partial_1^{i-1} b(s,s,\cdot) \Delta^{-i} e^{s\Delta}\varphi_0 \right] \ ds \\
        &- e^{t\Delta} \left[ \sum_{i=1}^N \sum_{\ell=1}^N (-1)^{i-1} \Delta^{-\ell} \left( \partial_2^{\ell-1} \partial_1^{i-1} b(0,0,\cdot) \Delta^{-i} \varphi_0 \right) \right] \\
        &+ \sum_{i=N+2}^{2N} \sum_{\ell=i-N}^{N} (-1)^{\ell-1} \Delta^{-(i-\ell)} \left( \partial_2^{i-\ell-1} \partial_1^{\ell-1} b(0,t,\cdot) \Delta^{-\ell} \varphi_0 \right) \\
        &- \sum_{i=1}^N (-1)^{i-1} \int_0^t \Delta^{-N} e^{(t-s)\Delta} \left( \partial_2^N \partial_1^{i-1} b(0,s,\cdot) \Delta^{-i} \varphi_0 \right) \ ds \\
        &+ \sum_{i=2}^{N+1} \sum_{\ell=1}^{i-1} (-1)^{\ell-1} \Delta^{-(i-\ell)} \left( \partial_2^{i-\ell-1} \partial_1^{\ell-1} b(0,t,\cdot) \Delta^{-\ell} \varphi_0 \right) \\
        &+ (-1)^N \int_0^t e^{(t-s)\Delta} \left[ \int_0^s \partial_1^{N} b(\tau,s,\cdot) \Delta^{-N} e^{\tau\Delta}\varphi_0 \ d\tau \right] \ ds,
    \end{aligned}
\end{align*}

which, by definition of $\mathcal{K}_{1,N}(t)$ and $\mathcal{R}_{1,N}(t)$, reads 
\begin{align}\label{eqn: expansion M1 ii}
    M_1(t) = \mathcal{R}_{1,N}(t) \varphi_0 + \mathcal{K}_{1,N}(t) \varphi_0 + \sum_{i=2}^{N+1} \sum_{\ell=1}^{i-1} (-1)^{\ell-1} \Delta^{-(i-\ell)} \left( \partial_2^{i-\ell-1} \partial_1^{\ell-1} b(0,t,\cdot) \Delta^{-\ell} \varphi_0 \right).
\end{align}

\textit{Third step: expansion of the last term of \eqref{eqn: expansion M1 ii}.} We now treat the term 
\begin{align*}
    &\sum_{i=2}^{N+1} \sum_{\ell=1}^{i-1} (-1)^{\ell-1} \Delta^{-(i-\ell)} \left( \partial_2^{i-\ell-1} \partial_1^{\ell-1} b(0,t,\cdot) \Delta^{-\ell} \varphi_0 \right) \\
    &= \sum_{i=1}^{N} \sum_{\ell=1}^{i} (-1)^{\ell-1} \Delta^{-(i+1-\ell)} \left( \partial_2^{i-\ell} \partial_1^{\ell-1} b(0,t,\cdot) \Delta^{-\ell} \varphi_0 \right).
\end{align*}

We have 
\begin{align*}
    &\sum_{i=1}^{N} \sum_{\ell=1}^{i} (-1)^{\ell-1} \Delta^{-(i+1-\ell)} \left( \partial_2^{i-\ell} \partial_1^{\ell-1} b(0,t,\cdot) \Delta^{-\ell} \varphi_0 \right) = \sum_{i=1}^{N} \sum_{\ell=1}^{i} (-1)^{\ell-1} \left( \partial_2^{i-\ell} \partial_1^{\ell-1} b(0,t,\cdot) \Delta^{-(i+1)} \varphi_0 \right) \\
    &+ \sum_{i=1}^{N} \sum_{\ell=1}^{i} (-1)^{\ell-1} \left[ \Delta^{-(i+1-\ell)},\partial_2^{i-\ell} \partial_1^{\ell-1} b(0,t,\cdot) \right] \Delta^{-\ell} \varphi_0 .
\end{align*}

Recalling the definitions of $m_{1,i}(t)$ and $\mathcal{C}_{1,i}(t)$ given in \eqref{eqn: def m1i h1i C1i}, we have
\begin{align} \label{eqn: expansion commutators M1}
    &\sum_{i=1}^{N} \sum_{\ell=1}^{i} (-1)^{\ell-1} \Delta^{-(i+1-\ell)} \left( \partial_2^{i-\ell} \partial_1^{\ell-1} b(0,t,\cdot) \Delta^{-\ell} \varphi_0 \right) = \sum_{i=1}^{N} m_{1,i}(t,\cdot) \Delta^{-(i+1)}\varphi_0 + \sum_{i=1}^{N} \mathcal{C}_{1,i}(t) \varphi_0.
\end{align}

Substituting \eqref{eqn: expansion commutators M1} into \eqref{eqn: expansion M1 ii}, we finally obtain 
\begin{align}\label{eqn: expansion M1 iii}
    M_1(t) = \mathcal{R}_{1,N}(t) \varphi_0 + \mathcal{K}_{1,N}(t) \varphi_0 + \sum_{i=1}^{N} m_{1,i}(t,\cdot) \Delta^{-(i+1)}\varphi_0 + \sum_{i=1}^{N} \mathcal{C}_{1,i}(t) \varphi_0,
\end{align}
which proves \eqref{eqn: expansion M1}. \\

\textit{Last step: regularity and compactness properties of the terms of \eqref{eqn: expansion M1}.} By the assumptions on $K$, all the functions of $(\tau,s,x)$ appearing below satisfy the assumptions of the lemmas we apply.

\begin{itemize}
    \item \textit{Operators $h_{1,i}(t)$:} Let $\sigma \in \mathbb{N}$ and $i \in \{1,\dots,N\}$. Since $\Delta^{-(i+1)}$ is an isometry from $\mathcal{H}^{-\sigma}$ onto $\mathcal{H}^{-\sigma + 2(i+1)}$, Lemma \ref{lemma: multiplicator in H-s} with $\mu = 0$ gives
    \begin{align*}
        h_{1,i}(t) = m_{1,i}(t,\cdot) \Delta^{-(i+1)} \in \mathcal{L}\left(\mathcal{H}^{-\sigma};\mathcal{H}^{-\sigma + 2(i+1)}\right),
    \end{align*}
    with norm uniformly bounded in $t \in [0,T]$.
    \item \textit{Operators $\mathcal{C}_{1,i}(t)$:} Let $\sigma \in \mathbb{N}$ and $i \in \{1,\dots,N\}$. For every $\ell \in \{1,\dots,i\}$, Lemma \ref{lemma: commutator} with $-\sigma$ instead of $\sigma$, $\alpha = i+1-\ell$ and $\beta = \ell$ gives
    \begin{align*}
        \left[ \Delta^{-(i+1-\ell)},\partial_2^{i-\ell} \partial_1^{\ell-1} b(0,t,\cdot) \right] \Delta^{-\ell} \in \mathcal{L}\left(\mathcal{H}^{-\sigma};\mathcal{H}^{-\sigma + 2(i+1) + 1}\right),
    \end{align*}
    with norm uniformly bounded in $t \in [0,T]$. Hence, $\mathcal{C}_{1,i}(t) \in \mathcal{L}\left(\mathcal{H}^{-\sigma};\mathcal{H}^{-\sigma + 2(i+1) + 1}\right)$, with norm bounded uniformly in $t \in [0,T]$. 
    
    \item \textit{Operator $\mathcal{R}_{1,N}(t)$:} Let $\sigma \in \mathbb{N}$ and $t \in (0,T]$. For every $i \in \{1,\dots,N\}$, the $i$-th term of the first sum is $\mathcal{B}_{f_i,0,i,t}\varphi_0$, with $f_i(s) := \partial_1^{i-1} b(s,s,\cdot)$, and is thus compact from $\mathcal{H}^{-\sigma}$ into $L^2(\Omega)$ by the first point of Lemma \ref{lemma: continuity B} with $-\sigma$ instead of $\sigma$. \\
    
    The second term is compact from $\mathcal{H}^{-\sigma}$ into $L^2(\Omega)$ by the regularizing effect of the heat semigroup, since $t > 0$.

    \item \textit{Continuity in time:} Let $\sigma \in \mathbb{N}$ and $\varphi_0 \in \mathcal{H}^{-\sigma}$. \\
        
    By the third point of Lemma \ref{lemma: continuity B}, the first sum of $\mathcal{R}_{1,N}(\cdot)\varphi_0$ belongs to $C^0\left([0,T];\mathcal{H}^{-\sigma+4}\right)$. Since, by Lemma \ref{lemma: multiplicator in H-s}, the term in brackets in the second term of $\mathcal{R}_{1,N}(\cdot)\varphi_0$ belongs to $\mathcal{H}^{-\sigma+4}$, this second term belongs to $C^0\left([0,T];\mathcal{H}^{-\sigma+4}\right)$ by the strong continuity of the heat semigroup. \\
    
    By Lemma \ref{lemma: continuity A}, the second term of $\mathcal{K}_{1,N}(\cdot)\varphi_0$ belongs to $C^0\left([0,T];\mathcal{H}^{-\sigma + 2N + 4}\right)$. By the second point of Lemma \ref{lemma: continuity QT} with the kernel $\partial_1^N b$, the third term of $\mathcal{K}_{1,N}(\cdot)\varphi_0$ belongs to $C^0\left([0,T];\mathcal{H}^{-\sigma + 2N + 4}\right)$. The first term of $\mathcal{K}_{1,N}(t)\varphi_0$ only depends on $t$ through the multiplication by derivatives of $b(0,t,\cdot)$. Since $b$ is smooth in time, applying Lemma \ref{lemma: multiplicator in H-s} to the differences of these functions at times $t$ and $t'$ shows that it belongs to $C^0\left([0,T];\mathcal{H}^{-\sigma + 2N + 4}\right)$. \\
        
    Similarly, let $\varphi \in \mathcal{H}^{-\sigma}$. The operators $h_{1,i}(t)$ and $\mathcal{C}_{1,i}(t)$ only depend on $t$ through the multiplication by derivatives of $b(0,t,\cdot)$. Applying Lemma \ref{lemma: multiplicator in H-s} and Lemma \ref{lemma: commutator} to the differences of these functions at times $t$ and $t'$ shows that $h_{1,i}(\cdot)\varphi$ and $\mathcal{C}_{1,i}(\cdot)\varphi$ belong respectively to $C^0\left([0,T];\mathcal{H}^{-\sigma + 2(i+1)}\right)$ and $C^0\left([0,T];\mathcal{H}^{-\sigma + 2(i+1) + 1}\right)$. This proves the second and third points.
\end{itemize}
This concludes the proof.
\end{proof}

\begin{proof}[\textbf{Proof of Proposition \ref{prop: expansion M2}}]

\textit{First step: expansion of $M_2$.} Let $\sigma \in \mathbb{N}$, $\varphi_0 \in \mathcal{H}^{-\sigma}$ and $t \in [0,T]$. We start with
\begin{align*}
    \begin{aligned}
        M_2(t) &= \sum_{m \geq 2}(-\mathcal{Q}_T)^m(e^{\cdot\Delta}\varphi_0)(t) = \sum_{m = 2}^{N}(-\mathcal{Q}_T)^m(e^{\cdot\Delta}\varphi_0)(t) + \sum_{m \geq N+1}(-\mathcal{Q}_T)^m(e^{\cdot\Delta}\varphi_0)(t) \\
        &= \sum_{m = 2}^{N} (-1)^m \mathcal{Q}_T^{m-1}(M_1)(t) + (-\mathcal{Q}_T)^{N-1} \left( \sum_{m \geq 2}(-\mathcal{Q}_T)^m(e^{\cdot\Delta}\varphi_0) \right)(t) \\
        &= \sum_{m = 1}^{N-1} (-1)^{m-1} \mathcal{Q}_T^{m}(M_1)(t) + (-1)^{N-1} \mathcal{Q}_T^{N-1}(M_2)(t).
    \end{aligned}
\end{align*}

By Proposition \ref{prop: expansion M1}, \eqref{eqn: expansion M1} holds in $C^0\left([0,T];\mathcal{H}^{-\sigma}\right)$. Hence, by the first point of Lemma \ref{lemma: continuity QT}, we may apply $\mathcal{Q}_T^m$ to each of its terms, for every $m \in \mathbb{N}$. Substituting the expansion of $M_1$ given by Proposition \ref{prop: expansion M1} into the above, we obtain
\begin{align}\label{eqn: expansion M2 i}
    \begin{aligned}
        M_2(t) &= \sum_{m = 1}^{N-1} (-1)^{m-1} \left( \sum_{i=1}^N \mathcal{Q}_T^m(h_{1,i}\varphi_0)(t) + \sum_{i=1}^N \mathcal{Q}_T^m(\mathcal{C}_{1,i}\varphi_0)(t) + \mathcal{Q}_T^m(\mathcal{K}_{1,N}\varphi_0)(t) + \mathcal{Q}_T^m(\mathcal{R}_{1,N}\varphi_0)(t) \right) \\
        &+ (-1)^{N-1} \mathcal{Q}_T^{N-1}(M_2)(t).
    \end{aligned}
\end{align}

We write
\begin{align*}
    \sum_{m=1}^{N-1} (-1)^{m-1} \sum_{i=1}^N \mathcal{Q}_T^m(h_{1,i}\varphi_0)(t) &= \sum_{m=1}^{N-1} (-1)^{m-1} \sum_{i=1}^{N-m} \mathcal{Q}_T^m(h_{1,i}\varphi_0)(t) \\
    &+ \sum_{m=1}^{N-1} (-1)^{m-1} \sum_{i=N-m+1}^{N} \mathcal{Q}_T^m(h_{1,i}\varphi_0)(t),
\end{align*}
and 
\begin{align*}
    \sum_{m=1}^{N-1} (-1)^{m-1} \sum_{i=1}^N \mathcal{Q}_T^m(\mathcal{C}_{1,i}\varphi_0)(t) &= \sum_{m=1}^{N-1} (-1)^{m-1} \sum_{i=1}^{N-m} \mathcal{Q}_T^m(\mathcal{C}_{1,i}\varphi_0)(t) \\
    &+ \sum_{m=1}^{N-1} (-1)^{m-1} \sum_{i=N-m+1}^{N} \mathcal{Q}_T^m(\mathcal{C}_{1,i}\varphi_0)(t).
\end{align*}

Substituting these two decompositions into \eqref{eqn: expansion M2 i}, we obtain\footnote{In \eqref{eqn: expansion M2 ii}, for every $\sigma \in \{0,\dots,2N+3\}$, the terms of the last two lines are already compact from $\mathcal{H}^{-\sigma}$ into $L^2(\Omega)$ for every $t \in [0,T]$. For a general $N \in \mathbb{N} \setminus \{0\}$, the terms of the first line require further integrations by parts, through the successive iterations of $\mathcal{Q}_T^m$, which produce the operators $h_{2,i}$ and $\mathcal{C}_{2,i}$, as well as additional compact terms.}
\begin{align}\label{eqn: expansion M2 ii}
    \begin{aligned}
        M_2(t) &= \sum_{m=1}^{N-1} (-1)^{m-1} \sum_{i=1}^{N-m} \mathcal{Q}_T^m(h_{1,i}\varphi_0)(t) + \sum_{m=1}^{N-1} (-1)^{m-1} \sum_{i=1}^{N-m} \mathcal{Q}_T^m(\mathcal{C}_{1,i}\varphi_0)(t) \\
        &+ \sum_{m=1}^{N-1} (-1)^{m-1} \mathcal{Q}_T^m(\mathcal{R}_{1,N}\varphi_0)(t) \\
        &+ \sum_{m=1}^{N-1} (-1)^{m-1} \left( \sum_{i=N-m+1}^{N} \mathcal{Q}_T^m(h_{1,i}\varphi_0)(t) + \sum_{i=N-m+1}^{N} \mathcal{Q}_T^m(\mathcal{C}_{1,i}\varphi_0)(t) + \mathcal{Q}_T^m(\mathcal{K}_{1,N}\varphi_0)(t) \right) \\
        &+ (-1)^{N-1} \mathcal{Q}_T^{N-1}(M_2)(t).
    \end{aligned}
\end{align}

If $N = 1$, all the sums in \eqref{eqn: expansion M2 ii} are empty, so that, setting $\mathcal{R}_{2,1}(t)\varphi_0 = M_2(t)$, \eqref{eqn: expansion M2} holds trivially. \\

We now specialize the rest of the first step to $N = 2$. Some computations are kept as general as possible, in order to highlight the mechanisms at play in the general case $N \geq 3$ (see Remark \ref{rmk: restriction N = 2}). For $N=2$, \eqref{eqn: expansion M2 ii} gives 
\begin{align}\label{eqn: expansion M2 iii}
    \begin{aligned}
        M_2(t) &= \mathcal{Q}_T(h_{1,1}\varphi_0)(t) + \mathcal{Q}_T(\mathcal{C}_{1,1}\varphi_0)(t) + \mathcal{Q}_T(\mathcal{R}_{1,2}\varphi_0)(t) \\
        &+ \mathcal{Q}_T(h_{1,2}\varphi_0)(t) + \mathcal{Q}_T(\mathcal{C}_{1,2}\varphi_0)(t) + \mathcal{Q}_T(\mathcal{K}_{1,2}\varphi_0)(t) - \mathcal{Q}_T(M_2)(t).
    \end{aligned}
\end{align}

\textit{Expansion of $\mathcal{Q}_T(h_{1,i}\varphi_0)$.} We have, for $i = 1,2$,
\begin{align*}
    \mathcal{Q}_T(h_{1,i}\varphi_0)(t) = \int_0^t e^{(t-s)\Delta} \left[ \int_0^s b(\tau,s,\cdot) m_{1,i}(\tau,\cdot) \Delta^{-(i+1)}\varphi_0 \ d\tau \right] \ ds.
\end{align*}
Let us set
\begin{align*}
    W_i(s,\cdot) := \int_0^s b(\tau,s,\cdot) m_{1,i}(\tau,\cdot) \ d\tau. 
\end{align*}
Since $\Delta^{-(i+1)}\varphi_0$ does not depend on $\tau$, we have, 
\begin{align*}
    \mathcal{Q}_T(h_{1,i}\varphi_0)(t) = \int_0^t e^{(t-s)\Delta} \left[ W_i(s,\cdot) \Delta^{-(i+1)}\varphi_0 \right] \ ds.
\end{align*}
By Lemma \ref{lemma: multiplicator in H-s} and the assumptions on $K$, we have, for every $p \in \mathbb{N}$,
\begin{align*}
     \left( s \mapsto W_i(s,\cdot) \Delta^{-(i+1)}\varphi_0 \right) \in C^p\left([0,t];\mathcal{H}^{-\sigma+2(i+1)}\right).
\end{align*}
Thus, applying Lemma \ref{lemma: ibp 1} with $m = p$, and since $W_i(0,\cdot) = 0$, we obtain, for every $p \in \mathbb{N} \setminus \{0\}$,
\begin{align*}
    \begin{aligned}
        \mathcal{Q}_T(h_{1,i}\varphi_0)(t) &= e^{t\Delta} \left[ \sum_{\ell=2}^{p} \Delta^{-\ell} \left( \partial_s^{\ell-1} W_i(0,\cdot) \Delta^{-(i+1)}\varphi_0 \right) \right] - \sum_{\ell=1}^{p} \Delta^{-\ell} \left( \partial_s^{\ell-1} W_i(t,\cdot) \Delta^{-(i+1)}\varphi_0 \right) \\
        &+ \int_0^t \Delta^{-p} e^{(t-s)\Delta} \left( \partial_s^{p} W_i(s,\cdot) \Delta^{-(i+1)}\varphi_0 \right) \ ds,
    \end{aligned}
\end{align*}
where
\begin{align*}
    \partial_s^{n} W_i(s,\cdot) = \sum_{q=0}^{n-1} \frac{d^{n-1-q}}{ds^{n-1-q}} \left[ \partial_2^q b(s,s,\cdot) m_{1,i}(s,\cdot) \right] + \int_0^s \partial_2^n b(\tau,s,\cdot) m_{1,i}(\tau,\cdot) \ d\tau.
\end{align*}
Note that this formula also holds for $p = 0$, in which case it reduces to the definition of $\mathcal{Q}_T(h_{1,i}\varphi_0)(t)$. \\

Taking $p = N-i$, we obtain\footnote{Observe that the choice $p = N-i$ is the smallest one ensuring that the last term in this identity, which is $\mathcal{A}_{\partial_s^{N-i} W_i, N-i, i+1, t}\varphi_0$, is compact from $\mathcal{H}^{-\sigma}$ into $L^2(\Omega)$ for every $t \in [0,T]$.} 
\begin{align*}
    \begin{aligned}
        \mathcal{Q}_T(h_{1,i}\varphi_0)(t) &= e^{t\Delta} \left[ \sum_{\ell=2}^{N-i} \Delta^{-\ell} \left( \partial_s^{\ell-1} W_i(0,\cdot) \Delta^{-(i+1)}\varphi_0 \right) \right] - \sum_{\ell=1}^{N-i} \Delta^{-\ell} \left( \partial_s^{\ell-1} W_i(t,\cdot) \Delta^{-(i+1)}\varphi_0 \right) \\
        &+ \int_0^t \Delta^{-(N-i)} e^{(t-s)\Delta} \left( \partial_s^{N-i} W_i(s,\cdot) \Delta^{-(i+1)}\varphi_0 \right) \ ds.
    \end{aligned}
\end{align*}

For $N = 2$, that is $p = 2-i$, the first sum is empty for $i \in \{1,2\}$, the second is empty for $i = 2$, and we obtain 
\begin{align}\label{eqn: expansion QT h1i}
    \begin{aligned}
        &\mathcal{Q}_T(h_{1,i}\varphi_0)(t) \\
        &= - \sum_{\ell=1}^{2-i} \Delta^{-\ell} \left( \partial_s^{\ell-1} W_i(t,\cdot) \Delta^{-(i+1)}\varphi_0 \right) + \int_0^t \Delta^{-(2-i)} e^{(t-s)\Delta} \left( \partial_s^{2-i} W_i(s,\cdot) \Delta^{-(i+1)}\varphi_0 \right) \ ds.
    \end{aligned}
\end{align}

\textit{Expansion of $\mathcal{Q}_T(\mathcal{C}_{1,1}\varphi_0)$.} Setting
\begin{align*}
    G_1(s) := \int_0^s b(\tau,s,\cdot)  \mathcal{C}_{1,1}(\tau) \ d\tau,
\end{align*}
we have
\begin{align*}
    \mathcal{Q}_T(\mathcal{C}_{1,1}\varphi_0)(t) = \int_0^t e^{(t-s)\Delta} \left[ G_1(s)\varphi_0 \right] \ ds.
\end{align*}
By the second point of Proposition \ref{prop: expansion M1}, Lemma \ref{lemma: multiplicator in H-s} and the assumptions on $K$, we have $G_1(\cdot)\varphi_0 \in C^1\left([0,t];\mathcal{H}^{-\sigma+5}\right)$, with $G_1(0) = 0$. Thus, applying Lemma \ref{lemma: ibp 1} with $m = 1$, we obtain
\begin{align}\label{eqn: expansion QT C11}
    \mathcal{Q}_T(\mathcal{C}_{1,1}\varphi_0)(t) = - \Delta^{-1} G_1(t)\varphi_0 + \int_0^t \Delta^{-1} e^{(t-s)\Delta} \left( \partial_s G_1(s)\varphi_0 \right) \ ds.
\end{align}

Substituting \eqref{eqn: expansion QT h1i} and \eqref{eqn: expansion QT C11} into \eqref{eqn: expansion M2 iii}, we obtain 
\begin{align}\label{eqn: expansion M2 iv}
    \begin{aligned}
        M_2(t) &= - W_1(t,\cdot) \Delta^{-3}\varphi_0 - \left[ \Delta^{-1}, W_1(t,\cdot) \right] \Delta^{-2}\varphi_0 - \Delta^{-1} G_1(t)\varphi_0 + \mathcal{Q}_T(\mathcal{R}_{1,2}\varphi_0)(t) \\
        &+ \int_0^t \Delta^{-1} e^{(t-s)\Delta} \left( \partial_s W_1(s,\cdot) \Delta^{-2}\varphi_0 \right) \ ds + \int_0^t \Delta^{-1} e^{(t-s)\Delta} \left( \partial_s G_1(s)\varphi_0 \right) \ ds \\
        &+ \mathcal{Q}_T(h_{1,2}\varphi_0)(t) + \mathcal{Q}_T(\mathcal{C}_{1,2}\varphi_0)(t) + \mathcal{Q}_T(\mathcal{K}_{1,2}\varphi_0)(t) - \mathcal{Q}_T(M_2)(t).
    \end{aligned}
\end{align}

Setting 
\begin{align}\label{eqn: def R22}
    \begin{aligned}
        &\mathcal{R}_{2,2}(t) \varphi_0 \\
        &:= \mathcal{Q}_T(\mathcal{R}_{1,2}\varphi_0)(t) + \int_0^t \Delta^{-1} e^{(t-s)\Delta} \left( \partial_s W_1(s,\cdot) \Delta^{-2}\varphi_0 \right) \ ds + \int_0^t \Delta^{-1} e^{(t-s)\Delta} \left( \partial_s G_1(s)\varphi_0 \right) \ ds \\
        &+ \mathcal{Q}_T(h_{1,2}\varphi_0)(t) + \mathcal{Q}_T(\mathcal{C}_{1,2}\varphi_0)(t) + \mathcal{Q}_T(\mathcal{K}_{1,2}\varphi_0)(t) - \mathcal{Q}_T(M_2)(t),
    \end{aligned}
\end{align}
\eqref{eqn: expansion M2 iv} reads, by definition of $m_{2,2}$, $h_{2,2}$ and $\mathcal{C}_{2,2}$ in \eqref{eqn: def m22 h22 C22},
\begin{align*}
    M_2(t) = h_{2,2}(t)\varphi_0 + \mathcal{C}_{2,2}(t)\varphi_0 + \mathcal{R}_{2,2}(t)\varphi_0,
\end{align*}
which proves \eqref{eqn: expansion M2} for $N=2$. \\

\textit{Second step: regularity and compactness properties of the terms of \eqref{eqn: expansion M2}.} By the assumptions on $K$, all the terms appearing below satisfy the assumptions of the lemmas we apply.\\

First, we treat the operators $h_{2,2}(t)$ and $\mathcal{C}_{2,2}(t)$. \\

Let $\sigma \in \mathbb{N}$. By Lemma \ref{lemma: multiplicator in H-s} and the isometry property of $\Delta^{-3}$, $h_{2,2}(t) \in \mathcal{L}\left(\mathcal{H}^{-\sigma};\mathcal{H}^{-\sigma+6}\right)$. By Lemma \ref{lemma: commutator} with $-\sigma$ instead of $\sigma$, $\alpha = 1$ and $\beta = 2$, the first term of $\mathcal{C}_{2,2}(t)$ belongs to $\mathcal{L}\left(\mathcal{H}^{-\sigma};\mathcal{H}^{-\sigma+7}\right)$. By the second point of Proposition \ref{prop: expansion M1}, Lemma \ref{lemma: multiplicator in H-s} and the isometry property of $\Delta^{-1}$, so does its second term. This proves the second point. \\

Second, we prove that $\mathcal{R}_{2,N}(t)$ is compact from $\mathcal{H}^{-\sigma}$ into $L^2(\Omega)$ for every $\sigma \in \{0,\dots,2N+3\}$ and every $t \in (0,T]$.\\

If $N=1$, then, by \eqref{eqn: expansion M2 ii}, $\mathcal{R}_{2,1}(t)\varphi_0 = M_2(t) = \sum_{m \geq 2}(-\mathcal{Q}_T)^m(e^{\cdot\Delta}\varphi_0)(t)$, and the compactness follows from the third point of Corollary \ref{cor: compactness QT} with $-\sigma$ instead of $\sigma$ and $m = 2$, since $-\sigma + 6 > 0$. If $N=2$, we treat separately each term of $\mathcal{R}_{2,2}$ given by \eqref{eqn: def R22}:
\begin{itemize}    
    \item By the second and third points of Proposition \ref{prop: expansion M1}, $h_{1,2}$, $\mathcal{C}_{1,2}$ and $\mathcal{K}_{1,2}$ map $\mathcal{H}^{-\sigma}$ into $C^0([0,T];\mathcal{H}^\rho)$ with $\rho = -\sigma + 6$, $\rho = -\sigma + 7$ and $\rho = -\sigma + 8$, respectively. Since $\rho + 2 > 0$ in each case, the terms $\mathcal{Q}_T(h_{1,2}\varphi_0)(t)$, $\mathcal{Q}_T(\mathcal{C}_{1,2}\varphi_0)(t)$, and $\mathcal{Q}_T(\mathcal{K}_{1,2}\varphi_0)(t)$ are compact by the second point of Corollary \ref{cor: compactness QT} with $m = 1$.
    \item The first integral term is $\mathcal{A}_{\partial_s W_1,1,2,t}\varphi_0$, which is compact by Lemma \ref{lemma: continuity A} with $-\sigma$ instead of $\sigma$, since $-\sigma + 2(1+2) + 2 > 0$.
    \item For the second integral term, by the second point of Proposition \ref{prop: expansion M1} and Lemma \ref{lemma: multiplicator in H-s},
        \begin{align*}
            F(s) := b(s,s,\cdot)\mathcal{C}_{1,1}(s)\varphi_0 + \int_0^s \partial_2 b(\tau,s,\cdot)\mathcal{C}_{1,1}(\tau)\varphi_0 \ d\tau \in C^0\left([0,T];\mathcal{H}^{-\sigma+5}\right).
        \end{align*}
    By the regularizing effect of the heat semigroup, we have, for every $t \in [0,T]$,
        \begin{align*}
            \left\| \int_0^t \Delta^{-1} e^{(t-s)\Delta} F(s) \ ds \right\|_{\mathcal{H}^{-\sigma+8}} \leq \int_0^t \frac{ds}{\sqrt{2e(t-s)}} \sup_{s \in [0,T]} \|F(s)\|_{\mathcal{H}^{-\sigma+5}} \leq C \|\varphi_0\|_{\mathcal{H}^{-\sigma}},
        \end{align*}
        for some $C > 0$ that does not depend on $t$. Since $-\sigma + 8 > 0$, the compactness follows from Rellich's theorem.
        \item The term $-\mathcal{Q}_T(M_2)(t) = \sum_{m \geq 3}(-\mathcal{Q}_T)^m(e^{\cdot\Delta}\varphi_0)(t)$ is compact by the third point of Corollary \ref{cor: compactness QT} with $-\sigma$ instead of $\sigma$ and $m = 3$, since $-\sigma + 6 + 2 > 0$.

    \item It remains to treat the term $\mathcal{Q}_T(\mathcal{R}_{1,2}\varphi_0)(t)$. By definition of $\mathcal{R}_{1,2}$ in \eqref{eqn: def K1N R1N}, we have
    \begin{align}\label{eqn: expansion M2 v}
        \mathcal{Q}_T(\mathcal{R}_{1,2}\varphi_0)(t) = \mathcal{Q}_T(\mathcal{B}_{f_1,0,1,\cdot}\varphi_0)(t) - \mathcal{Q}_T(\mathcal{B}_{f_2,0,2,\cdot}\varphi_0)(t) - \mathcal{Q}_T(e^{\cdot\Delta} g)(t),
    \end{align}
    with $f_i(s) := \partial_1^{i-1}b(s,s,\cdot)$ and $g$ given by
    \begin{align*}
        g := \sum_{i=1}^2 \sum_{\ell=1}^2 (-1)^{i-1} \Delta^{-\ell} \left( \partial_2^{\ell-1} \partial_1^{i-1} b(0,0,\cdot) \Delta^{-i} \varphi_0 \right),
    \end{align*}
    which, by Lemma \ref{lemma: multiplicator in H-s} and the isometry properties of $\Delta^{-1}$, belongs to $\mathcal{H}^{-\sigma+4}$ and depends continuously on $\varphi_0 \in \mathcal{H}^{-\sigma}$. The last term of \eqref{eqn: expansion M2 v} is thus compact by the first point of Corollary \ref{cor: compactness QT} with $-\sigma + 4$ instead of $\sigma$ and $m = 1$, since $-\sigma + 4 + 2 + 2 > 0$. \\

    For the second term of \eqref{eqn: expansion M2 v}, by the third point of Lemma \ref{lemma: continuity B} (with $-\sigma$ instead of $\sigma$, $i = 0$ and $j = 2$), we have
    \begin{align*}
        \mathcal{B}_{f_2,0,2,\cdot} \in \mathcal{L}\left( \mathcal{H}^{-\sigma} ; C^0\left([0,T];\mathcal{H}^{-\sigma+6}\right) \right).
    \end{align*}
    Since $-\sigma + 6 + 2 = 8 - \sigma > 0$ for $\sigma \leq 7$, the second point of Corollary \ref{cor: compactness QT} with $m=1$ and $\rho = -\sigma + 6$ shows that, for every $t \in [0,T]$, the operator $\varphi_0 \mapsto \mathcal{Q}_T(\mathcal{B}_{f_2,0,2,\cdot}\varphi_0)(t)$ is compact from $\mathcal{H}^{-\sigma}$ into $L^2(\Omega)$.\\

    It thus remains to treat the first term of \eqref{eqn: expansion M2 v}, which is
    \begin{align*}
        &\mathcal{Q}_T(\mathcal{B}_{f_1,0,1,\cdot}\varphi_0)(t) \\
        &= \int_0^t e^{(t-s)\Delta} \left[ \int_0^s b(\tau,s,\cdot) \left( \int_0^\tau e^{(\tau-r)\Delta} \left( b(r,r,\cdot)  \Delta^{-1} e^{r\Delta}\varphi_0 \right) \ dr \right) \ d\tau \right] \ ds.
    \end{align*}
    Integrating by parts in $r$ in the inner integral, using that $\Delta^{-1}e^{r\Delta} = \partial_r\left(\Delta^{-2}e^{r\Delta}\right)$ and $\partial_r e^{(\tau-r)\Delta} = -\Delta e^{(\tau-r)\Delta}$, we obtain, with $f_1(r) := b(r,r,\cdot)$,
    \begin{align*}
        \begin{aligned}
            \int_0^\tau e^{(\tau-r)\Delta} \left( f_1(r) \Delta^{-1} e^{r\Delta}\varphi_0 \right) \ dr &= f_1(\tau) \Delta^{-2} e^{\tau\Delta}\varphi_0 - e^{\tau\Delta} \left( f_1(0) \Delta^{-2}\varphi_0 \right) \\
            &- \int_0^\tau e^{(\tau-r)\Delta} \left( \partial_r f_1(r) \Delta^{-2} e^{r\Delta}\varphi_0 \right) \ dr \\
            &+ \Delta \int_0^\tau e^{(\tau-r)\Delta} \left( f_1(r) \Delta^{-2} e^{r\Delta}\varphi_0 \right) \ dr.
        \end{aligned}
    \end{align*}
    Hence,
    \begin{align}\label{eqn: expansion M2 vi}
        \begin{aligned}
            \mathcal{Q}_T(\mathcal{B}_{f_1,0,1,\cdot}\varphi_0)(t) &= \mathcal{Q}_T\left( f_1 \Delta^{-2} e^{\cdot\Delta}\varphi_0 \right)(t) - \mathcal{Q}_T\left( e^{\cdot\Delta} \left( f_1(0) \Delta^{-2}\varphi_0 \right) \right)(t) \\
            &- \mathcal{Q}_T\left( \mathcal{B}_{\partial_r f_1,0,2,\cdot}\varphi_0 \right)(t) + \mathcal{Q}_T\left( \Delta \mathcal{B}_{f_1,0,2,\cdot}\varphi_0 \right)(t).
        \end{aligned}
    \end{align}
    The first three terms of \eqref{eqn: expansion M2 vi} are compact into $L^2(\Omega)$ by Corollary \ref{cor: compactness QT} similarly to the treatment of $\mathcal{Q}_T(\mathcal{B}_{f_2,0,2,\cdot}\varphi_0)(t)$ above. It therefore remains to treat the last term
    \begin{align*}
        \begin{aligned}
            &\mathcal{Q}_T\left( \Delta \mathcal{B}_{f_1,0,2,\cdot}\varphi_0 \right)(t) \\
            &= \int_0^t e^{(t-s)\Delta} \left[ \int_0^s b(\tau,s,\cdot) \left( \Delta \int_0^\tau e^{(\tau-r)\Delta} \left( b(r,r,\cdot) \Delta^{-2} e^{r\Delta}\varphi_0 \right) \ dr \right) \ d\tau \right] \ ds.
        \end{aligned}
    \end{align*}
    Let $(\varphi_n) \subset \mathcal{H}^{-\sigma}$ be such that $\varphi_n \rightharpoonup 0$ in $\mathcal{H}^{-\sigma}$. By the second point of Lemma \ref{lemma: continuity B} and Lemma \ref{lemma: multiplicator in H-s}, and since $e^{(t-s)\Delta}$ is compact from $\mathcal{H}^{-\sigma+4}$ into $L^2(\Omega)$ for $s < t$, we have, for every $s \in [0,t)$,
\begin{align*}
    e^{(t-s)\Delta} \left[ \int_0^s b(\tau,s,\cdot) \left( \Delta \int_0^\tau e^{(\tau-r)\Delta} \left( b(r,r,\cdot) \Delta^{-2} e^{r\Delta}\varphi_n \right) \ dr \right) \ d\tau \right] \to 0 \quad \text{in } L^2(\Omega).
\end{align*}
Moreover, as in the proof of the second point of Lemma \ref{lemma: continuity B}, the $L^2(\Omega)$-norm of this term is bounded by
\begin{align*}
    C (t-s)^{-3/4} \int_0^s \int_0^\tau (\tau-r)^{-7/8} r^{-7/8} \ dr \ d\tau \sup_n \|\varphi_n\|_{\mathcal{H}^{-\sigma}} &= C (t-s)^{-3/4} s^{1/4} \sup_n \|\varphi_n\|_{\mathcal{H}^{-\sigma}},
\end{align*}
which is integrable on $(0,t)$, since $-\sigma + 4 - 2 + 3/2 + 7/4 + 7/4 = 7 - \sigma \geq 0$. By the dominated convergence theorem, $\mathcal{Q}_T\left( \Delta \mathcal{B}_{f_1,0,2,\cdot}\varphi_n \right)(t) \to 0$ in $L^2(\Omega)$, and thus the last term of \eqref{eqn: expansion M2 vi} is compact into $L^2(\Omega)$, which proves the first point.
\end{itemize}
This concludes the proof.
\end{proof}

\subsection{Proof of Theorem \ref{thm: compactly supported memory}}

This section is dedicated to the proof of Theorem \ref{thm: compactly supported memory}. \\

Assuming that either \ref{hyp: H1}, \ref{hyp: H2}, or \ref{hyp: H3} holds, we let $x_0 \in \Omega$ and $U$ a neighbourhood of it be given by the assumption that holds, $(\varphi_{0,k})_k$ be the corresponding sequence of initial states given in \eqref{eqn: def phi0k}, expressed in terms of $(w_k)_k$ given in \eqref{eqn: def wk}, and $\varphi_k$ the associated sequence of solutions of system \eqref{stm: adjoint system memory}. We shall also let $\mathcal{O} \subset \Omega$ be a nonempty open set such that $x_0 \notin \overline{\mathcal{O}}$. \\

Moreover, we set $\sigma_0 := 4$ if \ref{hyp: H1} holds, $\sigma_0 := 6$ if \ref{hyp: H2} holds, and $\sigma_0 := 7$ if \ref{hyp: H3} holds. \\

Observe that $\varphi_{0,k} \rightharpoonup 0$ in $\mathcal{H}^{-\sigma_0}$ as $k \to + \infty$. This is clear under one of \ref{hyp: H1} or \ref{hyp: H2} since $\varphi_{0,k} = (-\Delta)^{\sigma_0/2}w_k$, $w_k \rightharpoonup 0$ in $L^2(\Omega)$, and $(-\Delta)^{\sigma_0/2}$ is an isometry from $L^2(\Omega)$ into $\mathcal{H}^{-\sigma_0}$. Let us explain why this is true under \ref{hyp: H3}. We have that $k^{-1}w_k$ is bounded in $\mathcal{H}^1$ since 
\begin{align*}
    \|k^{-1}w_k\|_{\mathcal{H}^1} = k^{-1}\|\nabla w_k\|_{L^2(\Omega)} = \|\nabla \rho\|_{L^2(\mathbb{R}^d)},
\end{align*}
and $k^{-1}w_k \rightarrow 0$ in $ L^2(\Omega)$, which implies that $k^{-1}w_k \rightharpoonup 0$ in $\mathcal{H}^1$. Using that $\Delta^4 \in \mathcal{L}(\mathcal{H}^1;\mathcal{H}^{-7})$, the weak convergence in $\mathcal{H}^{-7}$ follows. \\

\textit{First step: proof of \eqref{eqn: right-side observability compact case}.} We prove \eqref{eqn: right-side observability compact case} that we recall: 
\begin{align*}
    \|\varphi_k\|_{L^2((0,T) \times \mathcal{O})} \longrightarrow 0, \quad \text{as } k \rightarrow + \infty.
\end{align*}

Since $x_0\in\Omega$ and $x_0\notin\overline{\mathcal{O}}$, there exists $r>0$ such that $\overline{B(x_0,r)} \subset \Omega$ and $\overline{B(x_0,r)} \cap \overline{\mathcal{O}} = \emptyset$. Since $w_k\in C_c^\infty(B(x_0,1/k))$ and $\varphi_{0,k}$ is obtained by applying a power of $\Delta$ to $w_k$, there exists $k_0 \geq 0$ such that, for every $k \geq k_0$,
\begin{equation}\label{eqn: support phi0k}
    \varphi_{0,k} \in C_c^\infty(\Omega) \qquad \text{and} \qquad \operatorname{Supp}\left( \varphi_{0,k} \right) \subset \overline{B(x_0,r/32)}.
\end{equation}
Moreover, since $\varphi_{0,k}\rightharpoonup0$ in $\mathcal{H}^{-\sigma_0}$ and the embedding $\mathcal{H}^{-\sigma_0}\hookrightarrow\mathcal{H}^{-\sigma_0 - 1}$ is compact, we have
\begin{equation}\label{eqn: strong convergence phi0k}
    \|\varphi_{0,k}\|_{\mathcal{H}^{-\sigma_0-1}} \rightarrow 0, \qquad \text{as } k \to +\infty.
\end{equation}

Applying Proposition \ref{prop: flow decomposition series}, we have, for every $t \in [0,T]$,
\begin{align}\label{eqn: expansion serie phik}
    \varphi_k(t) = e^{t\Delta}\varphi_{0,k} - \mathcal{Q}_T(e^{\cdot\Delta}\varphi_{0,k})(t) + \mathcal{Q}_T^2(e^{\cdot\Delta}\varphi_{0,k})(t) + \sum_{m \geq 3}(-\mathcal{Q}_T)^m(e^{\cdot\Delta}\varphi_{0,k})(t).
\end{align}

On the one hand, by the third point of Corollary \ref{cor: compactness QT}, with $m = 3$ and $\sigma = -\sigma_0$, since $-\sigma_0 + 2m + 2 \geq 1$, we have 
\begin{align}\label{eqn: proof th compact i}
    \left\| \sum_{m \geq 3}(-\mathcal{Q}_T)^m(e^{\cdot\Delta}\varphi_{0,k}) \right\|_{L^2((0,T) \times \Omega)} \rightarrow 0, \qquad \text{as } k \rightarrow + \infty.
\end{align}

On the other hand, by Lemma \ref{lemma: Duhamel estimates away from support} with $N=2$ and $\sigma = -\sigma_0 - 1$, we have, for every $m \in \{0,1,2\}$, 
    \begin{align*}
        \sup_{t \in [0,T]} \left\| \mathcal{Q}_T^m \left( e^{\cdot \Delta} \varphi_{0,k} \right) (t) \right\|_{L^2 \left( \Omega \setminus \overline{B \left(x_0,r/4^{2 - m} \right)} \right)} \leq C \|\varphi_{0,k} \|_{\mathcal{H}^{-\sigma_0 - 1}} \rightarrow 0.
    \end{align*}
Since $\mathcal{O} \subset \Omega \setminus \overline{B(x_0,r)} \subset \Omega \setminus \overline{B(x_0,r/4^{2-m})}$, this implies that for each $m \in \{0,1,2\}$,
\begin{align}\label{eqn: proof th compact ii}
    \left\| (-\mathcal{Q}_T)^m(e^{\cdot\Delta}\varphi_{0,k}) \right\|_{L^2((0,T) \times \mathcal{O})} \rightarrow 0, \qquad \text{as } k \rightarrow + \infty.
\end{align}
Combining \eqref{eqn: expansion serie phik} with \eqref{eqn: proof th compact i} and \eqref{eqn: proof th compact ii} proves \eqref{eqn: right-side observability compact case}, which concludes the first step. \\

\textit{Second step: proof of \eqref{eqn: left-side observability compact case}.} We prove \eqref{eqn: left-side observability compact case} that we recall: there exist $C,k_0 > 0$ such that, for every $k \geq k_0$, we have
\begin{align*}
    \|\varphi_k(T)\|_{L^2(\Omega)} \geq C.
\end{align*}

We first assume that \ref{hyp: H1} holds. Applying Theorem \ref{thm: flow decomposition} with $N=1$, we have
\begin{align*}
    \varphi_k(T) &= e^{T\Delta}\Delta^2 w_k - q_1(T,\cdot) w_k + 2 P_1(T,\cdot) \cdot \nabla \Delta^{-1} w_k - \widetilde{\mathcal{C}}_1(T)\varphi_{0,k} + \mathcal{R}_1(T)\varphi_{0,k},
\end{align*}
with 
\begin{align*}
    \left\| \left(\widetilde{\mathcal{C}}_1(T) + \mathcal{R}_1(T) \right) \varphi_{0,k} \right\|_{L^2(\Omega)} \rightarrow 0, \quad \text{ as } k \to + \infty, 
\end{align*}
by compactness from $\mathcal{H}^{-4}$ into $L^2(\Omega)$. Also, due to the regularizing effect of the heat semigroup, and since $2 P_1(T,\cdot) \cdot \nabla \Delta^{-1} \in \mathcal{L}(L^2(\Omega); \mathcal{H}^1)$ by Lemma \ref{lemma: multiplicator in H-s} so that it is compact into $L^2(\Omega)$ by Rellich's Theorem, we also have 
\begin{align*}
    \left\| \left( e^{T\Delta}\Delta^2 + 2P_1(T,\cdot) \cdot \nabla \Delta^{-1} \right) w_k \right\|_{L^2(\Omega)} \rightarrow 0, \quad \text{ as } k \to + \infty.
\end{align*}
Hence, by continuity of $q_1(T,\cdot)$, and using that $\|w_k\|_{L^2(\Omega)} = 1$,
\begin{align*}
    \|\varphi_k(T) \|_{L^2(\Omega)} \rightarrow |q_1(T,x_0)| > 0, \quad \text{ as } k \to + \infty,
\end{align*}
which proves \eqref{eqn: left-side observability compact case} under \ref{hyp: H1}. \\

Assume now \ref{hyp: H2}. Applying Theorem \ref{thm: flow decomposition} with $N=2$, we have
\begin{align*}
    \varphi_k(T) &= e^{T\Delta}\Delta^3 w_k - q_1(T,\cdot) \Delta w_k - q_2(T,\cdot) w_k + 2 P_1(T,\cdot) \cdot \nabla w_k + 2 P_2(T,\cdot) \cdot \nabla \Delta^{-1} w_k \\
    &\quad - \widetilde{\mathcal{C}}_1(T)\varphi_{0,k} - \widetilde{\mathcal{C}}_2(T)\varphi_{0,k} + \mathcal{R}_2(T)\varphi_{0,k}.
\end{align*}

Since $w_k \in C_c^\infty(B(x_0,1/k))$, there exists $k_0 > 0$, such that, for every $k \geq k_0$, we have $w_k \in C_c^\infty(U)$. By assumption \ref{hyp: H2}, we have, recalling that $P_1 = \nabla q_1$, 
\begin{align*}
    q_1(T,x) = P_1(T,x) = 0, \quad x \in U,
\end{align*}
and it thus follows that, for every $k \geq k_0$,
\begin{align*}
    q_1(T, \cdot) \Delta w_k = P_1(T, \cdot) \cdot \nabla w_k = \widetilde{\mathcal{C}}_1(T)\varphi_{0,k} = 0.
\end{align*}
Hence, for every $k \geq k_0$,
\begin{align*}
    \varphi_k(T) &= e^{T\Delta}\Delta^3 w_k - q_2(T,\cdot) w_k + 2 P_2(T,\cdot) \cdot \nabla \Delta^{-1} w_k - \widetilde{\mathcal{C}}_2(T)\varphi_{0,k} + \mathcal{R}_2(T)\varphi_{0,k}.
\end{align*}

Similarly as for the previous case of \ref{hyp: H1}, we obtain by compactness into $L^2(\Omega)$ of all the operators above except the multiplication by $q_2(T,\cdot)$,  
\begin{align*}
    \|\varphi_k(T) \|_{L^2(\Omega)} \rightarrow |q_2(T,x_0)| > 0, \quad \text{ as } k \to + \infty,
\end{align*}
which proves \eqref{eqn: left-side observability compact case} under \ref{hyp: H2}. \\

We now assume \ref{hyp: H3}. Applying Theorem \ref{thm: flow decomposition} with $N = 2$, and similarly to the treatment above under \ref{hyp: H2} for the local operators, we obtain, for every $k \geq k_0$,
\begin{align*}
    \varphi_k(T) &= k^{-1} e^{T\Delta}\Delta^4 w_k + 2 k^{-1} P_2(T,\cdot) \cdot \nabla w_k - \widetilde{\mathcal{C}}_2(T)\varphi_{0,k} + \mathcal{R}_2(T)\varphi_{0,k}.
\end{align*}

Hence, similarly to the previous compactness arguments under \ref{hyp: H1} and \ref{hyp: H2}, we obtain that 
\begin{align*}
    \|\varphi_k(T) - 2 k^{-1} P_2(T,\cdot) \cdot \nabla w_k \|_{L^2(\Omega)} \rightarrow 0, \quad \text{ as } k \to + \infty.
\end{align*}

To conclude, observe that, using the change of variables $y = k(x-x_0)$, the continuity of $P_2$, and that $\rho \neq 0$ is compactly supported, we have
\begin{align*}
    \| 2 k^{-1} P_2(T,\cdot) \cdot \nabla w_k\|_{L^2(\Omega)}^2 &= 4 k^{-2} \int_{\Omega} \left| P_2(T,x) \cdot \nabla w_k(x) \right|^2 dx \\
    &= 4k^d \int_{\Omega} \left| P_2(T,x) \cdot (\nabla \rho)\left(k(x-x_0)\right) \right|^2 dx \\
    &= 4 \int_{B(0,1)} \left| P_2\left(T,x_0 + y/k\right) \cdot \nabla \rho(y) \right|^2 dy \\
    &\rightarrow 4 \| P_2(T,x_0) \cdot \nabla \rho \|_{L^2(\mathbb{R}^d)}^2 > 0, \quad \text{ as } k \to + \infty,
\end{align*}
which proves \eqref{eqn: left-side observability compact case} under \ref{hyp: H3}, and concludes the second step, and the proof.

\subsubsection*{Acknowledgments}

\begin{sloppypar}
Diego A. Souza is supported by the project PID2024-158206NB-I00, funded by MICIU/AEI/10.13039/501100011033 and FEDER, UE; by the IMUS–María de Maeztu grant CEX2024-001517-M (Apoyo a Unidades de Excelencia María de Maeztu), funded by MICIU/AEI/10.13039/501100011033; and by the Consolidación Investigadora project CNS2024-154725, also funded by MICIU/AEI/10.13039/501100011033.\\
\end{sloppypar}

Roman Vanlaere was supported by the project of Consolidación Investigadora CNS2024-154725, funded by MICIU/AEI/10.13039/50110001103.

\subsubsection*{Tool and computational resource disclosure}
AI (Claude Opus 5.5) was used solely to check and improve the grammar in Section \ref{section: introduction}, and to check for typos in a preliminary version. The authors bear sole responsibility for the content of the present work.

\printbibliography

\end{document}